\documentclass[preprint,a4paper,11pt,authoryear]{elsarticle}

\usepackage[T1]{fontenc}
\usepackage[a4paper,margin=2.5cm]{geometry}
\usepackage{amsmath,amssymb,amsthm}
\usepackage{booktabs,graphicx}
\usepackage{setspace}
\makeatletter
\AtBeginDocument{\check@mathfonts}
\makeatother

\makeatletter
\def\ps@pprintTitle{\let\@oddhead\@empty\let\@evenhead\@empty\let\@oddfoot\@empty\let\@evenfoot\@empty}
\makeatother
\usepackage{pdfpages}

\usepackage{algorithm}
\usepackage{algpseudocode}
\usepackage{multicol}
\usepackage{tikz}
\usetikzlibrary{positioning,arrows.meta,shapes.geometric,calc}
\usepackage{amsmath}
\usepackage{amssymb}
\usepackage{pgf}
\usepackage{float}
\usepackage{makecell}
\usepackage{afterpage}
\usepackage{placeins}
\usepackage{fontawesome5}
\usepackage{xcolor}
\usepackage{graphicx}
\usepackage{mathtools}

\definecolor{busblue}{RGB}{31,58,147}
\definecolor{dutygreen}{RGB}{39,124,44}

\newcommand{\brackdown}[4]{%
  \draw[thick] (#1,#3) -- (#2,#3);
  \draw[thick] (#1,#3) -- (#1,#3-0.14);
  \draw[thick] (#2,#3) -- (#2,#3-0.14);
  \node[above=1pt] at ({(#1+#2)/2},#3) {#4};}
\newcommand{\brackup}[4]{%
  \draw[thick] (#1,#3) -- (#2,#3);
  \draw[thick] (#1,#3) -- (#1,#3+0.14);
  \draw[thick] (#2,#3) -- (#2,#3+0.14);
  \node[below=1pt] at ({(#1+#2)/2},#3) {#4};}
\newcommand{\relief}[1]{\draw (#1,0) -- (#1,-0.45); \fill (#1,-0.45) circle (0.07);}

\usepackage{booktabs}      
\usepackage{array}         
\usepackage{pdflscape}      
\usepackage{threeparttable}
\usepackage{multirow}
\usepackage{rotating}

\usepackage{pifont}
\usepackage[hidelinks]{hyperref}
\newcommand{\inst}[1]{\texttt{#1}}
\newcommand{\cmark}{\ding{51}}
\newcommand{\xmark}{\ding{55}}

\newtheorem{proposition}{Proposition}
\newtheorem{lemma}{Lemma}

\newcolumntype{L}[1]{>{\raggedright\arraybackslash}p{#1}}
\newcolumntype{C}[1]{>{\centering\arraybackslash}p{#1}}

\begin{document}
\onehalfspacing

\begin{frontmatter}

\title{An Exact Arc-Flow Approach for Integrated Vehicle and Crew Scheduling}

\author[aff1]{Jonas Maximilian Brenker\corref{cor1}}
\ead{jonas.brenker@uni-paderborn.de}

\author[aff1]{Guido Schryen}
\ead{guido.schryen@uni-paderborn.de}

\author[aff2]{Michael R\"omer}
\ead{michael.roemer@uni-bielefeld.de}

\cortext[cor1]{Corresponding author}

\affiliation[aff1]{
  organization={Department of Management Information Systems, Paderborn University},
  addressline={Warburger Stra\ss e 100},
  postcode={33098},
  city={Paderborn},
  country={Germany}
}

\affiliation[aff2]{
  organization={Department of Management Science \& Business Analytics, Bielefeld University},
  addressline={Universit\"atsstra\ss e 25},
  postcode={33615},
  city={Bielefeld},
  country={Germany}
}

\begin{abstract}
Public transport operators must coordinate vehicle and crew schedules
across multiple depots, a task formalized as the integrated
multiple-depot vehicle and crew scheduling problem (MDVCSP), which
determines minimum-cost, mutually compatible schedules for a given set
of timetabled trips. Existing
approaches rely predominantly on heuristics, and exact methods rely on
branch-and-price and remain limited to small instances. To overcome
this limitation, we introduce the first flow-based integer programming
formulation of the classical MDVCSP that represents all feasible duties
implicitly and thus requires no column generation. Time--space networks represent
vehicle scheduling, and state-expanded networks encode the duty rules,
so that every source--sink path is a feasible driver duty. Exact
reductions decrease the size of these networks without changing the set of duties.
Building on the linear programming relaxation, path-reduced cost fixing
restricts the formulation to cores that, together with a single branch
on the number of duties, provably cover every solution up to a given
cost, so that solving a small core can prove optimality.
On established benchmarks with up to 800 trips and four depots, our
method proves optimality for almost all instances and keeps the average gap
of the remaining ones well below 1\%. It improves upon the best-known
solutions across all eight benchmark groups and outperforms a state-of-the-art branch-and-price algorithm on identical hardware by more than an order of magnitude in solution time. We
further apply it to real-world instances from the Netherlands which we
extend to multiple depots.
\end{abstract}

\begin{keyword}
Integer programming \sep transportation \sep vehicle and crew scheduling \sep state-expanded networks \sep reduced-cost fixing
\end{keyword}

\end{frontmatter}

\section{Introduction}\label{sec:Intro}

Vehicle and crew schedules are closely interdependent in public
transport operations, both in urban bus networks
\citep{ibarra2015planning} and in railway systems
\citep{huisman2007column}. Vehicle scheduling assigns timetabled trips to
vehicles stationed at different depots, while crew scheduling covers
the resulting driver-attended activities with feasible duties. The resulting decisions determine
the required fleet size and number of drivers and, consequently, a
large share of total operating costs. Traditionally, the two problems are solved sequentially: vehicle schedules are optimized and fixed first, after which driver duties are constructed to cover them. Although this decomposition keeps each planning stage tractable, prematurely fixing the vehicle schedules restricts the subsequent crew scheduling stage, which typically accounts for the larger share of total costs because crew costs tend to exceed vehicle operating costs~\citep{bodin1983routing}. 

To overcome this limitation, the integrated multiple-depot vehicle and
crew scheduling problem (MDVCSP) determines both schedules
simultaneously, thereby ensuring that the resulting vehicle and crew
schedules are mutually compatible. By considering vehicle and crew schedules jointly, integrated planning has been shown to require fewer drivers than sequential planning~\citep{freling2003models}. Consequently, subsequent research has largely focused on the integrated problem, leading to the development of a broad range of solution approaches \citep{perumal2020review}.

Solution approaches to the MDVCSP comprise heuristic and exact
methods. The dominant heuristic approaches combine
column generation with Lagrangian relaxation or use matheuristic
components and handle instances with several hundred trips, but they
provide no proof of global optimality. Exact approaches to the complete
classical MDVCSP rely on branch-and-price with problem-specific pricing
and branching procedures. The most capable of these considers instances
with up to 160 trips but proves optimality only for a subset of the
smaller instances~\citep{horvath2019computing}. For the multiple-depot
vehicle scheduling problem (MDVSP), by contrast, compact time--space
network formulations can be solved directly with mixed-integer
programming (MIP) solvers~\citep{kliewer2006time}. The MDVCSP, however, still lacks a
flow-based integer programming (IP) formulation that represents all
feasible duties, that can be solved with a standard solver, and
therefore requires no column generation.

This paper addresses this gap by introducing a flow-based reformulation
of the MDVCSP. Rather than enforcing duty rules, such as break rules or
a maximum working time, algorithmically within a pricing step, as in
branch-and-price approaches, we encode them directly in the network
structure. Vehicle scheduling is modeled using time--space networks
(TSNs), while crew scheduling is represented by state-expanded networks
(SENs)~\citep{mellouli2001network,romer2024block}, such that every
path through a crew network corresponds to a feasible duty by
construction. The integrated problem thus becomes a single integer
program over network flows whose size is known in advance, so that no
column generation is required.

In their basic form, however, SENs can become very large and contain
substantial redundancies because different states may encode equivalent
partial solutions. We therefore develop exact reduction techniques that
remove these redundancies while preserving the set of represented
duties. Even after these reductions, the formulation of the largest
benchmark instances contains more than ten million variables, and a
standard MIP solver applied directly to it struggles to solve many
benchmark instances to optimality. We therefore exploit its strong linear programming (LP) relaxation,
whose integrality gap often stems mostly from a fractional number of
duties. Path-reduced costs~\citep{irnich2010path}, which we strengthen for the case of coupled vehicle and crew networks, bound the cost of every solution
that uses a given network edge. Keeping only the network edges whose
bound does not exceed a given cost yields small restricted
formulations, called cores, which together with a single branch on the
number of duties contain every solution up to this cost. If a core is
solved to optimality and its best solution does not exceed this cost,
this solution is globally optimal. With the cost of the best-known
solution as the threshold, the restriction contains every improving
solution. The approach thus relies only on a standard solver and requires no
problem-specific pricing or branching.

The contributions of this paper are as follows. First, we introduce a flow-based IP formulation of the classical MDVCSP
that is the first to represent all feasible duties without enumerating them. It combines depot-specific TSNs with SENs whose source--sink
paths are exactly the feasible duties. Second, we develop exact
reduction techniques that remove 51\% to 64\% of the SEN edges and
60\% to 76\% of the nodes without changing the represented set of
feasible duties. Third, we propose an exact solution approach that combines
path-reduced cost fixing with core restrictions. Since every
duty is a path in an SEN, path-reduced costs, so far used for routing
networks and arc-flow formulations, apply directly to crew scheduling
and remove most crew edges without enumerating duties. We combine the
bounds of the vehicle and crew networks and propagate eliminations
between them, so that every restricted formulation contains all
solutions up to a given cost within its branch on the number of duties.
The same restrictions therefore serve both as
heuristics and as proofs of optimality. The approach branches once
on the number of duties and uses a crew-aware primal heuristic. Finally, we conduct an extensive computational study on 80
established benchmark instances with up to 800 trips and four depots
\citep{huisman2005multiple,steinzen2010time} and on 15 real-world
instances of the Dutch bus operator Qbuzz with up to 646 trips, which
we extend to multiple depots. On the benchmarks, previous exact
approaches prove optimality for only four instances from the smaller
instance groups, whereas our approach proves optimality for 67 of the
80 instances. For comparison, we also evaluate a state-of-the-art branch-and-price approach implemented following \citet{horvath2019computing}, which proves optimality for only 10 of these instances within the same time limits and on identical hardware, all of which our approach solves more than an order of magnitude faster. For the remaining 13 instances, our approach provides tight bounds with average optimality
gaps well below 1\% and improves the best-known combined
vehicle-and-driver requirements across all benchmark groups. On the
real-world instances, it proves optimality for 8 of the 15 instances, compared with 2 for the branch-and-price approach, and solves both of these more than an order of magnitude faster.

The remainder of this paper is organized as follows.
Section~\ref{sec:Literature} reviews the related literature.
Section~\ref{sec:Problem} formally defines the MDVCSP.
Section~\ref{sec:method} introduces our network construction together
with the exact reductions used to keep the resulting networks
tractable. Building on this construction, Section~\ref{sec:model}
presents the integrated formulation and the solution approach based
on path-reduced cost fixing and core restrictions.
Section~\ref{sec:Computational} compares our approach with the state
of the art on benchmark instances, with a branch-and-price algorithm
on identical hardware, and with an unrestricted MIP without
fixing, branching, and cores, and evaluates it on real-world instances. Finally, Section~\ref{sec:Conclusion}
summarizes the main findings, discusses the limitations of the proposed
approach, and outlines directions for future research.

\section{Related Literature}
\label{sec:Literature}

This section reviews integrated approaches to the MDVCSP and the
network formulations and reduction techniques on which our approach
builds. The MDVCSP combines two NP-hard problems, the MDVSP
\citep{bertossi1987some} and the crew scheduling problem (CSP)
\citep{fischetti1989fixed}. A more recent stream of
research considers electric bus fleets with limited driving ranges and
charging requirements, for which we refer to the review of
\citet{perumal2022electric}. This paper focuses on the classical MDVCSP
with conventional vehicles.

Table~\ref{tab:related_literature}, adapted and extended from
\citet{perumal2020review}, provides an overview of selected integrated
approaches and compares their problem variants, vehicle and crew
formulations, solution methods, optimality guarantees, and datasets.
The reported trip size is the largest number of timetabled trips
tested, regardless of whether optimality was proven for the
corresponding instances. The remainder of this section reviews
heuristic and exact approaches to integrated scheduling, compact
network formulations for standard solvers, and LP-based techniques for
reducing large formulations. It concludes with the research gaps that
this paper addresses.

\newsavebox{\relatedLiteratureTableBox}
\afterpage{%
  \clearpage
  \sbox{\relatedLiteratureTableBox}{\rotatebox{-90}{%
  \begin{minipage}{\dimexpr\textheight-2pt\relax}
\expandafter\def\csname @captype\endcsname{table}
\centering
\singlespacing
\scriptsize
\setlength{\tabcolsep}{4pt}
\renewcommand{\arraystretch}{1.10}

\begin{threeparttable}
\vspace*{-\abovecaptionskip}%
\caption{Overview of related literature on integrated vehicle and crew scheduling}
\label{tab:related_literature}

\begin{tabular}{@{}L{3.4cm} C{1.75cm} C{2.9cm} C{3.25cm} C{3.75cm} C{0.85cm} C{0.75cm} C{1.05cm} L{4.4cm}@{}}
\toprule
\multirow{2}{*}{\textbf{Reference}} 
& \multirow{2}{*}{\textbf{Problem}} 
& \multicolumn{2}{c}{\textbf{Modeling Approach}} 
& \multirow{2}{*}{\textbf{Solution Approach}} 
& \multirow{2}{*}{\textbf{Exact}} 
& \multicolumn{2}{c}{\textbf{Dataset}} 
& \multirow{2}{*}{%
  \shortstack{\textbf{Instance Size}\\
  \textit{(up to $n$ trips)}}%
} \\
\cmidrule(lr){3-4}
\cmidrule(lr){7-8}
& & \textbf{VSP} & \textbf{CSP} & & & \textbf{Real} & \textbf{Rand.} & \\
\midrule

\cite{friberg1999exact}
& SD-INT
& SPP
& SPP
& CG + BB + clique cuts
& \cmark
& \xmark
& \xmark
& 30 (synthetic) \\

\cite{haase2001simultaneous}
& SD-INT
& implicit VSP side constraints
& SPP + vehicle constraints
& CG + exact/heuristic BB
& \cmark
& \xmark
& \cmark
& 150 (exact); 350 (heuristic, random) \\

\cite{freling2003models}
& SD-INT
& Quasi-assignment
& SPP
& CG + LR + LH
& \xmark
& \cmark
& \xmark
& 238 (real) \\

\cite{huisman2005multiple} 
& MD-INT  
& MCFP
& SPP/SCP
& CG + LR + LH
& \xmark
& \cmark
& \cmark
& 653 (real); 400 (random, ECOPT) \\

\cite{borndorfer2008bundle} 
& MD-INT
& MCFP
& SPP
& LR + PBM + CG + BB-type
& \xmark
& \cmark
& \cmark
& 1{,}500 (real); 400 (random, ECOPT) \\

\cite{laurent2008simultaneous} 
& SD-INT
& \multicolumn{2}{C{6.15cm}}{CSOP / integrated driver--vehicle assignment}
& GRASP
& \xmark
& \cmark
& \xmark
& 249 (real) \\

\cite{mesquita2008partitioning} 
& MD-INT
& MCFP
& SPP/SCP
& CG + BB on root columns
& \xmark
& \xmark
& \cmark
& 400 (random, ECOPT) \\

\cite{mesquita2009branching} 
& MD-INT
& MCFP
& SPP/SCP
& BB on root columns + exact/heuristic B\&P
& (\cmark)$^{\ast}$
& \cmark
& \cmark
& 238 (real); 100$^{\ast}$/400 (random, ECOPT) \\

\cite{steinzen2010time} 
& MD-INT
& TSN-MCFP
& SPP
& CG + LR + heuristic B\&P
& \xmark
& \xmark
& \cmark
& 640 (random, ECOPT) \\

\cite{kliewer2012multiple} 
& MD-INT-TW
& TSN-MCFP with TW arcs
& SPP
& CG + LR + LH + TW heuristics
& \xmark
& \cmark
& \cmark
& 661 (real); 640 (random, ECOPT) \\

\cite{mesquita2013decomposition}
& MD-INT-R
& MCFP
& SCP
& CG + BB + heuristic Benders
& \xmark
& \cmark
& \cmark
& 280 (real); 200 (random, ECOPT) \\

\cite{horvath2019computing} 
& MD-INT
& TSN-NF / implicit vehicle flow
& SPP
& exact B\&P + primal heuristic
& \cmark
& \xmark
& \cmark
& 160 (random, ECOPT) \\

\cite{himmich2020primal}
& SD-INT
& implicit VSP side constraints
& SPP + vehicle constraints
& PCG for LP relaxation + SPPRC pricing
& \xmark
& \xmark
& \cmark
& 240 (random) \\

\cite{simoes2021matheuristic}
& MD-INT
& TSN-MCFP
& SPP
& ILS + BB + VND
& \xmark
& \cmark
& \cmark
& 934 (real); 800 (random, ECOPT) \\

\cite{amberg2023robust}
& MD-INT-CTS-ROB
& TSN-MCFP + vehicle SPP
& SPP
& CG + LR + LH + $\epsilon$-constraint
& \xmark
& \cmark
& \xmark
& 847 (real) \\

\cite{ge2024revisiting}
& MD-INT-R
& MCFP
& SCP over pregenerated duty pool
& direct MIP solver
& (\cmark)$^{\dagger}$
& \xmark
& \cmark
& 3{,}000 (random) \\

\bottomrule
\end{tabular}

\begin{tablenotes}
\scriptsize
\setlength{\itemsep}{2pt}
\setlength{\multicolsep}{4pt}
\setlength{\columnsep}{16pt}
\item[] \begin{multicols}{2}
\raggedright
\textbf{SD}~=~Single-Depot;\quad
\textbf{MD}~=~Multi-Depot;\quad
\textbf{INT}~=~Integrated;\quad
\textbf{TW}~=~Time Windows;\quad
\textbf{CTS}~=~Controlled Trip Shifting;\quad
\textbf{R}~=~Rostering (days-off patterns);\quad
\textbf{VSP}~=~Vehicle Scheduling Problem;\quad
\textbf{CSP}~=~Crew Scheduling Problem;\quad
\textbf{NF}~=~Network Flow;\quad
\textbf{MCFP}~=~Multi-Commodity Flow Problem;\quad
\textbf{SPP}~=~Set Partitioning Problem;\quad
\textbf{SCP}~=~Set Covering Problem;\quad
\textbf{SPP/SCP}~=~mixed Set Partitioning/Set Covering formulation;\quad
\textbf{CSOP}~=~Constraint Satisfaction and Optimization Problem;\quad
\textbf{TSN}~=~Time--Space Network;\quad
\textbf{TSN-NF}~=~Time--Space Network Flow formulation;\par
\columnbreak
\textbf{SPPRC}~=~Shortest Path Problem with Resource Constraints;\quad
\textbf{CG}~=~Column Generation;\quad
\textbf{PCG}~=~Primal Column Generation;\quad
\textbf{LR}~=~Lagrangian Relaxation;\quad
\textbf{LH}~=~Lagrangian Heuristic;\quad
\textbf{PBM}~=~Proximal Bundle Method;\quad
\textbf{BB}~=~Branch and Bound;\quad
\textbf{ROB}~=~Delay-Robust Scheduling;\quad
\textbf{B\&P}~=~Branch and Price;\quad
\textbf{ILS}~=~Iterated Local Search;\quad
\textbf{VND}~=~Variable Neighborhood Descent;\quad
\textbf{GRASP}~=~Greedy Randomized Adaptive Search Procedure;\quad
\textbf{ECOPT}~=~Erasmus Center for Optimization in Public Transport.
\end{multicols}

\item
\textbf{Exact} indicates whether the paper proposes at least one
globally exact solution approach in principle, independent of whether
all reported computational instances were solved to proven optimality.
\item
$^{\ast}$ Exact B\&P is reported for all real instances up to 238 trips
and for random ECOPT instances up to 100 trips (under relaxed
duty-type assumptions). Larger random instances are solved
heuristically/approximately.
\item
$^{\dagger}$ Exact only with respect to a pregenerated pool of crew
duties, so the full set of feasible duties is not represented.
\end{tablenotes}
\end{threeparttable}%
  \end{minipage}%
  }}%
  \vbox to \textheight{%
    \vfil
    \hbox to \textwidth{\hfil
      \raisebox{\depth}{%
        \ifdim\wd\relatedLiteratureTableBox>\dimexpr\textwidth-0.1pt\relax
          \resizebox*{\dimexpr\textwidth-0.1pt\relax}{\totalheight}{%
            \usebox{\relatedLiteratureTableBox}}%
        \else
          \usebox{\relatedLiteratureTableBox}%
        \fi
      }%
    \hfil}%
    \vfil
  }%
  \clearpage
}

Most approaches for larger instances combine a network flow
formulation of the vehicle-scheduling component with a set-partitioning
or set-covering formulation of the crew-scheduling component. These
models are generally solved by column generation together with
Lagrangian relaxation, branch-and-bound components, or related
heuristic procedures
\citep{freling2003models,huisman2005multiple,borndorfer2008bundle,mesquita2008partitioning}.
Other contributions use constraint programming or primal column
generation \citep{laurent2008simultaneous,himmich2020primal}. For the
MDVCSP, \citet{steinzen2010time} introduce a TSN representation of the
vehicle-scheduling component. Compared with the connection-based
networks used in earlier studies, it substantially reduces the network
size and forms the basis of several subsequent approaches.
\citet{kliewer2012multiple} and \citet{amberg2023robust} solve variants
with trip shifting, in which trips may be shifted within time windows
to reduce costs or to improve the robustness of the schedules.
\citet{simoes2021matheuristic} combine an
exact algorithm for the vehicle-scheduling subproblem with
crew-scheduling heuristics in an iterated local search. Their approach
is the first to address the 800-trip instances of the benchmark family
introduced by \citet{huisman2005multiple}. Integrated planning has also
been extended to multi-day rostering \citep{mesquita2013decomposition}.
These approaches handle instances with several hundred
and, in some cases, more than one thousand trips. Several of them
report lower bounds obtained from Lagrangian or LP relaxations, but
none provides a proof of global optimality.

Exact approaches constitute a much smaller stream of research. The
first of them address the single-depot case and solve set-partitioning
formulations by column generation and branch and bound on instances
with up to 30 \citep{friberg1999exact} and 150 trips
\citep{haase2001simultaneous}. For multiple depots, \citet{mesquita2009branching}
develop an exact branch-and-price variant but evaluate it only on
comparatively small instances and in a setting in which several
standard crew-scheduling restrictions are relaxed.
\citet{horvath2019computing} present the only exact method to date for
the complete classical MDVCSP. Their branch-and-price algorithm builds
on the TSN of \citet{steinzen2010time} and represents vehicle
schedules implicitly, as every integer-feasible crew solution induces a
valid vehicle schedule. It proves optimality only for a subset of the
instances with 80 and 100 trips and for none with more than 100 trips.
The instances solved by exact methods thus remain substantially smaller
than those addressed by heuristics, and all exact methods rely on
problem-specific pricing and branching procedures.

Our approach is related to compact network formulations that are
solved with standard MIP solvers. For the MDVSP,
\citet{kliewer2006time} show that an aggregated TSN formulation enables
large instances to be solved directly with a standard MIP solver.
Such network formulations belong to the broader class of arc-flow
formulations, whose LP relaxations are as strong as those of the
corresponding path formulations but require no column
generation~\citep{delima2022arc}.
\citet{ge2024revisiting} investigate whether an integrated vehicle,
crew, and rostering model can be solved directly with a standard MIP
solver. Their formulation, however, requires a pregenerated set of
crew duties, so that optimality holds only with respect to this pool.
Representing all feasible duties without enumerating them requires
encoding the duty rules in the network itself. SENs achieve this by combining events with resource states, so that every source--sink path satisfies the rules by construction.
They can thus be viewed as arc-flow formulations for driver duties.
Such networks have been used for airline crew
scheduling~\citep{mellouli2001network} and, in a block-based form, for
multi-activity shift scheduling~\citep{romer2024block}.

However, even a compact formulation representing all feasible duties can result
in a substantial model size for realistic instances, which has to be
reduced without losing optimal solutions. \citet{porrmann2021learning}
reduce SENs heuristically by machine learning, which may also remove
optimal solutions. Exact reductions remove only redundancies that leave
the represented duties unchanged, such as states with identical
continuations, which can be merged~\citep[e.g.,][]{bergman2016decision},
or complete bipartite subgraphs, which can be replaced by fewer
edges~\citep[e.g.,][]{lin2000computational}. Our network reductions
combine several steps of this kind. LP-based reduction
techniques additionally remove variables that cannot be part of an
improving solution. The most basic of them, reduced-cost fixing, removes every variable
whose reduced cost exceeds the gap between the upper and the lower
bound. \citet{irnich2010path} strengthen this idea for routing and
scheduling networks. Their path-reduced costs bound the reduced cost of
every path through an arc and therefore eliminate more arcs than the
reduced costs of individual arcs. The same principle eliminates arcs
of the state-space graphs of labeling algorithms for vehicle
routing~\citep{sadykov2021bucket}. \citet{delima2023exact} apply it to
arc-flow formulations of cutting and packing problems and solve the
reduced models with a MIP solver. \citet{baldacci2008exact} apply the
same principle to columns and solve the capacitated vehicle routing
problem exactly by restricting a set-partitioning formulation to all
columns whose reduced cost does not exceed the gap. Core methods give up
this guarantee and restrict a set-covering problem to columns with
small reduced costs, in which they search for good solutions
\citep{caprara1999heuristic}. Kernel search follows a similar idea for
general MIPs and solves a sequence of restricted problems over
variables ranked by their reduced costs~\citep{angelelli2010kernel}.
All of these techniques bound each arc or column on its own, within a
single network or a single set of columns. In the MDVCSP, however, a driver-attended vehicle
arc can only be used together with a duty that covers it, and a crew
edge only together with vehicle flow on its arcs. Bounds that combine
both networks and eliminations that propagate between them can
therefore exclude more vehicle arcs than eliminations on each network
separately. More importantly, a compact formulation in which every
duty is a network path makes path-reduced costs applicable to crew
scheduling without enumerating duties. Our solution approach builds on both observations and uses such bounds for exact elimination and the construction of small cores that, unlike conventional core methods and kernel search, allow us to prove optimality.

Taken together, the literature reveals two gaps. First, exact
approaches that represent the complete set of feasible duties are
limited to relatively small instances, rely on branch-and-price, and
leave many benchmark instances unresolved. To the best of our
knowledge, no new exact method for the complete classical MDVCSP with
conventional vehicles has been proposed since
\citet{horvath2019computing}, and no subsequent contribution has been
evaluated on the established benchmark instances since
\citet{simoes2021matheuristic}. Second, no IP formulation represents
both vehicle schedules and the complete set of feasible crew duties
through network flows without enumerating duties, and the LP-based
reduction techniques above have therefore not been applied to such a
formulation. This paper addresses both gaps.

\section{Problem Definition}
\label{sec:Problem}

The MDVCSP integrates the MDVSP and the CSP. Given a set $\mathcal{T}$
of timetabled trips within a fixed planning horizon, a set $\mathcal{D}$
of depots, travel times between locations, and a set of duty rules, it
determines mutually compatible vehicle and crew schedules of minimum
combined cost. Each trip has a fixed departure time and origin and a
fixed arrival time and destination, and it may in general be operated
only from a subset of the depots.

Two trips can be operated consecutively by the same vehicle if there is
sufficient time to travel from the destination of the first to the
origin of the second. A movement between different locations without
passengers is a deadhead. A pull-out moves a vehicle from its depot to
the first trip of a vehicle block, and a pull-in returns it from the
last trip to the same depot. Trips, deadheads, pull-outs, pull-ins, and
waiting periods are called vehicle activities. A vehicle itinerary is
the sequence of activities of one vehicle during the planning horizon.
It begins and ends at the depot of the vehicle and may comprise several
vehicle blocks. A vehicle schedule is a set of itineraries that covers
every trip exactly once. Its cost consists of a fixed cost per vehicle
and operating costs for travel and waiting outside the depot.

\begin{figure}[!t]
\centering
\resizebox{1\textwidth}{!}{%
\begin{tikzpicture}

\fill[black] (0,0) rectangle (0.65,0.7);
\draw (0,0) rectangle (2.1,0.7);
\node[above] at (0.65,0.7) {\small A};
\relief{0.65}
\node[above] at (2.1,0.7)  {\small B};
\relief{0.00}
\relief{2.1}
\fill[gray!40] (4.4,0) rectangle (5.05,0.7);
\fill[black]   (7.05,0) rectangle (7.5,0.7);
\draw (2.4,0) rectangle (7.5,0.7);
\draw (3.4,0) -- (3.4,0.7);
\draw (4.4,0) -- (4.4,0.7);
\draw (5.05,0) -- (5.05,0.7);
\draw (5.55,0) -- (5.55,0.7);
\relief{2.4}
\node[above] at (2.4,0.7)  {\small B};
\node[above] at (3.4,0.7)  {\small C};
\node[above] at (4.4,0.7)  {\small B};
\relief{4.4}
\node[above] at (5.05,0.7) {\small C};
\node[above] at (5.55,0.7) {\small A};
\relief{5.55}
\node[above] at (7.05,0.7)  {\small B};
\relief{3.4}
\relief{5.05}
\relief{7.05}
\relief{7.5}
\node[rotate=90] at (-0.45,0.35) {\footnotesize DEPOT};
\node[rotate=90] at (8.1,0.35)   {\footnotesize DEPOT};

\fill[black] (8.7,0) rectangle (9.05,0.7);
\draw (8.7,0) rectangle (10.4,0.7);
\node[above] at (9.05,0.7)  {\small B};
\relief{9.05}
\node[above] at (10.4,0.7) {\small A};
\relief{8.7}
\fill[black] (12.0,0) rectangle (12.4,0.7);
\draw (10.7,0) rectangle (12.4,0.7);
\relief{10.4}
\node[above] at (10.7,0.7) {\small A};
\relief{10.7}
\node[above] at (12,0.7) {\small B};
\relief{12}
\relief{12.4}
\node[rotate=90] at (12.85,0.35) {\footnotesize DEPOT};

\brackdown{0}{7.5}{1.55}{\small vehicle block I}
\brackdown{8.7}{12.4}{1.55}{\small vehicle block II}
\brackdown{0}{12.4}{2.55}{\small vehicle itinerary}

\begin{scope}[shift={(6.2,3.65)}, scale=0.9]
    \draw[rounded corners=1pt, fill=black, line width=0.45pt]
        (-0.75,-0.18) rectangle (0.75,0.25);
    \draw[fill=black!80, line width=0.45pt]
        (0.55,-0.18) -- (0.75,-0.18) -- (0.75,0.10) --
        (0.62,0.25) -- (0.55,0.25) -- cycle;
    \draw[fill=white, line width=0.35pt] (-0.55,0.00) rectangle (-0.25,0.18);
    \draw[fill=white, line width=0.35pt] (-0.20,0.00) rectangle ( 0.10,0.18);
    \draw[fill=white, line width=0.35pt] ( 0.15,0.00) rectangle ( 0.45,0.18);
    \draw[fill=white, line width=0.35pt] (0.48,-0.12) rectangle (0.62,0.12);
    \draw[fill=black] (-0.45,-0.18) circle (0.09);
    \draw[fill=black] ( 0.45,-0.18) circle (0.09);
    \draw[fill=white] (-0.45,-0.18) circle (0.04);
    \draw[fill=white] ( 0.45,-0.18) circle (0.04);
\end{scope}

\draw[gray, thick, -{Stealth[length=3mm]}] (-0.6,-1.1) -- (13.3,-1.1);
\node[gray, right] at (13.35,-1.1) {t};
\foreach \x/\t in {0/{6:00}, 3.1/{8:00}, 6.2/{10:00}, 9.3/{12:00}, 12.4/{14:00}}{
  \draw[gray, thick] (\x,-1.0) -- (\x,-1.2);
  \node[gray, below, font=\footnotesize] at (\x,-1.22) {\t};
}
\foreach \x in {1.55, 4.65, 7.75, 10.85}{
  \draw[gray] (\x,-1.04) -- (\x,-1.16);
}

\brackup{0}{3.4}{-2.3}{\small task I}
\brackup{3.5}{5.05}{-2.3}{\small task II}
\brackup{5.15}{7.5}{-2.3}{\small task III}
\brackup{8.7}{12.4}{-2.3}{\small task IV}

\brackup{0}{3.4}{-3.4}{\small piece of work I}
\brackup{3.5}{7.5}{-3.4}{\small piece of work II}
\brackup{8.7}{12.4}{-3.4}{\small piece of work III}

\brackup{0}{3.4}{-4.5}{\small driver duty I}
\node[black] at (1.70,-5.45) {\Large\faUserTie};

\brackup{3.5}{12.4}{-4.5}{\small driver duty II}
\node[black] at (7.95,-5.45) {\Large\faUserTie};

\begin{scope}[yshift=-2cm]
\draw (14.0,-1.6) rectangle (19.6,3.9);

\fill[black] (14.6,2.8) rectangle (15.2,3.4);
\node[above] at (15.2,3.4) {\footnotesize A};
\node[right] at (15.4,3.1) {\footnotesize pull-out to A};

\fill[black] (14.6,1.7) rectangle (15.2,2.3);
\node[above] at (14.6,2.3) {\footnotesize B};
\node[right] at (15.4,2.0) {\footnotesize pull-in from B};

\draw (14.4,0.6) rectangle (15.6,1.2);
\node[above] at (14.4,1.2) {\footnotesize A};
\node[above] at (15.6,1.2) {\footnotesize B};
\node[right] at (15.8,0.9) {\footnotesize trip from A to B};

\fill[gray!40] (14.6,-0.5) rectangle (15.2,0.1);
\draw (14.6,-0.5) rectangle (15.2,0.1);
\node[above] at (14.6,0.1) {\footnotesize B};
\node[above] at (15.2,0.1) {\footnotesize C};
\node[right] at (15.4,-0.2) {\footnotesize deadhead from B to C};

\draw (14.9,-0.8) -- (14.9,-1.25);
\fill (14.9,-1.25) circle (0.07);
\node[right] at (15.4,-1.05) {\footnotesize relief point};
\end{scope}
\end{tikzpicture}%
}
\caption{Illustration of vehicle and crew scheduling. Adapted and modified from \cite{horvath2019computing}.}
\label{fig:vcsp_illustration}
\end{figure}
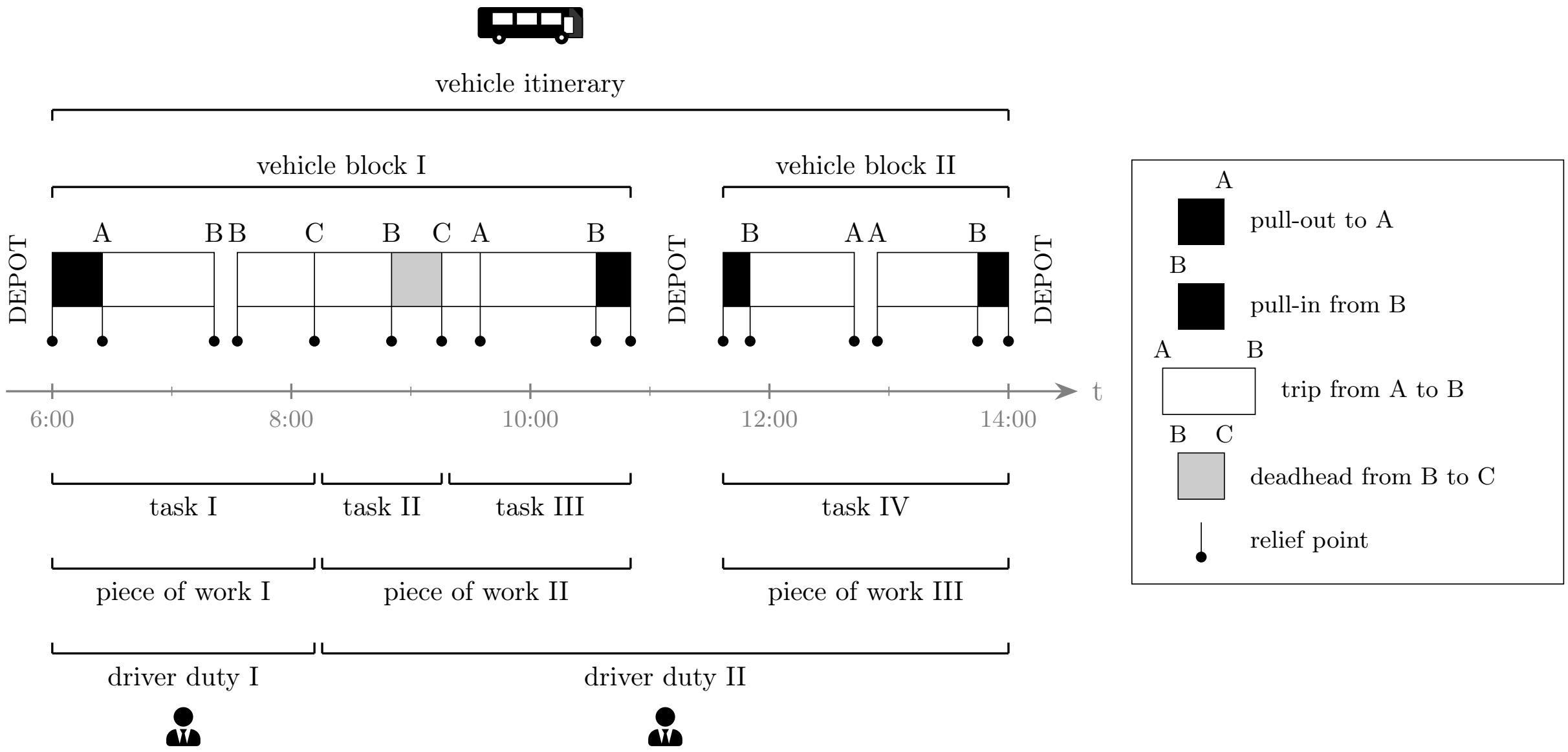

The itineraries induce \emph{driver-attended activities}, namely trips,
pull-outs, pull-ins, deadheads, and waiting outside the depot. A
\emph{relief point} is a location--time pair at which a driver may board
or leave a vehicle. Every departure and arrival event of a trip is a
relief point. A \emph{task} is a sequence of driver-attended activities
on one vehicle between two consecutive relief points and is the smallest
unit of work that can be assigned to a driver. A \emph{piece of work} is
a sequence of consecutive tasks on the same vehicle without a break, and
its length is bounded from below and above. A \emph{duty} is the work of
one driver within the planning day. It consists of one or two pieces of
work, which are separated by a break, a sign-on period before the first
piece, and a sign-off period after the last piece. If a duty begins or
ends at a relief point away from the depot, these periods include the
passive travel between the depot and the relief point.

The working time of a duty is the total length of its pieces of work.
Its spread time extends from the beginning of sign-on to the end of
sign-off. A duty is feasible if it satisfies the restrictions of its
duty type on start and end times, piece lengths, working time, spread
time, and, for two-piece duties, the minimum break
(Section~\ref{sec:sen} and Table~\ref{tab:duty_types}). A crew schedule
is a set of feasible duties. Its cost consists of a fixed cost per duty
and a cost per minute of working time. Vehicle and crew schedules are
compatible if every task induced by the vehicle schedule is covered by
exactly one duty. Figure~\ref{fig:vcsp_illustration} illustrates these
concepts.

\subsection{Assumptions}
\label{sec:Assumptions}

Beyond the duty rules defined above, we adopt
the following assumptions, which are common in the MDVCSP literature
(see, e.g., \citealp{huisman2005multiple},
\citealp{steinzen2010time}, and \citealp{horvath2019computing}).

\begin{description}
\setlength{\itemsep}{1pt}
\item[\normalfont\itshape Rule 1 (Depot assignment of vehicles).] Each
vehicle is assigned to one depot, where its itinerary and each of its
vehicle blocks begin and end. Depot capacities and the numbers of
vehicles per depot are unrestricted.
\item[\normalfont\itshape Rule 2 (Depot return).] A vehicle returns to
its depot whenever the time between consecutive trips suffices for the
travel via the depot. Section~\ref{sec:tsn} specifies this rule,
including its equality cases, together with the waiting and deadhead
options of the vehicles, which follow \citet{steinzen2010time} and
\citet{horvath2019computing}.
\item[\normalfont\itshape Rule 3 (Depot assignment of drivers).] Each
driver is assigned to one depot and works only on vehicles of that
depot. A duty need not begin or end at the depot.
\item[\normalfont\itshape Rule 4 (Continuous attendance).] Outside its
depot, a vehicle requires continuous driver attendance. No driver is
required while the vehicle is at the depot.
\item[\normalfont\itshape Rule 5 (Restricted changeover).] A driver may
change vehicles only during a break.
\end{description}

\section{Network Representations}\label{sec:method}

This section describes the networks underlying our formulation. For
each depot, we construct a TSN following \citet{steinzen2010time}
and a single SEN in
which every source--sink path represents a feasible duty of one of the
duty types. Section~\ref{sec:model} couples both networks through
linking constraints on the driver-attended TSN arcs.

\subsection{Time--Space Network Structure}
\label{sec:tsn}

For each depot $d\in\mathcal{D}$, let $G_d=(V_d,A_d)$ denote the
corresponding TSN. It represents vehicle itineraries that begin and end
at depot $d$ and thereby preserves the vehicle--depot assignment. It
contains only the trips that may be operated from depot $d$.

\medskip
\paragraph*{Vertices and timelines}
Each vertex in $V_d$ represents an event at a specific location and
time. Let $t_i$ denote the time of event $i\in V_d$ and $\ell(i)$ its
location. Every trip that may be operated from depot $d$ induces a
departure vertex at its origin and an arrival vertex at its
destination. Station events with the same location and time share
one vertex. At each station, the vertices are ordered chronologically,
and consecutive vertices are connected by station-waiting arcs.
Following \citet{horvath2019computing} and \citet{steinzen2010time}, each station timeline begins
with its first arrival event. Earlier departure vertices keep their
trip, pull-out, and incoming deadhead arcs but are not connected to
later station events by waiting arcs.

The depot timeline contains the pull-out and pull-in events of depot
$d$, whose times account for the travel between the depot and the
origin or destination of the corresponding trip. As at the stations,
depot events with the same time share one vertex, as in
\citet{horvath2019computing}. Consecutive depot vertices are connected
by depot-waiting arcs, and a circulation arc connects the last depot
vertex to the first. Its flow equals the number of vehicles assigned to
depot $d$.

\begin{figure}[t!]
\centering
\resizebox{\textwidth}{!}{%
\begin{tikzpicture}[
  x=1.1cm, y=1cm,
  vnode/.style={circle, fill=black, inner sep=1.3pt},
  trip/.style={-{Stealth[length=2.8mm]}, line width=1.1pt},
  pull/.style={-{Stealth[length=2.2mm]}, densely dotted, gray, line width=0.8pt},
  wait/.style={-{Stealth[length=2.2mm]}, gray, line width=1.0pt},
  circ/.style={-{Stealth[length=2.2mm]}, dashed, gray, line width=1.0pt},
  dead/.style={-{Stealth[length=2.2mm]}, dash dot, gray, line width=1.0pt},
  triplbl/.style={font=\small, fill=white, inner sep=1pt},
]

\def\yA{6.0}\def\yB{4.5}\def\yC{3.0}\def\yD{1.6}

\foreach \y/\name in {\yA/{station A}, \yB/{station B}, \yC/{station C}, \yD/depot}{
  \draw[gray!45] (5.7,\y) -- (18.3,\y);
  \node[anchor=east, font=\small] at (5.5,\y) {\name};
}

\coordinate (A1) at ( 8.0,\yA);%
\coordinate (A2) at (12.0,\yA);%
\coordinate (A3) at (14.5,\yA);%
\coordinate (B1) at (12.5,\yB);%
\coordinate (B2) at (13.5,\yB);%
\coordinate (B3) at (14.5,\yB);%
\coordinate (B4) at (16.5,\yB);%
\coordinate (C1) at ( 9.5,\yC);%
\coordinate (C2) at (11.5,\yC);%
\coordinate (C3) at (15.0,\yC);%
\coordinate (C4) at (15.5,\yC);%
\foreach \i/\t in {1/6.5, 2/10.0, 3/10.4, 4/10.8, 5/12.4, 6/13.0,
                   7/13.3, 8/13.6, 9/14.3, 10/15.8, 11/16.3, 12/17.3}{
  \coordinate (D\i) at (\t,\yD);
}

\draw[pull] (D1) -- (A1);%
\draw[pull] (D3) -- (C2);%
\draw[pull] (D4) -- (A2);%
\draw[pull] (D5) -- (B2);%
\draw[pull] (D8) -- (B3);%
\draw[pull] (D6) -- (A3);%

\draw[pull] (C1) -- (D2);%
\draw[pull] (B1) -- (D7);%
\draw[pull] (B2) -- (D9);%
\draw[pull] (C3) -- (D10);%
\draw[pull] (C4) -- (D11);%
\draw[pull] (B4) -- (D12);%

\foreach \i [evaluate=\i as \j using int(\i+1)] in {1,...,11}{
  \draw[wait] (D\i) -- (D\j);
}
\draw[wait] (B1) -- (B2);
\draw[wait] (B2) -- (B3);

\draw[dead] (B2) -- (A3);

\draw[circ, rounded corners=14pt] (D12) -- (18.5,\yD) -- (18.5,\yD-1.2) -- (5.6,\yD-1.2) -- (5.6,\yD) -- (D1);

\draw[trip] (A1) -- node[triplbl, pos=0.55, left=2pt, fill = none] {$t_1$} (C1);
\draw[trip] (C2) -- node[triplbl, pos=0.45, right=5pt, fill = none] {$t_2$} (B1);
\draw[trip] (A2) -- node[triplbl, pos=0.45, above=4pt, right = 5pt, fill = none] {$t_3$} (B2);
\draw[trip] (B2) -- node[triplbl, pos=0.55, left=4pt, fill = none]  {$t_4$} (C3);
\draw[trip] (B3) -- node[triplbl, pos=0.55, right=2pt, right = 3pt, fill = none] {$t_5$} (C4);
\draw[trip] (A3) -- node[triplbl, pos=0.45, above=10pt, right= 7pt, fill = none] {$t_6$} (B4);

\foreach \p in {A1,A2,A3,B1,B2,B3,B4,C1,C2,C3,C4}{ \node[vnode] at (\p) {}; }
\foreach \i in {1,...,12}{ \node[vnode] at (D\i) {}; }

\def\yT{\yD-2}
\draw[-{Stealth[length=2.6mm]}] (5.7,\yT) -- (18.6,\yT);
\foreach \t/\lab in {6/{6:00}, 9/{9:00}, 12/{12:00}, 15/{15:00}, 18/{18:00}}{
  \draw (\t,\yT+0.09) -- (\t,\yT-0.09) node[below, font=\small] {\lab};
}
\node[anchor=east, font=\small] at (5.5,\yT) {time};

\begin{scope}[shift={(20.2,2)}]
  \draw (0,-0.55) rectangle (5.3,3.85);
  \draw[trip] (0.4,3.3) -- (1.6,3.3) node[right, black, font=\small, xshift=1mm] {trip arc};
  \draw[pull] (0.4,2.55) -- (1.6,2.55) node[right, black, font=\small, xshift=1mm] {pull-out/in arc};
  \draw[wait] (0.4,1.8) -- (1.6,1.8) node[right, black, font=\small, xshift=1mm] {waiting arc};
  \draw[circ] (0.4,1.05) -- (1.6,1.05) node[right, black, font=\small, xshift=1mm] {circulation arc};
  \draw[dead] (0.4,0.3) -- (1.6,0.3) node[right, black, font=\small, xshift=1mm] {deadhead arc};
\end{scope}

\end{tikzpicture}%
}
\caption{Time--space network for an instance with six timetabled trips, three stations, and a single depot. Adapted and modified from \cite{horvath2019computing}.}
\label{fig:tsn}
\end{figure}
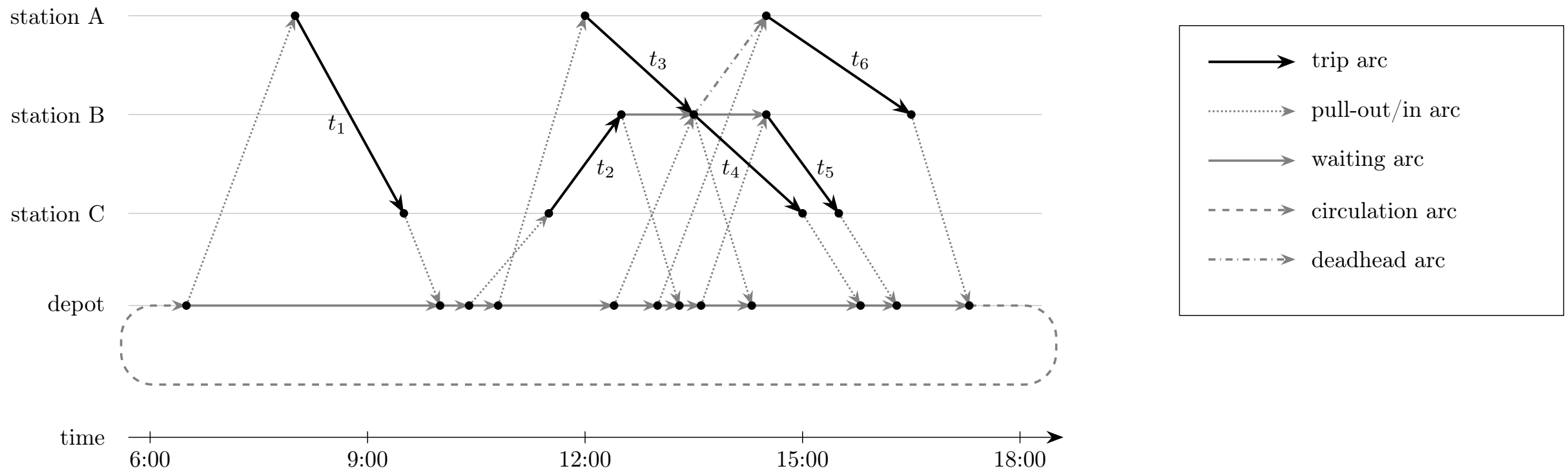

\medskip
\paragraph*{Arc types}
Trip arcs connect the departure and arrival vertices of timetabled
trips, and pull-out and pull-in arcs connect these trip events with the
corresponding depot vertices. Station- and depot-waiting arcs represent
vehicles remaining at the same location, and deadhead arcs represent
movements without passengers between different stations. Following
\citet{steinzen2010time}, each arrival vertex is connected by a
deadhead arc to at most one departure vertex at every other station,
namely the earliest departure that can be reached in time. If this
departure lies on the timeline of the station, later departures at that
station are reached through the timeline. This
avoids the explicit representation of every compatible pair of trips
required in connection-based networks. Figure~\ref{fig:tsn}
illustrates the structure for a single-depot instance.

\medskip
\paragraph*{Depot-return rule}
Station-waiting and deadhead arcs are omitted whenever the direct
continuation is dominated by a continuation via the assigned
depot~\citep{steinzen2010time}. Let $\delta_{\ell\ell'}$ denote the
travel time from location $\ell$ to location $\ell'$, where the depot
$d$ is also a location. For two consecutive vertices $u$ and $v$ at
station $\ell$, the station-waiting arc from $u$ to $v$ is omitted if
$t_v-t_u\geq\delta_{\ell d}+\delta_{d\ell}$. For an arrival vertex $u$
at station $\ell$ and the earliest reachable departure vertex $v$ at
station $\ell'$, the deadhead arc is omitted if
$t_v-t_u>\delta_{\ell d}+\delta_{d\ell'}$. Equality thus removes a
station-waiting arc but not a deadhead arc.

\medskip
\paragraph*{Costs and capacities}
Each arc $a\in A_d$ has a nonnegative vehicle cost $c_a^V$ and a
capacity $u_a$. Travel and waiting outside the depot incur costs
proportional to their duration, depot-waiting arcs are cost-free, and
the fixed vehicle cost is assigned to the circulation arc. Trip arcs
have unit capacity. Pull-out and pull-in arcs have a capacity equal to
the number of trips that depart from or arrive at their station vertex.
All other arcs have capacity $|\mathcal{T}|$. This capacity excludes
no optimal solution, since every vehicle with at least one vehicle
block uses a pull-out arc, the capacities of the pull-out arcs sum to
at most $|\mathcal{T}|$, and a vehicle without a vehicle block can be
removed. Let $\widetilde{A}_d\subseteq A_d$ denote the set
of driver-attended arcs. It comprises all trip, pull-out, pull-in,
deadhead, and station-waiting arcs and excludes depot-waiting and
circulation arcs.

\subsection{State-Expanded Network for Crew Scheduling}
\label{sec:sen}

The TSNs represent feasible vehicle movements but do not track the
information needed to decide whether a sequence of driver-attended
activities forms a feasible duty. Duty-based formulations enumerate
feasible duties and introduce one variable per duty. We instead
represent feasible duties as paths in an SEN~\citep{romer2024block}.

For each depot $d\in\mathcal{D}$, we construct one crew network
$G^S_d=(V^S_d,E^S_d)$ for all duty types. Its nodes combine a TSN event
with the resource values of a partial duty, so that one event may
correspond to several nodes. A source $o_d$ and a sink $z_d$ mark the
beginning and end of every duty, and the flow leaving $o_d$ equals the
number of duties of depot $d$. Operational edges
$e\in E^{S,\mathrm{op}}_d$ represent driver-attended TSN arcs, and
every operational edge covers exactly one arc. We denote by
$\rho(e)\subseteq\widetilde{A}_d$ the set of arcs covered by edge $e$,
which contains this arc for operational edges. All other edges are
auxiliary, represent sign-on, sign-off, and breaks, and cover no
arc, that is, $\rho(e)=\emptyset$. The source--sink paths of
$G^S_d$ represent exactly the feasible duties of drivers assigned to
depot $d$.

\medskip
\paragraph*{Sign-on and sign-off}
Following \citet{horvath2019computing}, a duty that begins with a
pull-out has a sign-on duration of $\alpha_d(i)=10$ minutes. At a
relief point $i$, the sign-on duration is
$\alpha_d(i)=15+\delta_{d\ell(i)}$ minutes, which comprises a fixed
sign-on period and the passive travel from the depot. Similarly, a duty
ending with a pull-in has a sign-off duration of $\sigma_d(j)=5$
minutes, and a duty ending at a relief point $j$ has
$\sigma_d(j)=15+\delta_{\ell(j)d}$ minutes. Sign-on and sign-off count toward
the spread time but not toward the working time or the piece lengths.

\medskip
\paragraph*{Duty types}
Following \citet{huisman2005multiple}, we distinguish the five duty
types summarized in Table~\ref{tab:duty_types}. Tripper duties consist
of one piece of work, whereas Early, Day, Late, and Split duties
consist of two pieces separated by a break. Every piece has a length
between $P_{\min}$ and $P_{\max}$. Early, Day, and Late duties share
their bounds on break duration, spread time, and working time and
differ only in their start and end windows. We therefore treat them as
one duty class whose latest end $E(D)$ depends on the duty start $D$.
It equals 16:30 for $D<$ 8:00 and 18:14 for 8:00 $\leq D<$ 13:15, and
no latest end applies for $D\geq$ 13:15. A duty belongs to this class
if and only if it is feasible for at least one of the three types.
Since duty costs do not depend on the type, this aggregation is exact,
and each such duty is represented once instead of up to three times.
For Split duties, the latest end is 19:30 for every start. We refer to
the two two-piece classes, Early/Day/Late (EDL) and Split (S), by
$k\in\{\mathrm{EDL},\mathrm{S}\}$ and
denote their minimum break duration, maximum spread time, maximum
working time, and latest end by $B_k$, $L_k$, $W_k$, and $E_k(D)$.

\medskip
\paragraph*{First pieces and one-piece duties}
Pieces of work are expanded forward from their start. A forward state
\begin{equation}
p=(i,w_1,\alpha)
\label{eq:prefix_state}
\end{equation}
consists of the current TSN event $i$, the length $w_1$ of the current
piece, and the sign-on duration $\alpha$ of the duty. For every relief
point and every depot vertex $i$, a sign-on edge connects $o_d$ with
the initial state $(i,0,\alpha_d(i))$. Traversing a driver-attended arc
$a=(i,j)$ with duration $\Delta_a$ induces the transition
\begin{equation}
(i,w_1,\alpha)\longrightarrow(j,w_1+\Delta_a,\alpha),
\label{eq:prefix_transition}
\end{equation}
provided that $w_1+\Delta_a\leq P_{\max}$. The resulting operational
edge $e$ covers the single arc $a$, that is, $\rho(e)=\{a\}$. Since the arcs of a piece of work follow each other without gaps in
time, all states reached from the same initial state share the duty
start $D(p)=t_i-w_1-\alpha$. A forward state at a relief point or a
depot vertex with $w_1\geq P_{\min}$ completes a piece. It is
connected to $z_d$ by a sign-off edge, which completes a Tripper duty,
and it serves as a break-start state for both two-piece classes.
Tripper duties are subject to the piece-length bounds only. The forward
pieces are therefore generated once and shared by all duty types.
Since pieces start and end at relief points or depot vertices, this
covers the four piece variants of
\citet{steinzen2010time}.

\medskip
\paragraph*{Second pieces}
Second pieces are expanded backward from their end. A backward state
\begin{equation}
s=(j,w_2,\sigma)
\label{eq:suffix_state}
\end{equation}
consists of the current TSN event $j$, the length $w_2$ of the piece
from $j$ to its end, and the sign-off duration $\sigma$ of the duty. For
every relief point and every depot vertex $h$, the state
$(h,0,\sigma_d(h))$ is connected to $z_d$ by a sign-off edge. Extending
a state $(j,w_2,\sigma)$ backward across a driver-attended arc
$a=(i,j)$ yields the predecessor $(i,w_2+\Delta_a,\sigma)$, and the
operational edge keeps the direction of $a$:
\begin{equation}
(i,w_2+\Delta_a,\sigma)\longrightarrow(j,w_2,\sigma),
\label{eq:suffix_transition}
\end{equation}
provided that $w_2+\Delta_a\leq P_{\max}$. All states of one backward
expansion share the duty end $F(s)=t_j+w_2+\sigma$. A backward state at
a relief point or a depot vertex with $w_2\geq P_{\min}$ is a
break-end state. The second pieces are generated once and shared by
both two-piece classes. Forward and backward states are thus defined
symmetrically. Each stores the piece length on its side of the break
and the sign-on or sign-off duration, which together with the event
time determine the duty start or the duty end. 

A purely forward construction would replicate the same second-piece
continuations for every first piece and break that can precede them.
The backward expansion represents each second piece once and shares it
among all compatible first pieces.

\medskip
\paragraph*{Break joins}
A break-start state $p=(i,w_1,\alpha)$ and a break-end state
$s=(j,w_2,\sigma)$ form a feasible duty of class $k$ if and only if
\begin{subequations}
\label{eq:break_join_conditions}
\begin{align}
t_j-t_i &\geq B_k, \label{eq:break_min}\\
w_1+w_2 &\leq W_k, \label{eq:break_work}\\
F(s) &\leq \min\bigl\{D(p)+L_k,\;E_k(D(p))\bigr\}. \label{eq:break_end}
\end{align}
\end{subequations}
Condition~\eqref{eq:break_min} enforces the minimum break,
\eqref{eq:break_work} the maximum working time, and
\eqref{eq:break_end} both the maximum spread time and the latest end.
The latest end has to be checked at the join, because the second
pieces are shared by both two-piece classes and because $E_k$ depends on
the duty start, which only the first piece determines. Following
\citet{horvath2019computing}, the full interval $t_j-t_i$ counts as
break, and no transfer time is imposed when the break connects events
at different stations. The driver may change vehicles during the break
if both vehicles are assigned to depot $d$. For each class, every
compatible pair $(p,s)$ is connected by exactly one path of
auxiliary edges, which Section~\ref{sec:sen_reduction} describes.

\begin{figure*}[t!]
\centering
\resizebox{\textwidth}{!}{%
\begin{tikzpicture}[
  x=0.97cm,
  y=1cm,
  state/.style={
    circle,
    draw=black,
    fill=white,
    line width=0.65pt,
    minimum size=8mm,
    inner sep=0pt,
    font=\scriptsize
  },
  terminal/.style={
    circle,
    draw=black,
    fill=black!12,
    text=black,
    line width=0.65pt,
    minimum size=8mm,
    inner sep=0pt,
    font=\scriptsize
  },
  operational/.style={
    -{Stealth[length=2.1mm,width=1.35mm]},
    draw=black,
    line width=0.8pt,
    shorten <=4.1mm,
    shorten >=4.1mm
  },
  breakedge/.style={
    -{Stealth[length=2.0mm,width=1.3mm]},
    draw=black,
    line width=0.75pt,
    dashed,
    shorten <=4.1mm,
    shorten >=4.1mm
  },
  candidate/.style={
    -{Stealth[length=1.9mm,width=1.2mm]},
    draw=black!55,
    line width=0.7pt,
    densely dotted,
    shorten <=4.1mm,
    shorten >=4.1mm
  },
  auxiliary/.style={
    -{Stealth[length=1.9mm,width=1.2mm]},
    draw=black,
    line width=0.65pt,
    dash dot
  },
  construction/.style={
    -{Stealth[length=2.0mm,width=1.25mm]},
    draw=black!65,
    line width=0.65pt
  },
  tuple/.style={
    font=\scriptsize,
    align=center,
    fill=white,
    inner sep=1pt
  },
  edgelabel/.style={
    font=\scriptsize,
    fill=white,
    inner sep=1.2pt
  }
]

\draw[black!35,line width=0.55pt] (-0.1,2.0) -- (15.2,2.0);
\draw[black!35,line width=0.55pt] (-0.1,0.0) -- (15.2,0.0);
\node[anchor=east,font=\small] at (-0.25,2.0) {station A};
\node[anchor=east,font=\small] at (-0.25,0.0) {station B};

\coordinate (P10) at (1.5,2.0);
\coordinate (P20) at (3.5,2.0);
\coordinate (P1)  at (4.5,0.0);
\coordinate (P2)  at (7.0,0.0);
\coordinate (S1)  at (9.0,0.0);
\coordinate (S2)  at (11.5,0.0);
\coordinate (S10) at (12.0,2.0);
\coordinate (S20) at (14.5,2.0);

\node[terminal] (source) at (0.0,3.25) {$o_{d}$};
\node[terminal] (sink) at (16.0,3.25) {$z_{d}$};

\node[state] (s10node) at (S10) {$s_1^0$};

\draw[construction] (1.35,4.05) --
  node[above,font=\footnotesize] {forward expansion of the first piece}
  (6.65,4.05);

\draw[construction] (14.65,4.05) --
  node[above,font=\footnotesize] {backward expansion of the second piece}
  (9.35,4.05);

\draw[auxiliary]
  (source.south)
  to[out=-55,in=165,looseness=0.85]
  ($(P10)+(-0.38,0.10)$);

\draw[auxiliary]
  (source.east)
  to[out=0,in=135,looseness=0.95]
  ($(P20)+(-0.29,0.28)$);

\draw[auxiliary]
  ($(S10)+(0.29,0.28)$)
  to[out=45,in=180,looseness=0.9]
  (sink.west);

\draw[auxiliary]
  ($(S20)+(0.36,0.23)$)
  .. controls +(0.46,0.08) and +(-0.15,-0.26) ..
  (sink.240);

\draw[operational] (P10) --
  node[edgelabel,above,sloped]
  {$a_1,\ \Delta_{a_1}=30$}
  (P1);

\draw[operational] (P20) --
  node[edgelabel,above,sloped]
  {$a_2,\ \Delta_{a_2}=35$}
  (P2);

\draw[operational] (S1) --
  node[edgelabel,above,sloped]
  {$a_3,\ \Delta_{a_3}=30$}
  (S10);

\draw[operational] (S2) --
  node[edgelabel,above,sloped]
  {$a_4,\ \Delta_{a_4}=30$}
  (S20);

\draw[breakedge] (P1)
  to[out=-60,in=232,looseness=0.85]
  node[edgelabel,pos=0.48,below,yshift=-5pt]
  {$b=45$}
  (S1);

\draw[breakedge] (P1)
  to[out=-63,in=243,looseness=1.05]
  node[edgelabel,pos=0.53,below,yshift=-5pt]
  {$b=70$}
  (S2);

\draw[breakedge] (P2)
  to[out=-55,in=243,looseness=0.85]
  node[edgelabel,pos=0.52,below,yshift=-5pt]
  {$b=45$}
  (S2);

\draw[candidate] (P2)
  to[out=62,in=118,looseness=1.05]
  node[edgelabel,pos=0.50,above,yshift=3pt]
  {$b=20<B_k$ \xmark}
  (S1);

\node[state] at (P10) {$p_1^0$};
\node[state] at (P20) {$p_2^0$};
\node[state] at (P1)  {$p_1$};
\node[state] at (P2)  {$p_2$};
\node[state] at (S1)  {$s_1$};
\node[state] at (S2)  {$s_2$};
\node[state] at (S10) {$s_1^0$};
\node[state] at (S20) {$s_2^0$};

\node[tuple,anchor=south west]
  at ($(P10)+(-0.75,0.45)$)
  {$(i_1,0,15)$};

\node[tuple,anchor=south west]
  at ($(P20)+(0.14,0.40)$)
  {$(i_3,0,15)$};

\node[tuple,anchor=north east]
  at ($(P1)+(0.1,-0.42)$)
  {$(i_2,30,15)$};

\node[tuple,anchor=north west]
  at ($(P2)+(-1.25,-0.42)$)
  {$(i_4,35,15)$};

\node[tuple,anchor=north east]
  at ($(S1)+(1.2,-0.42)$)
  {$(j_1,30,15)$};

\node[tuple,anchor=north west]
  at ($(S2)+(-0.15,-0.42)$)
  {$(j_2,30,15)$};

\node[tuple,anchor=south east]
  at ($(S10)+(-0.14,0.40)$)
  {$(h_1,0,15)$};

\node[tuple,anchor=south east]
  at ($(S20)+(+0.85,-0.85)$)
  {$(h_2,0,15)$};

\draw[
  black!65,
  -{Stealth[length=2.3mm]},
  line width=0.65pt
]
  (-0.1,-2.75) -- (16.55,-2.75);

\foreach \x/\lab in {
  0/{07:00},
  3/{07:30},
  6/{08:00},
  9/{08:30},
  12/{09:00},
  15/{09:30}
}{
  \draw[black!65] (\x,-2.68) -- (\x,-2.82);
  \node[below,font=\scriptsize] at (\x,-2.84) {\lab};
}

\node[anchor=east,font=\small] at (-0.25,-2.75) {time};

\end{tikzpicture}
}

\caption{State-expanded network for two-piece duties of the EDL class. Forward states are
labeled $(i,w_1,\alpha)$ and backward states $(j,w_2,\sigma)$, and the
superscript $0$ marks states adjacent to sign-on or sign-off. Solid edges
are operational, dash-dotted edges represent sign-on and sign-off, and
dashed edges show feasible break joins, each realized by one path through
the break layer. The dotted edge is an infeasible join and not part of the
network. The arrows above the network indicate the expansion directions.}
\label{fig:sen-paths}
\end{figure*}
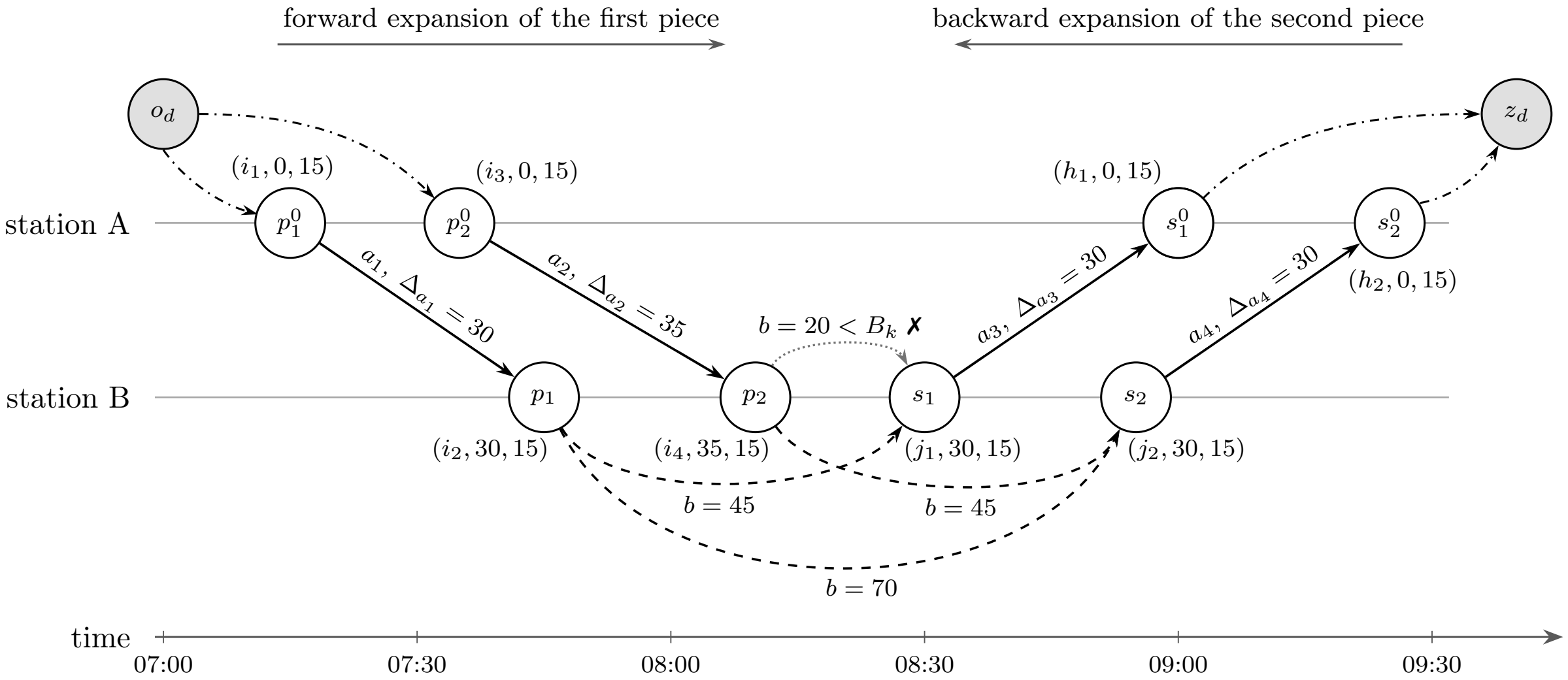

Figure~\ref{fig:sen-paths} illustrates the construction. The forward
expansion generates the break-start states $p_1$ and $p_2$, and the
backward expansion generates the break-end states $s_1$ and $s_2$. The
joins $p_1\rightarrow s_1$, $p_1\rightarrow s_2$, and
$p_2\rightarrow s_2$ satisfy the break conditions, whereas
$p_2\rightarrow s_1$ violates the minimum break duration. Each feasible
join combines a first and a second piece into a source--sink duty path.

\subsection{Exact Network Reductions for Computational Tractability}
\label{sec:sen_reduction}

Many states of the expansion differ only in resource values that do
not affect any feasible continuation. We therefore reduce the SENs in
two stages, during the construction of the break joins and afterwards
on the constructed network. Every reduction preserves the set of TSN
arc sequences represented by the source--sink paths. Since crew costs
depend only on these sequences, the formulation in
Section~\ref{sec:model} keeps its feasible solutions and their costs.

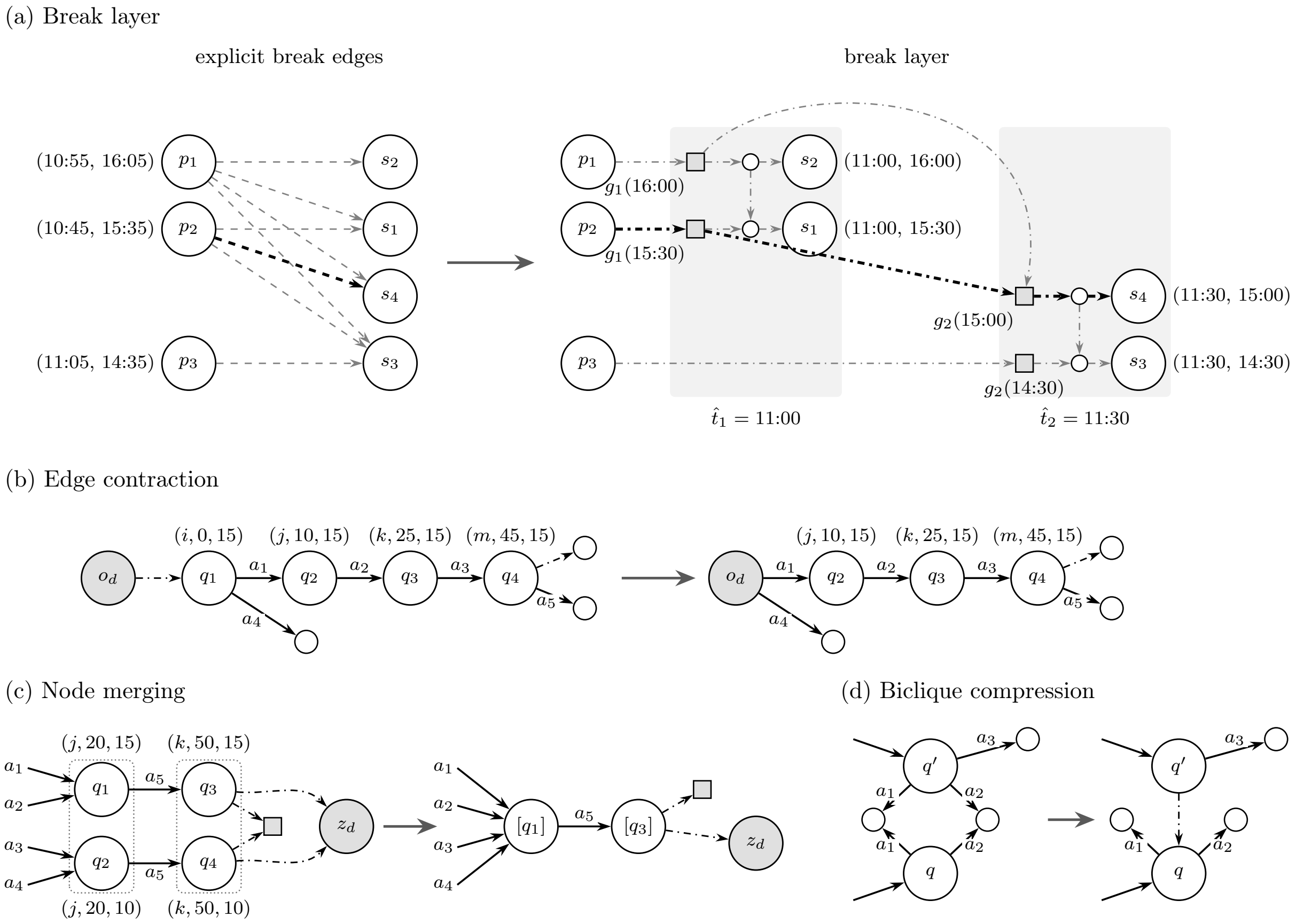
\begin{figure}[t!]
\centering
\resizebox{\textwidth}{!}{%
\begin{tikzpicture}[
  x=1cm,
  y=1cm,
  state/.style={circle, draw=black, fill=white, line width=0.65pt,
    minimum size=8mm, inner sep=0pt, font=\scriptsize},
  terminal/.style={circle, draw=black, fill=black!12, line width=0.65pt,
    minimum size=8mm, inner sep=0pt, font=\scriptsize},
  gridnode/.style={rectangle, draw=black, fill=black!12, line width=0.6pt,
    minimum size=2.6mm, inner sep=0pt},
  chainnode/.style={circle, draw=black, fill=white, line width=0.6pt,
    minimum size=2.4mm, inner sep=0pt},
  othernode/.style={circle, draw=black, fill=white, line width=0.6pt,
    minimum size=3.4mm, inner sep=0pt},
  operational/.style={-{Stealth[length=2.1mm,width=1.35mm]}, draw=black,
    line width=0.8pt},
  auxiliary/.style={-{Stealth[length=1.9mm,width=1.2mm]}, draw=black,
    line width=0.65pt, dash dot},
  layeredge/.style={-{Stealth[length=1.8mm,width=1.15mm]}, draw=black!50,
    line width=0.6pt, dash dot},
  layerpath/.style={-{Stealth[length=2.1mm,width=1.35mm]}, draw=black,
    line width=1.25pt, dash dot},
  breakedge/.style={-{Stealth[length=1.9mm,width=1.2mm]}, draw=black!50,
    line width=0.6pt, dashed},
  breakpath/.style={-{Stealth[length=2.1mm,width=1.35mm]}, draw=black,
    line width=1.25pt, dashed},
  equivalent/.style={draw=black!55, line width=0.55pt, densely dotted,
    rounded corners=3pt},
  transform/.style={-{Stealth[length=3mm,width=2.4mm]}, draw=black!65,
    line width=1.1pt},
  band/.style={fill=black!5, draw=none, rounded corners=2pt},
  edgelabel/.style={font=\scriptsize, fill=white, inner sep=1pt},
  tuple/.style={font=\scriptsize, inner sep=1pt},
  panel/.style={font=\small, anchor=west, inner sep=0pt},
  part/.style={font=\footnotesize, inner sep=0pt}
]

\node[panel] at (-2.75,5.15) {(a) Break layer};
\node[part] at (1.5,4.55) {explicit break edges};

\node[state] (ep1) at (0,3) {$p_1$};
\node[state] (ep2) at (0,2) {$p_2$};
\node[state] (ep3) at (0,0) {$p_3$};
\node[state] (es2) at (3,3) {$s_2$};
\node[state] (es1) at (3,2) {$s_1$};
\node[state] (es4) at (3,1) {$s_4$};
\node[state] (es3) at (3,0) {$s_3$};

\node[tuple,anchor=east] at ($(ep1.west)+(-0.05,0)$) {$(10{:}55,\,16{:}05)$};
\node[tuple,anchor=east] at ($(ep2.west)+(-0.05,0)$) {$(10{:}45,\,15{:}35)$};
\node[tuple,anchor=east] at ($(ep3.west)+(-0.05,0)$) {$(11{:}05,\,14{:}35)$};

\draw[breakedge] (ep1) -- (es2);
\draw[breakedge] (ep1) -- (es1);
\draw[breakedge] (ep1) -- (es4);
\draw[breakedge] (ep1) -- (es3);
\draw[breakedge] (ep2) -- (es1);
\draw[breakedge] (ep2) -- (es3);
\draw[breakpath] (ep2) -- (es4);
\draw[breakedge] (ep3) -- (es3);

\draw[transform] (3.85,1.5) -- (5.15,1.5);

\begin{scope}[shift={(5.95,0)}]
\node[part] at (4.6,4.55) {break layer};

\fill[band] (1.22,-0.5) rectangle (3.78,3.52);
\fill[band] (6.12,-0.5) rectangle (8.68,3.52);
\node[tuple] at (2.5,-0.8) {$\hat t_1=11{:}00$};
\node[tuple] at (7.4,-0.8) {$\hat t_2=11{:}30$};

\node[state] (p1) at (0,3) {$p_1$};
\node[state] (p2) at (0,2) {$p_2$};
\node[state] (p3) at (0,0) {$p_3$};

\node[gridnode] (g1a) at (1.6,3) {};
\node[gridnode] (g1b) at (1.6,2) {};
\node[chainnode] (c1a) at (2.42,3) {};
\node[chainnode] (c1b) at (2.42,2) {};
\node[state] (s2) at (3.3,3) {$s_2$};
\node[state] (s1) at (3.3,2) {$s_1$};

\node[gridnode] (g2a) at (6.5,1) {};
\node[gridnode] (g2b) at (6.5,0) {};
\node[chainnode] (c2a) at (7.32,1) {};
\node[chainnode] (c2b) at (7.32,0) {};
\node[state] (s4) at (8.2,1) {$s_4$};
\node[state] (s3) at (8.2,0) {$s_3$};

\node[tuple,anchor=west] at ($(s2.east)+(0.05,0)$) {$(11{:}00,\,16{:}00)$};
\node[tuple,anchor=west] at ($(s1.east)+(0.05,0)$) {$(11{:}00,\,15{:}30)$};
\node[tuple,anchor=west] at ($(s4.east)+(0.05,0)$) {$(11{:}30,\,15{:}00)$};
\node[tuple,anchor=west] at ($(s3.east)+(0.05,0)$) {$(11{:}30,\,14{:}30)$};

\node[tuple,anchor=north east] at ($(g1a.south west)+(0.03,-0.05)$) {$g_1(16{:}00)$};
\node[tuple,anchor=north east] at ($(g1b.south west)+(0.03,-0.05)$) {$g_1(15{:}30)$};
\node[tuple,anchor=north east] at ($(g2a.south west)+(0.03,-0.05)$) {$g_2(15{:}00)$};
\node[tuple,anchor=north] at ($(g2b.south)+(0,-0.06)$) {$g_2(14{:}30)$};

\draw[layeredge] (p1) -- (g1a);
\draw[layerpath] (p2) -- (g1b);
\draw[layeredge] (p3) -- (g2b);

\draw[layeredge] (g1a) .. controls (2.75,4.35) and (7.1,4.3) .. (g2a);
\draw[layerpath] (g1b) -- (g2a);

\draw[layeredge] (g1a) -- (c1a);
\draw[layeredge] (g1b) -- (c1b);
\draw[layerpath] (g2a) -- (c2a);
\draw[layeredge] (g2b) -- (c2b);

\draw[layeredge] (c1a) -- (c1b);
\draw[layeredge] (c2a) -- (c2b);
\draw[layeredge] (c1a) -- (s2);
\draw[layeredge] (c1b) -- (s1);
\draw[layerpath] (c2a) -- (s4);
\draw[layeredge] (c2b) -- (s3);
\end{scope}

\node[panel] at (-2.75,-1.75) {(b) Edge contraction};
\begin{scope}[shift={(-1.2,-3.2)}]
\node[terminal] (bo) at (0,0) {$o_d$};
\node[state] (bq1) at (1.5,0) {$q_1$};
\node[state] (bq2) at (3.0,0) {$q_2$};
\node[state] (bq3) at (4.5,0) {$q_3$};
\node[state] (bq4) at (6.0,0) {$q_4$};
\node[othernode] (bx) at (2.95,-0.95) {};
\node[othernode] (by1) at (7.1,0.45) {};
\node[othernode] (by2) at (7.1,-0.45) {};

\node[tuple,anchor=south] at ($(bq1.north)+(0,0.03)$) {$(i,0,15)$};
\node[tuple,anchor=south] at ($(bq2.north)+(0,0.03)$) {$(j,10,15)$};
\node[tuple,anchor=south] at ($(bq3.north)+(0,0.03)$) {$(k,25,15)$};
\node[tuple,anchor=south] at ($(bq4.north)+(0,0.03)$) {$(m,45,15)$};

\draw[auxiliary] (bo) -- (bq1);
\draw[operational] (bq1) -- node[edgelabel,above=1pt] {$a_1$} (bq2);
\draw[operational] (bq2) -- node[edgelabel,above=1pt] {$a_2$} (bq3);
\draw[operational] (bq3) -- node[edgelabel,above=1pt] {$a_3$} (bq4);
\draw[operational] (bq1) -- node[edgelabel,below left=-1pt] {$a_4$} (bx);
\draw[auxiliary] (bq4) -- (by1);
\draw[operational] (bq4) -- node[edgelabel,below left=-2pt,pos=0.55] {$a_5$} (by2);

\draw[transform] (7.65,0) -- (8.75,0);

\node[terminal] (bo') at (9.35,0) {$o_d$};
\node[state] (bq2') at (10.85,0) {$q_2$};
\node[state] (bq3') at (12.35,0) {$q_3$};
\node[state] (bq4') at (13.85,0) {$q_4$};
\node[othernode] (bx') at (10.8,-0.95) {};
\node[othernode] (by1') at (14.95,0.45) {};
\node[othernode] (by2') at (14.95,-0.45) {};
\node[tuple,anchor=south] at ($(bq2'.north)+(0,0.03)$) {$(j,10,15)$};
\node[tuple,anchor=south] at ($(bq3'.north)+(0,0.03)$) {$(k,25,15)$};
\node[tuple,anchor=south] at ($(bq4'.north)+(0,0.03)$) {$(m,45,15)$};

\draw[operational] (bo') -- node[edgelabel,above=1pt] {$a_1$} (bq2');
\draw[operational] (bq2') -- node[edgelabel,above=1pt] {$a_2$} (bq3');
\draw[operational] (bq3') -- node[edgelabel,above=1pt] {$a_3$} (bq4');
\draw[operational] (bo') -- node[edgelabel,below left=-1pt] {$a_4$} (bx');
\draw[auxiliary] (bq4') -- (by1');
\draw[operational] (bq4') -- node[edgelabel,below left=-2pt,pos=0.55] {$a_5$} (by2');
\end{scope}

\node[panel] at (-2.75,-4.9) {(c) Node merging};
\begin{scope}[shift={(-2.3,-7.45)}]
\node[state] (cq1) at (1.0,1.1) {$q_1$};
\node[state] (cq2) at (1.0,0) {$q_2$};
\node[state] (cq3) at (2.6,1.1) {$q_3$};
\node[state] (cq4) at (2.6,0) {$q_4$};
\node[gridnode] (cg) at (3.55,0.55) {};
\node[terminal] (cz) at (4.65,0.55) {$z_d$};

\draw[equivalent] (0.52,-0.44) rectangle (1.48,1.54);
\draw[equivalent] (2.12,-0.44) rectangle (3.08,1.54);

\node[tuple,anchor=south] at (1.0,1.6) {$(j,20,15)$};
\node[tuple,anchor=north] at (1.0,-0.5) {$(j,20,10)$};
\node[tuple,anchor=south] at (2.6,1.6) {$(k,50,15)$};
\node[tuple,anchor=north] at (2.6,-0.5) {$(k,50,10)$};

\draw[operational] (-0.1,1.42) node[edgelabel,anchor=east] {$a_1$} -- (cq1);
\draw[operational] (-0.1,0.86) node[edgelabel,anchor=east] {$a_2$} -- (cq1);
\draw[operational] (-0.1,0.24) node[edgelabel,anchor=east] {$a_3$} -- (cq2);
\draw[operational] (-0.1,-0.32) node[edgelabel,anchor=east] {$a_4$} -- (cq2);
\draw[operational] (cq1) -- node[edgelabel,above=1pt] {$a_5$} (cq3);
\draw[operational] (cq2) -- node[edgelabel,below=1pt] {$a_5$} (cq4);
\draw[auxiliary] (cq3) -- (cg);
\draw[auxiliary] (cq4) -- (cg);
\draw[auxiliary] (cq3) to[out=-5,in=135] (cz);
\draw[auxiliary] (cq4) to[out=5,in=-135] (cz);

\draw[transform] (5.2,0.55) -- (6.0,0.55);

\node[state] (cm1) at (7.4,0.55) {$[q_1]$};
\node[state] (cm3) at (9.0,0.55) {$[q_3]$};
\node[gridnode] (cg') at (9.95,1.1) {};
\node[terminal] (cz') at (10.75,0.3) {$z_d$};

\draw[operational] (6.3,1.42) node[edgelabel,anchor=east] {$a_1$} -- (cm1);
\draw[operational] (6.3,0.86) node[edgelabel,anchor=east] {$a_2$} -- (cm1);
\draw[operational] (6.3,0.24) node[edgelabel,anchor=east] {$a_3$} -- (cm1);
\draw[operational] (6.3,-0.32) node[edgelabel,anchor=east] {$a_4$} -- (cm1);
\draw[operational] (cm1) -- node[edgelabel,above=1pt] {$a_5$} (cm3);
\draw[auxiliary] (cm3) -- (cg');
\draw[auxiliary] (cm3) -- (cz');
\end{scope}

\node[panel] at (9.7,-4.9) {(d) Biclique compression};
\begin{scope}[shift={(9.75,-7.55)}]
\node[state] (dq') at (1.3,1.55) {$q'$};
\node[state] (dq) at (1.3,-0.05) {$q$};
\node[othernode] (dx1) at (0.45,0.75) {};
\node[othernode] (dx2) at (2.15,0.75) {};
\node[othernode] (dx3) at (2.75,1.95) {};
\draw[operational] (0.15,1.95) -- (dq');
\draw[operational] (0.15,-0.45) -- (dq);
\draw[operational] (dq') -- node[edgelabel,above left=-2pt] {$a_1$} (dx1);
\draw[operational] (dq') -- node[edgelabel,above right=-2pt] {$a_2$} (dx2);
\draw[operational] (dq') -- node[edgelabel,above=1pt] {$a_3$} (dx3);
\draw[operational] (dq) -- node[edgelabel,below left=-2pt] {$a_1$} (dx1);
\draw[operational] (dq) -- node[edgelabel,below right=-2pt] {$a_2$} (dx2);

\draw[transform] (3.05,0.75) -- (3.75,0.75);

\node[state] (dq'') at (5.0,1.55) {$q'$};
\node[state] (dqq) at (5.0,-0.05) {$q$};
\node[othernode] (dy1) at (4.15,0.75) {};
\node[othernode] (dy2) at (5.85,0.75) {};
\node[othernode] (dy3) at (6.45,1.95) {};
\draw[operational] (3.85,1.95) -- (dq'');
\draw[operational] (3.85,-0.45) -- (dqq);
\draw[operational] (dq'') -- node[edgelabel,above=1pt] {$a_3$} (dy3);
\draw[auxiliary] (dq'') -- (dqq);
\draw[operational] (dqq) -- node[edgelabel,below left=-2pt] {$a_1$} (dy1);
\draw[operational] (dqq) -- node[edgelabel,below right=-2pt] {$a_2$} (dy2);
\end{scope}

\end{tikzpicture}%
}
\caption{Exact reductions of the SEN. (a) Break layer of the EDL class
for three break-start states, annotated with $(t^{\min}(p),F^{\max}(p))$,
and four break-end states, annotated with $(t_j,F(s))$. The explicit
construction connects every compatible pair by its own break edge. The
break layer instead gives each break-start state a single edge into the
grid nodes $g_r(\phi)$ (squares), which lead through the chains (small
circles) at the times $\hat t_1$ and $\hat t_2$ to the break-end states.
Every compatible pair is connected by exactly one path, for example
$p_2$ and $s_4$ by the thick path. (b) Edge contraction
removes $q_1$, whose only incoming edge is auxiliary, so that its
outgoing edges $a_1$ and $a_4$ start at $o_d$. The nodes $q_2$ to $q_4$
are kept, since none of them has an auxiliary edge as its only
incoming or only outgoing edge. (c) Node merging first combines
$q_3$ and $q_4$, which have the same pairs of label and successor, and
then $q_1$ and $q_2$, whose pairs coincide after the first merge.
(d) Biclique compression replaces the edges of $q'$ that $q$ also has by one
auxiliary edge from $q'$ to $q$. Solid edges are operational,
dash-dotted edges are auxiliary, and dashed edges are explicit
break edges. Unlabeled circles are further nodes of the SEN.}
\label{fig:sen-reductions}
\end{figure}

\medskip
\paragraph*{Break layer}
For a two-piece class $k$ and a break-start state $p=(i,w_1,\alpha)$,
let $t^{\min}(p)=t_i+B_k$ denote the earliest break end,
$F^{\max}(p)=\min\{D(p)+L_k,E_k(D(p))\}$ the latest duty end, and
$w_2^{\max}(p)=W_k-w_1$ the maximum length of the second piece. By
\eqref{eq:break_join_conditions}, the states $p$ and $s=(j,w_2,\sigma)$
are compatible if and only if $t_j\geq t^{\min}(p)$,
$F(s)\leq F^{\max}(p)$, and $w_2\leq w_2^{\max}(p)$. Connecting every
compatible pair by its own edge would create a number of break edges
that grows with the product of the numbers of break-start and
break-end states. We instead encode the first two conditions by a grid
of auxiliary nodes (Figure~\ref{fig:sen-reductions}a). Let
$\hat t_1<\dots<\hat t_m$ denote the distinct times of the break-end
states. For each time $\hat t_r$, a chain of auxiliary nodes, one for
each duty end and ordered by decreasing duty end, leads to the
break-end states at time $\hat t_r$. Grid node $g_r(\phi)$ leads to
all break-end states $s$ with $t_j\geq\hat t_r$ and $F(s)\leq\phi$. It
has one edge to the grid node $g_{r+1}(\phi')$ with the largest
$\phi'\leq\phi$ and one edge into the chain at time $\hat t_r$, which it
enters at the largest duty end not exceeding $\phi$. A break-start
state $p$ has a single edge to the grid node $g_r(\phi)$ with the
smallest $\hat t_r\geq t^{\min}(p)$ and the largest
$\phi\leq F^{\max}(p)$. Grid nodes are only created if a break-start
state or another grid node enters them. Every compatible pair is thus
connected by exactly one path and every incompatible pair by none,
while the number of edges grows with the numbers of states and grid
nodes instead of the number of compatible pairs. For the EDL class,
$L_k-B_k-\alpha-\sigma<W_k$ holds for all sign-on and sign-off
durations, so condition~\eqref{eq:break_work} is implied by
\eqref{eq:break_min} and \eqref{eq:break_end}, and a single grid
suffices. For Split duties, the break-end states are grouped by $w_2$
in a segment tree with one grid per group, and each break-start state
is attached to the canonical groups that cover
$w_2\leq w_2^{\max}(p)$. This keeps the paths unique.

\medskip
\paragraph*{Graph reductions}
The label of an operational edge is the TSN arc it covers, and
auxiliary edges have an empty label. The following steps are
applied to each constructed SEN, and each step preserves the label
sequences of all source--sink paths. \emph{Pruning} removes all nodes
that do not lie on a source--sink path and merges parallel edges with
identical labels. \emph{Edge contraction} contracts auxiliary edges: it
removes every node whose only outgoing edge, or whose only incoming
edge, is auxiliary and redirects its remaining edges to the other end
of that edge (Figure~\ref{fig:sen-reductions}b). \emph{Node merging} combines states that differ in their resource values but admit the same continuations, which is the main source of redundancy in the state expansion (Figure~\ref{fig:sen-reductions}c). It processes the nodes in reverse topological order and assigns each node to a class given by its set of pairs of label and successor class. Since the SEN is acyclic, all successors of a node are classified before the node itself, so that, by induction from the sink, all nodes of a class admit the same label sequences to the sink and can be merged. A second pass does the same for predecessors in topological order. As in the reduction of decision diagrams~\citep{bergman2016decision} and the minimization of acyclic automata~\citep{revuz1992minimisation}, a single pass in each direction yields the coarsest such partition. After pruning,
edge contraction and node merging are repeated until the
network no longer changes.

Finally, \emph{biclique compression} exploits nodes whose outgoing
edges form a strict subset of the outgoing edges of another node. If
the outgoing edges of node $q$ form such a subset for node $q'$, these
edges of $q'$ are replaced by one auxiliary edge from $q'$ to $q$
(Figure~\ref{fig:sen-reductions}d). Node $q$ thus takes the role of the additional node by which edge
concentration replaces a complete bipartite subgraph
\citep{lin2000computational}. The same is done for incoming
edges. A node serving as $q$ keeps its
edges, and every node is replaced at most once per direction, so no
cycle arises. We apply biclique compression to nodes $q$ with between 2 and
16 edges in the respective direction.

On the benchmark instances, the graph reductions remove between 51\% and
64\% of the edges and between 60\% and 76\% of the nodes of the
constructed SENs. Appendix~\ref{app:reductions} reports the network
sizes and the effect of each reduction step.

\section{Flow-Based Formulation and Solution Methodology}
\label{sec:model}

This section presents the integrated network flow formulation and the
solution approach built on it, which combines path-reduced cost fixing
with core restrictions. Although each individual
network is a pure flow structure, the trip-coverage and linking
constraints couple the vehicle and crew flows across networks, so that
the integrated model does not reduce to a minimum-cost flow problem and
requires a MIP solver. Since the model contains millions of variables for the larger
instances, we solve its LP relaxation once and use the dual values to
bound the cost of every solution that uses a given network edge
(Section~\ref{sec:lp_bounds}). These bounds define restricted
formulations that provably contain every solution up to a given cost
(Section~\ref{sec:restricted}). Branching on the number of duties
strengthens the bounds (Section~\ref{sec:branching}). Primal heuristics based on the same networks provide the initial solution and solve small restricted formulations, which can already prove
optimality (Section~\ref{sec:heuristic}).
Section~\ref{sec:algorithm} combines these components.

\subsection{Integrated Network Flow Formulation}
\label{sec:integrated_formulation}

We use the sets $\mathcal{D}$ and $\mathcal{T}$ and the depot-specific
TSNs and SENs introduced in Sections~\ref{sec:tsn} and~\ref{sec:sen}.
The following notation is required to state the integrated formulation.

\medskip
\paragraph*{Sets}
For each trip $\tau\in\mathcal{T}$ and depot $d\in\mathcal{D}$, let
$A_d(\tau)\subseteq A_d$ contain the trip arc of $\tau$ in the TSN of
depot $d$. It is empty if $\tau$ may not be operated from depot $d$.
For each TSN vertex $v\in V_d$, let $A_d^-(v)$ and $A_d^+(v)$ denote
its incoming and outgoing arcs, respectively. Similarly, for each node
$q\in V^S_d$, let $E^{S,-}_d(q)$ and $E^{S,+}_d(q)$ denote its incoming
and outgoing SEN edges, so that $E^{S,+}_d(o_d)$ is the set of edges
that leave the source. For every driver-attended TSN arc
$a\in\widetilde{A}_d$, define
\begin{equation}
E^S_d(a)
=
\left\{
e\in E^{S,\mathrm{op}}_d : a\in\rho(e)
\right\},
\label{eq:sen_edges_for_tsn_arc}
\end{equation}
\noindent
that is, the set of operational SEN edges that cover arc $a$.

\medskip
\paragraph*{Parameters}
Let $c_a^V$ denote the vehicle cost and $u_a$ the capacity of TSN arc
$a\in A_d$ (Section~\ref{sec:tsn}). Let $f^S$ denote the fixed cost
per duty and $c^W$ the crew cost per minute of working time. The crew
cost of SEN edge $e\in E^S_d$ is
\begin{equation}
c_e^S
=
c^W\sum_{a\in\rho(e)}\Delta_a
+
\begin{cases}
f^S & \text{if } e\in E^{S,+}_d(o_d),\\
0 & \text{otherwise},
\end{cases}
\label{eq:crew_edge_cost}
\end{equation}
where the sum is empty for auxiliary edges. Every duty thus
incurs the fixed cost once on the edge that leaves the source. After
the contractions of Section~\ref{sec:sen_reduction}, this edge may also
be operational.

\medskip
\paragraph*{Decision variables}
For each $d\in\mathcal{D}$ and $a\in A_d$, the nonnegative integer
variable $y_a^d$ denotes the vehicle flow on arc $a$. For each
$d\in\mathcal{D}$ and $e\in E^S_d$, the nonnegative integer variable
$x_e^d$ denotes the crew flow on edge $e$. The variables are not
restricted to binary values because multiple vehicle itineraries or
duties may share the same network edge, including edges created by the
SEN reductions described in Section~\ref{sec:sen_reduction}. The
nonnegative integer variables $N_d$ and $N$ denote the number of duties
of depot $d$ and the total number of duties.

\medskip
\paragraph*{Objective function and constraints}
The integrated MDVCSP is formulated as follows:
{\allowdisplaybreaks
\begin{align}
\min\;\;
& \sum_{d\in\mathcal{D}} \sum_{a\in A_d} c_a^V y_a^d
  + \sum_{d\in\mathcal{D}}
    \smashoperator[r]{\sum_{e\in E^S_d}} c_e^S x_e^d
  \label{eq:integrated_objective}\\[2ex]
\text{s.t.}\;\;
& \sum_{d\in\mathcal{D}} \sum_{a\in A_d(\tau)} y_a^d = 1
  \quad \forall\, \tau\in\mathcal{T}
  \label{eq:trip_coverage}\\[4pt]
& \smashoperator{\sum_{a\in A_d^-(v)}} y_a^d
  - \smashoperator{\sum_{a\in A_d^+(v)}} y_a^d = 0
  \quad \forall\, d\in\mathcal{D},\ v\in V_d
  \label{eq:vehicle_flow_conservation}\\[4pt]
& \smashoperator{\sum_{e\in E^{S,-}_d(q)}} x_e^d
  - \smashoperator{\sum_{e\in E^{S,+}_d(q)}} x_e^d = 0
  \quad \forall\, d\in\mathcal{D},\ q\in V^S_d\setminus\{o_d,z_d\}
  \label{eq:crew_flow_conservation}\\[4pt]
& \smashoperator{\sum_{e\in E^S_d(a)}} x_e^d
  = y_a^d
  \quad \forall\, d\in\mathcal{D},\ a\in\widetilde{A}_d
  \label{eq:vehicle_crew_linking}\\[4pt]
& \smashoperator{\sum_{e\in E^{S,+}_d(o_d)}} x_e^d = N_d
  \quad \forall\, d\in\mathcal{D}
  \label{eq:duty_count}\\[4pt]
& \sum_{d\in\mathcal{D}} N_d = N
  \label{eq:total_duty_count}\\[4pt]
& 0\leq y_a^d\leq u_a,\;\; y_a^d\in\mathbb{Z}
  \quad \forall\, d\in\mathcal{D},\ a\in A_d
  \label{eq:vehicle_domains}\\[4pt]
& x_e^d\in\mathbb{Z}_{\geq 0}
  \quad \forall\, d\in\mathcal{D},\ e\in E^S_d
  \label{eq:crew_domains}\\[4pt]
& N_d,\,N\in\mathbb{Z}_{\geq 0}
  \quad \forall\, d\in\mathcal{D}
  \label{eq:count_domains}
\end{align}}

The objective function~\eqref{eq:integrated_objective} minimizes the
total vehicle and crew costs. Constraints~\eqref{eq:trip_coverage}
cover every timetabled trip exactly once. Flow conservation is imposed
by Constraints~\eqref{eq:vehicle_flow_conservation} for the TSNs and
by Constraints~\eqref{eq:crew_flow_conservation} for all SEN nodes
except source and sink.

For each driver-attended TSN arc, the linking
constraints~\eqref{eq:vehicle_crew_linking} equate its vehicle flow with
the total crew flow on the operational SEN edges that cover it.
Consequently, each unit of vehicle flow on a driver-attended TSN arc is
matched by one unit of crew flow assigned to the same depot. If no
operational SEN edge covers a particular TSN arc, its vehicle flow is
forced to zero. Depot-waiting and circulation arcs are excluded because
they do not require driver attendance.

Constraints~\eqref{eq:vehicle_domains} to \eqref{eq:count_domains}
impose the capacities and integrality conditions. Since each SEN is
acyclic and conserves flow at all nodes other than source and sink, the
crew flow of depot $d$ decomposes into $N_d$ source--sink paths, each
corresponding to a feasible duty. Each piece of work of such a duty
covers a sequence of consecutive TSN arcs. Since the vehicles of a
depot are identical, the vehicle flow can be decomposed into
itineraries such that every piece of work is performed on a single
vehicle, so drivers change vehicles only during breaks (Rule~5).
Together with the vehicle flows, this yields mutually compatible
collections of depot-consistent vehicle itineraries and feasible driver
duties. The duty counts
\eqref{eq:duty_count} and \eqref{eq:total_duty_count} are implied by
the crew flows. We state them explicitly because, for many instances,
the gap between the LP relaxation and the integer optimum stems mostly
from a fractional number of duties, and the solution approach branches
on $N$ (Section~\ref{sec:branching}).

\subsection{LP Relaxation and Path-Reduced Cost Bounds}
\label{sec:lp_bounds}

We write the integrated formulation compactly as
$\min\{c^\top\xi : M\xi=b,\ \underline u\leq\xi\leq\bar u,\ \xi\ \text{integral}\}$. The vector $\xi$ collects the variables $y_a^d$,
$x_e^d$, $N_d$, and $N$, the system $M\xi=b$ comprises
Constraints~\eqref{eq:trip_coverage} to \eqref{eq:total_duty_count},
and $\underline u$ and $\bar u$ are the lower and upper bounds of the variables. All lower bounds are zero, and the upper bound of $y_a^d$ is $u_a$. Let
$z^*$ denote the optimal value and $z^{\mathrm{UB}}$ the cost of the
best-known solution $\hat\xi$, which the primal heuristics of Section~\ref{sec:heuristic} provide. Every duty incurs the fixed cost
$f^S$, and all costs are nonnegative. A solution of cost at most
$z^{\mathrm{UB}}$ therefore contains at most
$N^{\max}=\lfloor z^{\mathrm{UB}}/f^S\rfloor$ duties. Since the SENs are
acyclic, every duty traverses each edge at most once, so such a
solution satisfies $x_e^d\leq N^{\max}$ and $N_d,N\leq N^{\max}$. We use
$\bar u_j=N^{\max}$ for these variables in the following.

For dual values $\pi$ of the constraints $M\xi=b$, let
$\bar c=c-M^\top\pi$ denote the reduced costs. The following bound is
standard in Lagrangian relaxation and holds for arbitrary dual values.

\begin{proposition}
\label{prop:lagrangian}
Let $\pi$ be arbitrary, let $J$ denote the index set of the network
variables $y_a^d$ and $x_e^d$, and let
\begin{equation}
\underline z(\pi)
=
b^\top\pi
+\sum_{j:\,\bar c_j<0}\bar c_j\bar u_j
+\sum_{j:\,\bar c_j>0}\bar c_j\underline u_j.
\label{eq:lagrangian_bound}
\end{equation}
Every feasible solution $\xi$ with $c^\top\xi\leq z^{\mathrm{UB}}$
satisfies
$c^\top\xi\geq\underline z(\pi)+\sum_{j\in J}\max\{\bar c_j,0\}\,\xi_j$.
In particular, $z^*\geq\underline z(\pi)$.
\end{proposition}

\begin{proof}
Since $M\xi=b$, we have $c^\top\xi=b^\top\pi+\bar c^\top\xi$. If
$\bar c_j<0$, then $\bar c_j\xi_j\geq\bar c_j\bar u_j$. If $\bar c_j\geq0$,
then $\bar c_j\xi_j=\bar c_j\underline u_j+\bar c_j(\xi_j-\underline
u_j)$, where the last term is nonnegative and equals
$\max\{\bar c_j,0\}\,\xi_j$ for $j\in J$, since $\underline u_j=0$.
Summing over all variables yields the claim. An optimal solution
satisfies $c^\top\xi=z^*\leq z^{\mathrm{UB}}$.
\end{proof}

For optimal dual values of the LP relaxation, $\underline z(\pi)$
equals the optimal value $z^{\mathrm{LP}}$ of the LP relaxation.
Since Proposition~\ref{prop:lagrangian} holds for any $\pi$,
approximate dual values suffice, and we solve the LP relaxation with
the barrier algorithm without crossover. This includes the dual values
of a barrier run that terminates just short of its optimality
tolerances. Approximate dual values may weaken the bound but never
invalidate it.

The weights $w_j=\max\{\bar c_j,0\}$ of the network variables are
nonnegative. Since $G_d$ without its circulation arc is acyclic, every
integral vehicle flow of depot $d$ decomposes into circulations, which
consist of the circulation arc and a path from the first to the last
depot vertex and correspond to the vehicles of the depot. Every
integral crew flow of depot $d$ decomposes into $N_d$ duties. For each
arc $a\in A_d$, let $\tilde c^V(a)$ denote the smallest weight of a
circulation of $G_d$ that contains $a$, and let
$\tilde c^V_d=\min_{a\in A_d}\tilde c^V(a)$ denote the smallest weight
of any circulation of $G_d$. For each edge $e\in E^S_d$, let
$\tilde c^S(e)$ denote the smallest weight of an $o_d$--$z_d$ path of
$G^S_d$ that contains $e$. These are the path-reduced costs of
\citet{irnich2010path} on the individual networks. For every network, they follow from the shortest paths to the start and from the end of each edge or arc, which one forward and one backward computation in topological order yield in time linear in the size of the network. As in \citet{irnich2010path}, they serve to eliminate edges and arcs that cannot be part of an improving solution. In the coupled networks, a duty also requires circulations through the arcs it covers, and a circulation requires duties that cover its driver-attended arcs. The next proposition exploits this coupling to strengthen the bounds.

\begin{proposition}
\label{prop:path_bounds}
For $e\in E^S_d$ and $a\in\widetilde{A}_d$, let
\begin{align}
\beta(e)
&=
\underline z(\pi)+\tilde c^S(e)
+\max\bigl(\{\tilde c^V_d\}\cup\{\tilde c^V(a'):a'\in\rho(e)\}\bigr),
\label{eq:edge_bound}\\
\beta(a)
&=
\underline z(\pi)+\tilde c^V(a)
+\min_{e\in E^S_d(a)}\tilde c^S(e),
\label{eq:arc_bound}
\end{align}
where the minimum over an empty set is $\infty$. Every feasible
solution of cost at most $z^{\mathrm{UB}}$ with $x_e^d\geq1$ costs at
least $\beta(e)$, and every such solution with $y_a^d\geq1$ costs at
least $\beta(a)$.
\end{proposition}

\begin{proof}
Let $\xi$ be such a solution. By Proposition~\ref{prop:lagrangian},
its cost is at least $\underline z(\pi)$ plus the total weight of its
vehicle flows plus the total weight of its crew flows. Since all
weights are nonnegative, the weight of the vehicle flows is at least
the weight of any single circulation of the decomposition, and the
weight of the crew flows is at least the weight of any single duty. If
$x_e^d\geq1$, some duty contains $e$ and has weight at least
$\tilde c^S(e)$. By the linking constraints~\eqref{eq:vehicle_crew_linking},
every arc $a'\in\rho(e)$ satisfies $y_{a'}^d\geq1$, so some circulation
contains $a'$ and has weight at least $\tilde c^V(a')$. Since every
piece of work has a positive length, the duty covers at least one
driver-attended arc of $G_d$, so depot $d$ operates at least one
circulation, whose weight is at least $\tilde c^V_d$. This proves the
bound for $e$. If $y_a^d\geq1$, some circulation contains $a$, and by
the linking constraints some edge $e\in E^S_d(a)$ satisfies
$x_e^d\geq1$, so some duty has weight at least $\tilde c^S(e)$.
\end{proof}

The bound of a crew edge thus includes the cheapest circulation that
its arcs require, and the bound of a vehicle arc includes the cheapest
duty that covers it. Bounds computed on each network separately, as
in \citet{irnich2010path}, \citet{sadykov2021bucket},
and \citet{delima2023exact}, omit these terms. Together with the propagation of eliminations between the networks (Section~\ref{sec:restricted}), the combined bounds remove considerably more driver-attended arcs than eliminations on each network separately, whereas the SEN edges are reduced mainly by the path-reduced costs on the SENs themselves (Table~S10 and Section~S4 of the Supplementary Material).

\subsection{Restricted Formulations}
\label{sec:restricted}

The bounds of Proposition~\ref{prop:path_bounds} identify the edges
and arcs that a solution up to a given cost can use. For a threshold
$\theta\leq z^{\mathrm{UB}}$, the restricted formulation $R(\theta)$
initially keeps every SEN edge $e$ with $\beta(e)\leq\theta$, every
driver-attended TSN arc $a$ with $\beta(a)\leq\theta$, all
depot-waiting and circulation arcs, and all edges and arcs used by the
best-known solution $\hat\xi$. The construction then repeatedly removes (i) every
edge that covers a removed arc, (ii) every edge
that does not lie on an $o_d$--$z_d$ path of the remaining SEN,
(iii) every arc that does not lie on a circulation of the remaining
TSN, and (iv) every driver-attended arc that no remaining edge covers,
until no further edge or arc is removed. $R(\theta)$ denotes the integrated formulation on the remaining edges and arcs. The following lemma shows that $R(\theta)$ retains every solution of cost at most $\theta$, and Proposition~\ref{prop:restriction} derives a lower bound and an optimality criterion from it.

\begin{lemma}
\label{lem:restriction}
For $\theta\leq z^{\mathrm{UB}}$, every feasible solution of cost at
most $\theta$ and the best-known solution $\hat\xi$ are feasible for
$R(\theta)$.
\end{lemma}

\begin{proof}
By Proposition~\ref{prop:path_bounds}, a feasible solution of cost at
most $\theta$ uses only edges and arcs whose bounds do not exceed
$\theta$, so they are kept initially. The edges and arcs of
$\hat\xi$ are kept by definition. For a feasible solution, every arc
of a used edge carries flow by~\eqref{eq:vehicle_crew_linking}, every
used edge lies on one of its duties, every used arc lies on one of its
circulations, and every used driver-attended arc is covered by a used
edge. By induction over the removal steps, none of the rules (i) to
(iv) removes an edge or arc used by the solution.
\end{proof}

\begin{proposition}
\label{prop:restriction}
Let $\theta\leq z^{\mathrm{UB}}$, and let $z^R(\theta)$ be a lower
bound on the optimal value of $R(\theta)$. Then
$z^*\geq\min\{z^R(\theta),\theta\}$. If $R(\theta)$ is solved to
optimality and its optimal value is at most $\theta$, its optimal
solution is optimal for the integrated formulation.
\end{proposition}

\begin{proof}
If $z^*\leq\theta$, an optimal solution is feasible for $R(\theta)$ by
Lemma~\ref{lem:restriction}, so $z^*\geq z^R(\theta)$. Otherwise,
$z^*>\theta$. For the second claim, let $z^R(\theta)$ be the optimal
value of $R(\theta)$. Since $z^R(\theta)\leq\theta$, the first claim
yields $z^*\geq z^R(\theta)$, and the optimal
solution of $R(\theta)$ is feasible for the integrated formulation and
attains this value.
\end{proof}

Proposition~\ref{prop:restriction} has two uses. For
$\theta=z^{\mathrm{UB}}$, the restriction $R(z^{\mathrm{UB}})$
contains every solution that is at least as good as the best-known
solution. We call $R(z^{\mathrm{UB}})$ the exact restriction. It
removes only edges and arcs that cannot be part of an improving
solution, so its lower bound is a global lower bound. This resembles exact approaches for
set-partitioning formulations that restrict the problem to all columns
whose reduced cost does not exceed the gap between the upper and lower
bounds~\citep{baldacci2008exact}, and \citet{delima2023exact}
restrict arc-flow formulations of cutting and packing problems in the
same way. Here, the restriction applies to two coupled networks, and
Rules (i) to (iv) carry every elimination from one network to the
other, so that no duty or vehicle itinerary is enumerated. For
$\theta<z^{\mathrm{UB}}$, the restriction $R(\theta)$ is smaller,
since fewer edges and arcs satisfy the threshold. It may contain no
feasible solution of cost at most $\theta$, but if it is solved to optimality with an optimal
value of at most $\theta$, it proves optimality.
Section~\ref{sec:cores} exploits this property.

\subsection{Branching on the Number of Duties}
\label{sec:branching}

Each duty incurs the fixed cost $f^S$, which is large compared with the variable costs of a duty. If the number of duties $\bar N$ in the LP
relaxation is fractional, the integrality gap therefore often stems
mostly from rounding $\bar N$ up. On the benchmark instances, $\bar N$
is fractional for 21 of the 80 instances. For the 18 of them that are
solved to optimality, the branching described below closes on average
90\% of the gap between the LP bound and the optimal value. Rounding up is not
valid in general, since a solution with fewer duties may have lower
vehicle or working-time costs. We therefore branch once on $N$. Let
$k=\lceil\bar N\rceil$. Every feasible solution satisfies either
$N\geq k$ or $N\leq k-1$. We solve the LP relaxation once with the additional constraint $N\geq k$ and once with $N\leq k-1$ and obtain the dual values $\pi^{\uparrow}$ and $\pi^{\downarrow}$ of these two branches.
Propositions~\ref{prop:lagrangian} and~\ref{prop:path_bounds}, applied
to the formulation of each branch, yield the bounds
$\underline z^{\uparrow}$ and $\underline z^{\downarrow}$ and the path
bounds $\beta^{\uparrow}$ and $\beta^{\downarrow}$. Each of them is
valid for every solution of the respective branch with cost at most
$z^{\mathrm{UB}}$. If $\bar N$ is integral, we set $k=0$,
$\underline z^{\uparrow}=\underline z(\pi)$,
$\beta^{\uparrow}=\beta$, and $\underline z^{\downarrow}=\infty$.

The branch $N\leq k-1$ may be infeasible, and the barrier algorithm
often fails to prove infeasibility reliably. We therefore solve each
branch LP in an elastic form, in which
Constraint~\eqref{eq:total_duty_count} receives two nonnegative slack
variables with a cost of $10^6$ per unit. The elastic LP is always
feasible. Its dual values enter Propositions~\ref{prop:lagrangian}
and~\ref{prop:path_bounds} for the branch formulation without slack
variables, which is valid since both propositions hold for arbitrary
dual values. If a branch is infeasible, its bound becomes very large.

It usually suffices to restrict the upper branch, since the lower branch is covered by its bound $\underline z^{\downarrow}$, which in our experiments always exceeds the cost of the best solution found. Let $R^{\uparrow}(\theta)$ denote the restricted formulation of Section~\ref{sec:restricted} built with the bounds $\beta^{\uparrow}$ and the additional constraint $N\geq k$. The following proposition carries Proposition~\ref{prop:restriction} over to $R^{\uparrow}(\theta)$.

\begin{proposition}
\label{prop:branching}
Let $\theta\leq z^{\mathrm{UB}}$, and let $z^R(\theta)$ be a lower
bound on the optimal value of $R^{\uparrow}(\theta)$. Then
$z^*\geq\min\{z^R(\theta),\theta,\underline z^{\downarrow}\}$. If
$R^{\uparrow}(\theta)$ is solved to optimality and its optimal value
is at most $\min\{\theta,\underline z^{\downarrow}\}$, its optimal
solution is optimal for the integrated formulation.
\end{proposition}

\begin{proof}
Let $\xi^*$ be an optimal solution. If $\xi^*$ satisfies $N\leq k-1$,
Proposition~\ref{prop:lagrangian} for the lower branch yields
$z^*\geq\underline z^{\downarrow}$. If $\xi^*$ satisfies $N\geq k$ and
$z^*>\theta$, the claim holds. Otherwise, $\xi^*$ satisfies $N\geq k$
and costs at most $\theta$. The proof of Lemma~\ref{lem:restriction}
with the bounds $\beta^{\uparrow}$ then shows that $\xi^*$ is feasible
for $R^{\uparrow}(\theta)$, so $z^*\geq z^R(\theta)$. The second claim
follows as in Proposition~\ref{prop:restriction}.
\end{proof}

For the exact restriction, two cases arise. If
$z^{\mathrm{UB}}\leq\underline z^{\downarrow}$, the lower branch
contains no improving solution, and $R^{\uparrow}(z^{\mathrm{UB}})$
is exact by Proposition~\ref{prop:branching}. Otherwise, the edgewise
and arcwise minima $\min\{\beta^{\uparrow},\beta^{\downarrow}\}$ bound
every solution that uses the respective edge or arc, since every
solution belongs to one of the branches. The restriction
$R(z^{\mathrm{UB}})$ built with these minima and without a constraint
on $N$ is then exact by Proposition~\ref{prop:restriction}, and
$\min\{\underline z^{\uparrow},\underline z^{\downarrow}\}$ is a global
lower bound. Branching on the number of vehicles is a common first
branching decision in branch-and-price algorithms for vehicle routing
\citep{desrochers1992new}. Here, a single branching decision suffices to
strengthen the bounds, and all further branching is left to the MIP
solver within the restricted formulations.

\subsection{Primal Heuristics}
\label{sec:heuristic}

The primal heuristics provide feasible solutions in three stages. The fixed vehicle-flow heuristic (FVFH) computes the first solution before the LP relaxation of the integrated formulation is solved. After the LP relaxation, the crew-aware vehicle
flow (Section~\ref{sec:crew_aware}) and a sequence of cores
(Section~\ref{sec:cores}) improve this solution. Every solution
found is feasible for the integrated formulation and replaces the best-known
 solution $\hat\xi$ if it is cheaper.

\subsubsection{Fixed Vehicle-Flow Heuristic}
\label{sec:fvfh}
The FVFH begins by solving the MDVSP
using the depot-specific TSNs described in Section~\ref{sec:tsn}.
The MDVSP retains the vehicle-cost term in
Objective~\eqref{eq:integrated_objective}, the trip-coverage
constraints~\eqref{eq:trip_coverage}, the vehicle-flow conservation
constraints~\eqref{eq:vehicle_flow_conservation}, and the vehicle
domains~\eqref{eq:vehicle_domains}. Let $\bar y$ denote a resulting
feasible vehicle flow. 

The selected trip arcs induce a unique assignment of trips to depots.
For each $d\in\mathcal{D}$, define
\begin{equation}
\mathcal{T}_d(\bar y)
=
\left\{
\tau\in\mathcal{T}:
\sum_{a\in A_d(\tau)}\bar y_a^d=1
\right\}.
\label{eq:warm_start_trip_assignment}
\end{equation}

The sets $\mathcal{T}_d(\bar y)$ form a partition of
$\mathcal{T}$. The complete aggregate vehicle flow is then fixed by imposing
$y_a^d=\bar y_a^d$ for every $d\in\mathcal{D}$ and $a\in A_d$.
Although this fixes the flow on every TSN arc, it does not determine a
unique decomposition into vehicle itineraries. The subsequent crew
optimization may therefore use any vehicle-itinerary decomposition
consistent with $\bar y$, which is more flexible than fixing a
particular set of vehicle blocks~\citep{gintner2006adaptive}.

Since both the vehicle flow and the induced depot assignment are fixed,
the remaining crew-scheduling problem decomposes into one problem per
depot, which is solved on its SEN. Let $\bar x^d$ denote a feasible crew
flow obtained for depot $d$. Concatenating the depot-specific flows
yields a crew flow $\bar x$ such that $(\bar y,\bar x)$ is feasible for
the complete integrated formulation. The MDVSP and the depot crew
problems are solved up to a relative gap of 1\%, and the time that the
MDVSP leaves of the heuristic budget (Section~\ref{sec:benchmark_instances}) is divided equally among the depot
problems that remain to be solved. The resulting solution provides the
initial best-known solution $\hat\xi$ and the upper bound
$z^{\mathrm{UB}}$ of the overall algorithm
(Section~\ref{sec:algorithm}).

\subsubsection{Crew-Aware Vehicle Flow}
\label{sec:crew_aware}
The FVFH solves the MDVSP without any information on crew costs. After
the LP relaxation, the reduced costs of the vehicle arcs provide such
information. Let $\pi$ denote the dual values of the LP relaxation, or
of its upper branch if $\bar N$ is fractional
(Section~\ref{sec:branching}), and let
$\bar c_a^d$ denote the reduced cost of $y_a^d$. The crew-aware
vehicle flow solves the MDVSP of Section~\ref{sec:fvfh} with the arc
costs $\bar c_a^d+\varepsilon c_a^V$, where $\varepsilon=0.01$, and
then applies the crew phase of the FVFH to the resulting vehicle flow.

To interpret these costs, let $\pi_\tau$ denote the dual value of the
trip-coverage constraint~\eqref{eq:trip_coverage} of trip $\tau$ and
$\mu_a^d$ the dual value of the linking
constraint~\eqref{eq:vehicle_crew_linking} of arc
$a\in\widetilde{A}_d$, written as
$\sum_{e\in E^S_d(a)}x_e^d-y_a^d=0$. Let $\mu_a^d=0$ for
$a\in A_d\setminus\widetilde{A}_d$. For every vehicle flow that
satisfies Constraints~\eqref{eq:trip_coverage}
and~\eqref{eq:vehicle_flow_conservation}, the dual values of these
constraints contribute the constant
$-\sum_{\tau\in\mathcal{T}}\pi_\tau$ to the total reduced cost. Up to
this constant, the MDVSP with the costs $\bar c_a^d$ thus minimizes
$\sum_{d\in\mathcal{D}}\sum_{a\in A_d}(c_a^V+\mu_a^d)\,y_a^d$. This is
the vehicle subproblem of a Lagrangian relaxation of the linking
constraints with the multipliers $\mu$
\citep{huisman2005multiple}. The multiplier $\mu_a^d$ reflects
the crew cost of covering arc $a$ in the LP relaxation, so that the
MDVSP favors vehicle flows that inexpensive duties can cover. Since the
reduced costs of many arcs are zero or close to zero, the term
$\varepsilon c_a^V$ mainly selects inexpensive vehicle flows among those
with equal or nearly equal reduced costs. 

\subsubsection{Core Restrictions}
\label{sec:cores}
The restricted formulation $R^{\uparrow}(\theta)$ shrinks as $\theta$
approaches the lower bound $\underline z^{\uparrow}$. For
$\theta<z^{\mathrm{UB}}$, we call it a core, in analogy to the core
problems of set-covering heuristics, which restrict the problem to
columns with small reduced costs~\citep{caprara1999heuristic}, and to
kernel search~\citep{angelelli2010kernel}. In contrast to these, our cores are defined by path-based bounds, and
Proposition~\ref{prop:branching} turns them into a source of
optimality proofs. We solve the cores
$R^{\uparrow}(\underline z^{\uparrow}+\gamma)$ for the increments
$\gamma\in\Gamma=\{0,1,2,5,10,20,50,100,200,500,1000\}$ in increasing
order. The increments follow a 1-2-5 series, so that the core sizes
grow gradually. A core is only solved if
$\underline z^{\uparrow}+\gamma<z^{\mathrm{UB}}$. Otherwise, the algorithm
proceeds to the exact restriction. Each core starts from the best-known
solution, which it contains by Lemma~\ref{lem:restriction} if this
solution satisfies the branching constraint. Its
solution process stops as soon as its lower bound exceeds $\theta$,
since the core then contains no solution of cost at most $\theta$. If
a core is solved to optimality and its optimal value is at most
$\min\{\theta,\underline z^{\downarrow}\}$, its optimal solution is
optimal by Proposition~\ref{prop:branching}, and the algorithm
terminates.

\begin{algorithm}[t]
\caption{Path-reduced cost fixing with core restrictions}
\label{alg:overall}
\begin{algorithmic}[1]
\State construct and reduce the networks $G_d$ and $G^S_d$ for all
  $d\in\mathcal{D}$
  \Comment{Section~\ref{sec:method}}
\State $\hat\xi\gets$ solution of the FVFH,
  $z^{\mathrm{UB}}\gets c^\top\hat\xi$
  \Comment{Section~\ref{sec:fvfh}}
\State solve the LP relaxation, obtain $\pi$ and $\bar N$
  \Comment{Section~\ref{sec:lp_bounds}}
\If{$\bar N\notin\mathbb{Z}$}
  \State $k\gets\lceil\bar N\rceil$, solve both branch LPs, compute
    $\underline z^{\uparrow}$, $\beta^{\uparrow}$,
    $\underline z^{\downarrow}$, $\beta^{\downarrow}$
    \Comment{Section~\ref{sec:branching}}
\Else
  \State $k\gets0$, $\underline z^{\uparrow}\gets\underline z(\pi)$,
    $\beta^{\uparrow}\gets\beta$, $\underline z^{\downarrow}\gets\infty$
\EndIf
\State update $\hat\xi$ and $z^{\mathrm{UB}}$ with the crew-aware
  vehicle flow
  \Comment{Section~\ref{sec:crew_aware}}
\For{$\gamma\in\Gamma$ in increasing order}
  \Comment{Section~\ref{sec:cores}}
  \State $\theta\gets\underline z^{\uparrow}+\gamma$
  \If{$\theta\geq z^{\mathrm{UB}}$}
    \State \textbf{break}
  \EndIf
  \State solve $R^{\uparrow}(\theta)$ from $\hat\xi$, update $\hat\xi$
    and $z^{\mathrm{UB}}$
  \If{$R^{\uparrow}(\theta)$ is solved to optimality and
    $z^{\mathrm{UB}}\leq\min\{\theta,\underline z^{\downarrow}\}$}
    \State \Return $\hat\xi$ and the lower bound
      \Comment{optimal by Proposition~\ref{prop:branching}}
  \EndIf
\EndFor
\If{$z^{\mathrm{UB}}\leq\underline z^{\downarrow}$}
  \State solve $R^{\uparrow}(z^{\mathrm{UB}})$ from $\hat\xi$, update
    $\hat\xi$
\Else
  \State solve $R(z^{\mathrm{UB}})$ with the bounds
    $\min\{\beta^{\uparrow},\beta^{\downarrow}\}$ from $\hat\xi$,
    update $\hat\xi$
\EndIf
\State \Return $\hat\xi$ and the lower bound
\end{algorithmic}
\end{algorithm}

\subsection{Overall Algorithm}
\label{sec:algorithm}

Algorithm~\ref{alg:overall} summarizes the solution approach. The
networks are constructed and reduced once. The LP relaxation is solved
once, and each branch LP at most once. Apart from the vehicle and crew problems of the
crew-aware vehicle flow, all subsequent MIPs are restricted
formulations, and each of them starts from the best-known
solution. If no core proves optimality, the exact restriction of
Section~\ref{sec:branching} receives the remaining time. At
termination, the algorithm reports the best-known solution and the
larger of two lower bounds, namely the bound of
Proposition~\ref{prop:restriction} or~\ref{prop:branching} for the
last restricted formulation and the LP-based bound
$\min\{\underline z^{\uparrow},\underline z^{\downarrow}\}$.
Section~\ref{sec:benchmark_instances} specifies the distribution of the
time budget. If the FVFH finds no solution or the LP relaxation cannot
be solved, the algorithm solves the complete integrated formulation
instead.

\section{Computational Study}
\label{sec:Computational}

This section evaluates the proposed approach on established benchmark
instances of the MDVCSP with 80 to 800 timetabled trips and on instances based on real-world data from the Netherlands.  

We conduct three sets of experiments. The first set evaluates the formulation
under extended time limits and complements the comparison with
published results by benchmarking our approach against a state-of-the-art branch-and-price algorithm (B\&P) implemented following \citet{horvath2019computing} on identical hardware.
To assess the solution approach itself, we also solve the complete formulation~\eqref{eq:integrated_objective}--\eqref{eq:count_domains} with Gurobi under the extended time limits, using the FVFH solution as a warm start but without path-reduced cost fixing, the branch on the number of
duties, the crew-aware vehicle flow, and the core and exact
restrictions. We refer to this baseline as the unrestricted MIP. The second set applies stricter time limits to assess its performance
under computational budgets comparable to those used in the existing
literature. The third set applies the approach and the B\&P to
real-world instances of the Dutch bus operator Qbuzz
(Section~\ref{sec:real_world}).

\subsection{Benchmark Instances and Experimental Setup}
\label{sec:benchmark_instances}

Following the established benchmark literature, we use the type~A
instances introduced by
\citet{huisman2005multiple} and extended to larger instance sizes by \citet{steinzen2010time}, which are also referred to as ECOPT instances after the Erasmus Center for Optimization in Public Transport. Type~A instances use higher operating speeds than type~B instances and therefore contain shorter trips. As a result, individual vehicle blocks and driver duties may contain more trips, which generally makes these instances more computationally challenging \citep{steinzen2010time}. The benchmark comprises eight groups with 80, 100, 160, 200, 320, 400, 640, and 800 timetabled trips. Each group contains ten instances with four uncapacitated depots, in which every trip can be operated from every depot. All runs use all four depots. A detailed description of the instance-generation procedure is provided by \citet{huisman2005multiple}, while the duty rules are summarized in Table~\ref{tab:duty_types}. Following the cost structure established in the literature, we assign a
fixed cost of 1{,}000 to each vehicle and each duty ($f^S=1{,}000$), a
vehicle operating cost of 1 per minute spent outside the depot, and a
crew cost of $c^W=0.1$ per minute of working time.

\medskip
\paragraph*{Computational environment and solver configuration}
Each run is executed on a single compute node of the Otus
high-performance computing (HPC) cluster at the Paderborn Center for
Parallel Computing.
Each node is equipped with two AMD EPYC 9655 processors (192 physical
cores in total, 2.6~GHz base clock frequency) and 768~GiB of RAM. The
approach is implemented in Julia (version 1.10), and all optimization
models are solved using Gurobi~14.0~\citep{gurobi}, which is called
through its C interface. We allocate 16 physical cores per instance. We set Gurobi's thread limit to
16 and use the barrier algorithm for the root relaxation of every
model. LP relaxations are solved without crossover, since the
path-reduced cost bounds require dual values only
(Proposition~\ref{prop:lagrangian}). The relative optimality tolerance
remains at Gurobi's default of 0.01\%. Propositions~\ref{prop:restriction}
and~\ref{prop:branching} require exact optimality, and in the
experiments a restricted formulation counts as solved to optimality if
its relative gap does not exceed this tolerance. All other parameters remain at
their default values, with the following exceptions.

For the groups with 640 and 800 trips, the restricted formulations are
solved with the barrier algorithm at all nodes and without crossover
(Gurobi parameters NodeMethod~=~2 and Crossover~=~0). For these groups,
the LP relaxation is integral in the total number of duties, and for every instance solved to optimality, the best solution
exceeds the LP-based bound by less than three cost units. The
difficulty is therefore not to
raise the lower bound but to find an optimal integer solution on a
large and highly degenerate optimal face. Without crossover, the root
relaxation yields a point in the relative interior of this face instead
of a vertex, and the barrier algorithm at the nodes preserves this
property. In our experiments, this avoided long cutting-plane rounds at
the root that did not improve the bound and allowed the primal
heuristics of the solver to find optimal solutions after a few hundred
nodes. For the smaller groups, the integrality gap stems mainly from a
fractional number of duties, which the branching of
Section~\ref{sec:branching} and the cutting planes of the solver
address, so we keep the default settings there.\footnote{For
instances 640A03 and 800A05, the default barrier algorithm converges
very slowly on the LP relaxation. In preliminary runs, it needed more than
three hours for 640A03 and did not finish within six hours for 800A05. We therefore
solve these two LP relaxations with the homogeneous barrier algorithm
(BarHomogeneous~=~1), which needs about one hour for 640A03 and about
three and a half hours for 800A05. For 640A03, it ends just short of
its optimality tolerances, but by Proposition~\ref{prop:lagrangian} its
dual values nevertheless yield a valid bound. On the other 640-trip instances, this
setting has no consistent effect, so we do not use it for the remaining
instances.}

\medskip
\paragraph*{Branch-and-price benchmark}
The B\&P uses the same TSNs and duty rules as our approach. It is implemented in the
branch-and-price framework Coluna.jl~\citep{vanderbeck2026coluna}\footnote{Version 0.8.2,
\url{https://github.com/atoptima/Coluna.jl}.} with Gurobi as LP and
MIP solver.  Its root bound equals our LP bound, so that the comparison
isolates the effect of the solution approach. It uses the same time
limits, the same start solution, the same number of threads, the same nominal relative optimality tolerance, and the same version of Gurobi as our approach.
On more recent hardware and within the time limits of \citet{horvath2019computing}, it attains their root bounds and finds better solutions for all nine instances on which their algorithm reaches its time limit (Table~S11 of the Supplementary Material).
Appendix~\ref{app:bp} describes the master problem, pricing, start
solution, primal heuristic, and branching in detail.

\medskip
\paragraph*{Time limits and performance measures}
Each run has a total time budget $T$ that includes the network
construction. In the extended-time setting, $T$ is 10{,}800 seconds for
instances with up to 200 trips and 21{,}600 seconds for instances with
320 or more trips. The literature-comparison setting uses 900 and
2{,}400 seconds for the same groups. Within $T$, the FVFH and the
crew-aware vehicle flow (Sections~\ref{sec:fvfh}
and~\ref{sec:crew_aware}) together receive at most 10\% of the budget.
Each core (Section~\ref{sec:cores}) receives at most half of the
remaining time, and the exact restriction receives the rest. A
restricted formulation is only started if its time limit is at least
60 seconds. In the literature-comparison setting, the LP relaxations
of the instances with 640 and 800 trips cannot be solved within
2{,}400 seconds. For these two groups, the FVFH therefore receives the
whole budget, and the reported solutions are those of the FVFH. We report the best solution value
$z^{\mathrm{UB}}$, the best lower bound $z^{\mathrm{LB}}$, and the
relative gap $(z^{\mathrm{UB}}-z^{\mathrm{LB}})/z^{\mathrm{UB}}$. An
instance counts as solved to optimality if this gap is at most 0.01\%,
which corresponds to Gurobi's default MIP gap. Since the B\&P does not
complete the root node for the larger instances, the comparisons use as $z^{\mathrm{LB}}$ the best lower bound of all methods. An
instance counts as solved by a method only if its own lower bound
closes the gap. In the implementation, an LP duty count within
$10^{-3}$ of an integer counts as integral, and cost comparisons use an
absolute tolerance of $10^{-3}$.

\subsection{Computational Results on the ECOPT Instances}
\label{sec:computational_results}

We first evaluate our approach under the extended time limits and then
compare its vehicle and driver requirements with published results in
the literature-comparison setting.

\medskip
\paragraph*{Results under extended time limits}

Table~\ref{tab:summary_extended} summarizes the results per instance
group. Tables~S1 and~S2 of the Supplementary Material report the results for
every instance.

Our approach proves optimality for 67 of the 80 instances,
including all 40 instances with up to 200 trips, and its average gap
stays below 0.75\% in every group. A core proves optimality for 29 of
the 67 solved instances, and these cores keep on average 3.3\% of the
SEN edges. For the nine open instances with 800 trips, the LP
relaxation alone takes 53\% to 77\% of the time budget, and a gap of
about one to three fixed costs leaves more than 90\% of the SEN edges in
the restricted formulations, so that the lower bound remains at the LP
bound. For the four other open instances, the gap is below one fixed
cost, and our approach raises the bound above the LP bound without
closing the gap within the time limit. The unrestricted MIP, started from the same solution, proves optimality
for 28 of the 80 instances (Tables~S3 and~S4 of the
Supplementary Material). The difference is largest for the instances
with 160 to 400 trips, of which the unrestricted MIP solves 8 and our full approach 36. The B\&P proves optimality for 10 of the 80 instances, all with 80 or 100 trips. For 47 of the 80 instances, our approach proves optimality in less than a tenth of the time that the B\&P spends on them. Our approach obtains the bound from a single LP,
3 to 154 seconds after the start for the instances with up to 200
trips, whereas the B\&P completes its root node after 75 to 5{,}386
seconds and, for the instances with 320 or more trips, not within
the time limit. As already observed by \mbox{\citet{horvath2019computing}}, the B\&P 
spends most of its computational time on column generation at the 
root node. In contrast, our approach exploits the dual values of 
the LP to restrict the formulation (\mbox{Section~\ref{sec:restricted}}), 
yielding MIPs that are sufficiently small to be handled by a 
general-purpose MIP solver. The only instance for which the B\&P 
finds a better solution than our approach is 800A01, where this 
solution is obtained during the first stage at the root node.

\begin{table}[t]
\centering
\caption{Results per instance group under the extended time limits:
number of instances solved to optimality, number of instances in which
the B\&P completes the root node (Root), average relative gap with
respect to the best lower bound of all methods, and average total
time in seconds.}
\label{tab:summary_extended}
\small
\setlength{\tabcolsep}{13.39pt}
\begin{tabular}{@{}r rrr rrrr@{}}
\toprule
& \multicolumn{3}{c}{\textbf{Our approach}} & \multicolumn{4}{c}{\textbf{B\&P}} \\
\cmidrule(lr){2-4}\cmidrule(lr){5-8}
Trips & Optimal & Gap (\%) & Time (s) & Optimal & Root & Gap (\%) & Time (s) \\
\midrule
80  & 10 & 0.002 & 25 & 5 & 10 & 0.541 & 6{,}002 \\
100 & 10 & 0.002 & 84 & 5 & 10 & 0.564 & 5{,}902 \\
160 & 10 & 0.006 & 1{,}521 & 0 & 10 & 3.107 & 10{,}828 \\
200 & 10 & 0.005 & 1{,}044 & 0 & 10 & 3.574 & 10{,}833 \\
320 & 7 & 0.114 & 7{,}325 & 0 & 0 & 5.800 & 21{,}675 \\
400 & 9 & 0.004 & 5{,}042 & 0 & 0 & 2.881 & 21{,}724 \\
640 & 10 & 0.000 & 7{,}783 & 0 & 0 & 1.573 & 21{,}790 \\
800 & 1 & 0.746 & 20{,}620 & 0 & 0 & 0.969 & 21{,}855 \\
\bottomrule
\end{tabular}
\end{table}

\medskip
\paragraph*{Comparison with existing approaches}
Table~\ref{tab:comparison_typeA} compares the proposed approach with
previously published methods on the type~A benchmark instances. For
each instance group, we report the average numbers of vehicles and
drivers, their total, and the total solution time. This follows the literature on these benchmarks, since most previous
studies do not report objective values per instance.  For comparability, we exclude the results of
\citet{mesquita2008partitioning} and \citet{mesquita2009branching}, as
these studies consider only a subset of the duty types and relax several
standard crew-scheduling restrictions. In every group, our approach attains the smallest total and improves the best previously published results by 1.8\% to 4.6\%, including those of the best heuristic and matheuristic approaches. The largest
absolute gains are observed for instances with 640 and 800 trips, with
average reductions of 6.4 and 9.7 drivers, respectively. Although the times stem from different hardware, our
approach is also faster on average than all other approaches for up to
400 trips and needs at most about half of their time for up to 200
trips.

\subsection{Results on Real-World Instances from the Netherlands}
\label{sec:real_world}

We further use real-world timetables of the Dutch bus operator Qbuzz
from the regions of Groningen and Utrecht, which
\citet{tenbosch2026scheduling} published for the single-depot electric
vehicle scheduling problem. Since these timetables come with one or two
depots, we derive multiple-depot instances. A merged instance combines
two timetables of the same city, which share the depot \inst{gngstr} and
together use two depots, and six
scenario instances add the neighboring depots of the operator's
deadhead table. Together with the eight source instances, the 15
instances comprise 183 to 646 trips and one to five depots. As in the benchmark instances, every trip may be operated from every depot of an instance, and all runs use all depots of an instance. Section~S2 of the Supplementary Material describes the
construction of the instances and all modeling assumptions. As for
the benchmark instances, the time limit is 10{,}800 seconds for
instances with up to 200 trips and 21{,}600 seconds otherwise.
Table~\ref{tab:real_world} summarizes the results of our approach and
of the B\&P per instance kind, and Table~S7 of the Supplementary
Material reports them for every instance. Our approach proves
optimality for 8 of the 15 instances and the B\&P for 2. For every
instance, the best solution of our approach is at least as good as
that of the B\&P. On the scenario instances, the B\&P ends with an
average gap of 9.3\% compared with 0.2\% for our approach. Adding the
neighboring depots reduces the costs of the source timetables by up to
15\% (\inst{QB\_qlink\_7-8}), mainly through fewer drivers.

\begin{table}[t]
\centering
\caption{Results on the real-world instances per instance kind:
number of instances solved to optimality, number of instances in which
the B\&P completes the root node (Root), average relative gap with
respect to the best lower bound of both methods, and average total
time in seconds.}
\label{tab:real_world}
\small
\setlength{\tabcolsep}{8.31pt}
\begin{tabular}{@{}l r rrr rrrr@{}}
\toprule
& & \multicolumn{3}{c}{\textbf{Our approach}} & \multicolumn{4}{c}{\textbf{B\&P}} \\
\cmidrule(lr){3-5}\cmidrule(lr){6-9}
Kind & Instances & Optimal & Gap (\%) & Time (s) & Optimal & Root & Gap (\%) & Time (s) \\
\midrule
Source & 8 & 5 & 0.372 & 9{,}802 & 2 & 6 & 1.421 & 13{,}632 \\
Merged & 1 & 0 & 0.826 & 21{,}602 & 0 & 0 & 4.923 & 21{,}669 \\
Scenario & 6 & 3 & 0.175 & 9{,}911 & 0 & 3 & 9.314 & 16{,}231 \\
\bottomrule
\end{tabular}
\end{table}

\section{Conclusion}
\label{sec:Conclusion}

In this paper, we introduced the first flow-based IP formulation of
the classical MDVCSP that represents all feasible duties without
enumerating them. The resulting exact approach solves only LPs and MIPs
of this formulation and of restrictions of it with a standard solver
and requires no custom decomposition scheme such as branch-and-price.  We also developed exact network reductions and a solution approach
based on path-reduced cost fixing, whose bounds combine the vehicle and crew
networks, so that the same restricted formulations serve both as heuristics
and as proofs of optimality. It branches once on the number of
duties and uses primal heuristics derived from the same network
representation.

Our computational experiments show that the proposed approach proves
optimality for 67 of the 80 benchmark instances and, within short
computation times, improves upon the best previously published average
combined vehicle-and-driver count in every benchmark group. It also outperforms the B\&P under identical hardware conditions, both
on the benchmark instances and on the real-world instances from the
Netherlands.
As an unrestricted MIP, the formulation already proves optimality for
28 instances. Path-reduced cost fixing with core restrictions raises this number to 67.
Beyond obtaining new best-known solutions, our extended-time
experiments provide valid global lower bounds for all type~A benchmark
instances with four depots considered. To the best of our knowledge,
this is the first study to report such bounds for the complete
benchmark set, including the groups with 640 and 800 trips, which were
not considered in previous computational studies of exact approaches.

However, the approach is subject to a few limitations. Proving optimality remains challenging for several instances.
The elimination is effective when the gap between the best
solution and the LP bound is small compared with the fixed costs: the
final restricted formulations retain 4\% to 22\% of the SEN edges for
up to 640 trips, but almost 90\% for 800 trips, where the LP
relaxation also takes two to five hours. The reported performance also depends on the capabilities of a commercial MIP solver, and the study is further restricted to the classical MDVCSP with a homogeneous fleet of conventional vehicles and does not consider electric vehicles, trip time windows, or multi-day duty rostering.

Future research should strengthen the dual side of the approach, for
instance by several dual solutions per LP, which could improve reduced-cost fixing in arc-flow formulations~\citep{delima2023exact}, or by faster algorithms for larger LP relaxations. The SENs could also be extended to represent limited
driving ranges, charging decisions, trip time windows, and multi-day
rostering requirements. Finally, when global optimality need not be guaranteed, heuristic
network reductions could improve computational performance by removing
components that are unlikely to be needed for high-quality solutions.
Machine-learning-based methods, as explored, for example, by
\citet{porrmann2021learning}, could guide the selection of these
components.

\section*{CRediT authorship contribution statement}

Jonas Maximilian Brenker: Conceptualization, Data curation, Investigation, Methodology, Software, Writing -- original draft, Writing -- review
\& editing. Guido Schryen: Writing -- review \& editing. Michael Römer: Supervision, Conceptualization, Methodology, Writing -- review
\& editing.

\section*{Funding}

This research did not receive any specific grant from funding agencies in the public, commercial, or not-for-profit sectors.

\section*{Declaration of generative AI and AI-assisted
technologies in the manuscript preparation process}

During the preparation of this manuscript, the authors used Claude Code (Anthropic) for language editing and coding assistance. All AI-assisted output was reviewed and verified by the authors, who take full responsibility for the content of the manuscript.

\section*{Declaration of competing interest}

The authors declare that they have no known competing financial interests or personal relationships that could have appeared to influence the work reported in this paper.

\section*{Data and code availability}
The benchmark instances used in this study are publicly available.
The instances with 80 to 400 trips were introduced by
\citet{huisman2005multiple} and can be obtained from
\citet{huisman2003instances}. The instances with 640 and 800 trips
can be obtained from \citet{simoes2021instances}. The real-world
instances are derived from the Qbuzz timetables published by
\citet{tenbosch2026scheduling}. The Supplementary Material contains the
results for every instance, the construction and modeling assumptions
of the real-world instances, and further analyses of the network
reductions, the path bounds, and the B\&P. The conversion script and the source code developed in this study will be made publicly available upon acceptance of the manuscript.

\section*{Acknowledgements}

The authors thank Markó Horváth and Tamás Kis for helpful discussions and clarifications regarding implementation details of their branch-and-price approach. The authors gratefully acknowledge the funding of this project by computing time provided by the Paderborn Center for Parallel Computing (PC\textsuperscript{2}).

\appendix
\makeatletter
\gdef\thesection{\@Alph\c@section}
\def\section@appprefix{\appendixname~}
\def\@seccntformat#1{\csname #1@appprefix\endcsname\csname the#1\endcsname\@seccntDot\hskip 0.5em}
\makeatother
\section{Impact of Network Reduction Techniques}
\label{app:reductions}

Table~\ref{tab:reductions} reports the average network sizes per
instance group, summed over all depots. The constructed SENs already
use the shared construction and the break layer of
Section~\ref{sec:sen_reduction}. The graph reductions then remove
between 51\% and 64\% of their edges and between 60\% and 76\% of
their nodes. The construction time covers the TSNs, the SENs, and all
reductions on one core.

\begin{table}[H]
\centering
\caption{Average network sizes per instance group before and after the
graph reductions and network construction time in seconds.}
\label{tab:reductions}
\small
\setlength{\tabcolsep}{6.60pt}
\begin{tabular}{@{}rrrrrrrrr@{}}
\toprule
& & \multicolumn{2}{c}{\textbf{Constructed SEN}}
  & \multicolumn{2}{c}{\textbf{Reduced SEN}}
  & \multicolumn{2}{c}{\textbf{Reduction factor}} & \\
\cmidrule(lr){3-4}\cmidrule(lr){5-6}\cmidrule(lr){7-8}
Trips & TSN arcs & Nodes & Edges & Nodes & Edges & Nodes & Edges & Time (s) \\
\midrule
80  & 2{,}490 & 216{,}568 & 510{,}623 & 51{,}121 & 186{,}256 & 4.2 & 2.7 & 1.6 \\
100 & 3{,}144 & 327{,}212 & 799{,}152 & 79{,}523 & 293{,}085 & 4.1 & 2.7 & 1.7 \\
160 & 5{,}328 & 863{,}419 & 2{,}227{,}528 & 242{,}233 & 943{,}043 & 3.6 & 2.4 & 3.4 \\
200 & 6{,}853 & 1{,}272{,}660 & 3{,}460{,}022 & 364{,}222 & 1{,}463{,}618 & 3.5 & 2.4 & 4.6 \\
320 & 10{,}740 & 2{,}847{,}805 & 8{,}278{,}297 & 933{,}106 & 3{,}841{,}097 & 3.1 & 2.2 & 13.0 \\
400 & 14{,}212 & 4{,}209{,}916 & 13{,}180{,}612 & 1{,}435{,}690 & 6{,}217{,}342 & 2.9 & 2.1 & 18.9 \\
640 & 22{,}855 & 8{,}245{,}087 & 29{,}530{,}765 & 3{,}098{,}901 & 14{,}350{,}493 & 2.7 & 2.1 & 35.4 \\
800 & 28{,}317 & 11{,}332{,}789 & 43{,}649{,}984 & 4{,}509{,}718 & 21{,}571{,}264 & 2.5 & 2.0 & 61.8 \\
\bottomrule
\end{tabular}
\end{table}

Table~\ref{tab:reduction_steps} shows the effect of the individual
steps on the number of edges, which are the crew-flow variables of the
formulation. For every step, it reports the edges removed by the step
within the full reduction (Contr.), the edges removed by pruning
followed by the step alone (Alone), and the increase of the reduced SEN
if the step is omitted from the full reduction (W/o). Node merging and
edge contraction account for most of the reduction. Within
the full reduction, node merging removes 26\% to 30\% of the edges and
19\% to 24\% of the nodes, and edge contraction removes 6\%
to 16\% of the edges and 25\% to 37\% of the nodes. Without
node merging, the reduced SEN has 51\% to 75\% more edges, and without
edge contraction 23\% to 48\% more edges and 65\% to 120\%
more nodes. Pruning removes 10\% to 15\% of the edges. Biclique compression
removes a further 4\% to 5\%, that is, 10\% to 12\% of the reduced
SEN, and no nodes. Node merging and biclique compression take most of the
reduction time. Tables~S8 and~S9 of the Supplementary Material report the
corresponding node counts and the results for the real-world instances
of Section~\ref{sec:real_world}, on which the steps have a similar
effect.

\begin{table}[H]
\centering
\caption{Effect of the individual graph reductions on the number of
SEN edges, averaged per instance group. Contr.\ and Alone are the
edges removed in \% of the constructed SEN, W/o is the increase in \%
of the reduced SEN.}
\label{tab:reduction_steps}
\small
\setlength{\tabcolsep}{8.19pt}
\begin{tabular}{@{}r r rrr rrr rrr@{}}
\toprule
& \textbf{Pruning}
  & \multicolumn{3}{c}{\textbf{Edge contraction}}
  & \multicolumn{3}{c}{\textbf{Node merging}}
  & \multicolumn{3}{c}{\textbf{Biclique compression}} \\
\cmidrule(lr){2-2}\cmidrule(lr){3-5}\cmidrule(lr){6-8}\cmidrule(lr){9-11}
Trips & Contr. & Contr. & Alone & W/o & Contr. & Alone & W/o & Contr. & Alone & W/o \\
\midrule
80  & 14.8 & 15.6 & 30.4 & 47.8 & 29.1 & 43.4 & 74.3 & 4.0 & 19.7 & 11.1 \\
100 & 14.3 & 15.0 & 29.2 & 47.1 & 29.9 & 43.1 & 75.1 & 4.2 & 19.8 & 11.6 \\
160 & 12.7 & 14.0 & 26.7 & 38.2 & 26.6 & 38.4 & 58.1 & 4.4 & 18.1 & 10.4 \\
200 & 12.2 & 13.0 & 25.2 & 38.1 & 27.8 & 38.3 & 60.5 & 4.6 & 18.1 & 11.0 \\
320 & 11.5 & 11.4 & 22.9 & 31.2 & 25.8 & 35.5 & 50.7 & 4.9 & 17.6 & 10.5 \\
400 & 10.8 & 10.1 & 20.9 & 29.1 & 27.0 & 35.4 & 51.7 & 4.9 & 17.3 & 10.4 \\
640 & 10.0 & 7.7 & 17.7 & 25.7 & 28.6 & 34.9 & 52.9 & 5.1 & 17.3 & 10.4 \\
800 & 9.7 & 6.4 & 16.1 & 23.3 & 29.6 & 35.0 & 53.7 & 4.9 & 17.1 & 10.0 \\
\bottomrule
\end{tabular}
\end{table}

\section{Duty-Type Properties}

\begin{table}[H]
\centering
\caption{Summary of duty types.}
\label{tab:duty_types}
\small
\setlength{\tabcolsep}{9.84pt}
\begin{tabular}{@{}l cc cc cc cc cc@{}}
\toprule
& \multicolumn{2}{c}{\textbf{Tripper}}
& \multicolumn{2}{c}{\textbf{Early}}
& \multicolumn{2}{c}{\textbf{Day}}
& \multicolumn{2}{c}{\textbf{Late}}
& \multicolumn{2}{c}{\textbf{Split}} \\
\cmidrule(lr){2-3}
\cmidrule(lr){4-5}
\cmidrule(lr){6-7}
\cmidrule(lr){8-9}
\cmidrule(lr){10-11}
& Min & Max & Min & Max & Min & Max & Min & Max & Min & Max \\
\midrule
start time   &      &      &      &       & 8:00 &       & 13:15 &      &      &       \\
end time     &      &      &      & 16:30 &      & 18:14 &       &      &      & 19:30 \\
piece length & 0:30 & 5:00 & 0:30 & 5:00  & 0:30 & 5:00  & 0:30  & 5:00 & 0:30 & 5:00 \\
break length & --   & --   & 0:45 &       & 0:45 &       & 0:45  &      & 1:30 &       \\
spread time  &      &      &      & 9:45  &      & 9:45  &       & 9:45 &      & 12:00 \\
working time &      &      &      & 9:00  &      & 9:00  &       & 9:00 &      & 9:00 \\
\bottomrule
\end{tabular}
\end{table}

\clearpage
\newsavebox{\ecoptTableBox}
\newcommand{\ecoptTablePage}[2]{%
  \vbox to \textheight{%
    \hbox{\begin{minipage}[t][44pt][t]{\textwidth}#1\end{minipage}}%
    \sbox{\ecoptTableBox}{\rotatebox{-90}{%
      \begin{minipage}{\dimexpr\textheight-102pt\relax}
      \centering
      \singlespacing
      \expandafter\def\csname @captype\endcsname{table}
      \setlength{\abovecaptionskip}{0pt}
      \setlength{\belowcaptionskip}{3pt}
      \setlength{\aboverulesep}{1.3pt}
      \setlength{\belowrulesep}{1.5pt}
      #2%
      \end{minipage}%
    }}%
    \nointerlineskip
    \hbox to \textwidth{\hfil
      \raisebox{\depth}{%
        \ifdim\wd\ecoptTableBox>\textwidth
          \resizebox*{\textwidth}{\totalheight}{\usebox{\ecoptTableBox}}%
        \else
          \usebox{\ecoptTableBox}%
        \fi
      }%
    }%
    \vss
  }%
}

\ecoptTablePage{\section{Comparison with Existing Approaches on the Benchmark Instances}\label{app:comparison}}{
\caption{Average numbers of vehicles and drivers, their total,
and solution times in seconds, for type~A instances with four depots.}
\label{tab:comparison_typeA}
\scriptsize
\renewcommand{\arraystretch}{0.96}
\setlength{\tabcolsep}{3.5pt}

\begin{tabular*}{\linewidth}{@{\extracolsep{\fill}}lrrrrrrrr@{}}
\toprule
 & \multicolumn{8}{c}{\textbf{Instance Size (Trips)}} \\
\cmidrule(l){2-9}
\textbf{Approach} & 80 & 100 & 160 & 200 & 320 & 400 & 640 & 800 \\
\midrule

\multicolumn{9}{l}{\textbf{Our approach}} \\
\quad time
 & 24 & 89 & 412 & 471 & 1{,}521 & 1{,}966 & 2{,}405 & 2{,}409 \\
\quad vehicles
 & 9.2 & 11.0 & 14.8 & 18.4 & 26.7 & 32.9 & 56.9 & 66.9 \\
\quad drivers
 & 18.3 & 21.7 & 29.7 & 36.2 & 53.2 & 64.5 & 113.0 & 132.5 \\
\quad total
 & \textbf{27.5} & \textbf{32.7} & \textbf{44.5} & \textbf{54.6} & \textbf{79.9} & \textbf{97.4} & \textbf{169.9} & \textbf{199.4} \\
\quad impr. (\%)
 & 1.8 & 1.8 & 4.3 & 4.0 & 3.2 & 3.4 & 3.6 & 4.6 \\
\midrule

\multicolumn{9}{l}{\citet{simoes2021matheuristic}} \\
\quad time & 900 & 900 & 900 & 900 & 2{,}400 & 2{,}400 & 2{,}400 & 2{,}400 \\
\quad vehicles & 9.2 & 11.0 & 14.8 & 18.4 & 26.7 & 32.9 & 56.9 & 66.9 \\
\quad drivers & 19.7 & 23.1 & 31.7 & 38.5 & 55.8 & 67.9 & 119.4 & 142.2 \\
\quad total & 28.9 & 34.1 & 46.5 & 56.9 & 82.5 & 100.8 & 176.3 & 209.1 \\
\midrule

\multicolumn{9}{l}{\citet{horvath2019computing}} \\
\quad time & 914.6 & 1{,}007.0 & $\gg 10{,}800$ & -- & -- & -- & -- & -- \\
\quad vehicles & 9.5 & 11.4 & -- & -- & -- & -- & -- & -- \\
\quad drivers & 18.5 & 21.9 & -- & -- & -- & -- & -- & -- \\
\quad total & 28.0 & 33.3 & 50.5 & -- & -- & -- & -- & -- \\
\midrule

\multicolumn{9}{l}{\citet{kliewer2012multiple}} \\
\quad time & 326 & 523 & 1{,}368 & 1{,}824 & 9{,}531 & 11{,}018 & 27{,}336 & -- \\
\quad vehicles & 9.2 & 11.0 & 14.8 & 18.4 & 26.7 & 32.9 & -- & -- \\
\quad drivers & 19.2 & 22.8 & 31.7 & 39.0 & 56.4 & 69.5 & -- & -- \\
\quad total & 28.4 & 33.8 & 46.5 & 57.4 & 83.1 & 102.4 & 178.5 & -- \\
\midrule

\multicolumn{9}{l}{\citet{steinzen2010time}} \\
\quad time & 235 & 369 & 1{,}579 & 2{,}730 & 14{,}325 & 20{,}320 & 57{,}235 & -- \\
\quad vehicles & 9.2 & 11.0 & 14.8 & 18.4 & 26.7 & 32.9 & 56.9 & -- \\
\quad drivers & 19.1 & 22.7 & 31.8 & 38.8 & 55.8 & 67.9 & 120.4 & -- \\
\quad total & 28.2 & 33.7 & 46.6 & 57.2 & 82.5 & 100.8 & 177.3 & -- \\
\midrule

\multicolumn{9}{l}{\citet{borndorfer2008bundle}} \\
\quad time & 780 & 1{,}260 & 2{,}640 & 6{,}360 & 19{,}680 & 43{,}200 & -- & -- \\
\quad vehicles & 9.2 & 11.2 & 15.0 & 18.5 & 26.7 & 33.1 & -- & -- \\
\quad drivers & 20.4 & 24.5 & 32.7 & 40.5 & 56.1 & 68.9 & -- & -- \\
\quad total & 29.6 & 35.7 & 47.7 & 59.0 & 82.8 & 102.0 & -- & -- \\
\midrule

\multicolumn{9}{l}{\citet{huisman2005multiple}} \\
\quad time & -- & -- & -- & -- & -- & -- & -- & -- \\
\quad vehicles & 9.2 & 11.0 & 14.8 & 18.4 & -- & -- & -- & -- \\
\quad drivers & 20.5 & 25.3 & 34.1 & 41.6 & -- & -- & -- & -- \\
\quad total & 29.7 & 36.3 & 48.9 & 60.0 & -- & -- & -- & -- \\
\bottomrule
\end{tabular*}
\par\smallskip
\begin{minipage}{\linewidth}
\scriptsize
\emph{Note.}
Times are reported as published and were obtained on different
hardware. For our approach, the results for 640 and 800 trips are
those of the FVFH (Section~\ref{sec:benchmark_instances}). For \citet{horvath2019computing}, time-limit results are reported. For
\citet{huisman2005multiple}, results are for the first integrated
algorithm, and times are omitted because they cover only the
lower-bound phase. The best totals are highlighted. For
\citet{steinzen2010time}, the 56.9 vehicles for 640 trips are implied
by 120.4 drivers and a total of 177.3, whereas their table reports the
inconsistent value of 59.9 vehicles. For \citet{kliewer2012multiple},
results of the integrated approach without time windows are reported. The improvement is
$100\cdot(n^{\mathrm{prev}}-n^{\mathrm{ours}})/n^{\mathrm{prev}}$,
where $n^{\mathrm{ours}}$ is our average total and $n^{\mathrm{prev}}$
is the best previously published average total for the corresponding
instance group.
\end{minipage}
}

\clearpage

\section{Branch-and-Price Benchmark}
\label{app:bp}

For a comparison on identical hardware, we implement a
branch-and-price algorithm based on that of
\citet{horvath2019computing}, the only previously published exact
method for the MDVCSP. It works on the TSNs of
Section~\ref{sec:tsn} and applies the duty rules of
Section~\ref{sec:sen}, so that both approaches solve the same problem
on the same data.

\medskip
\paragraph*{Master problem}
As in \citet{horvath2019computing}, the master problem has vehicle flow
variables $y_a^d$ only for the depot arcs, that is, the depot-waiting
arcs and the circulation arc of each depot $d$, and one variable
$\lambda_P\geq0$ for every duty $P$ of depot $d$. A duty consists of
one or two pieces of work. Each piece is a path of driver-attended arcs
of $G_d$ between two vertices at which a piece may start or end. The
cost of a duty comprises its fixed and working-time costs and the
vehicle costs of the arcs of its pieces. Every trip is covered by exactly
one duty, and at every vertex of $G_d$, the pieces ending there and
the inflow on depot arcs balance the pieces starting there and the
outflow on depot arcs. The vehicle flow on the driver-attended arcs is
thus implied by the duties. As in our formulation and
in \citet{steinzen2010time}, the number of duties on a pull-out or
pull-in arc~$a$ is bounded by its capacity~$u_a$, which
\citet{horvath2019computing} omit as a technical constraint but which
can raise the LP bound.

The LP relaxation of this master problem is the Dantzig--Wolfe
reformulation of the LP relaxation of
formulation~\eqref{eq:integrated_objective}--\eqref{eq:count_domains}
in which the crew flows of each depot form a subproblem and the
vehicle flows on the driver-attended arcs are eliminated by the
linking constraints~\eqref{eq:vehicle_crew_linking}, so that their
capacities become constraints on the duties. Since the crew
flow polytope of each SEN is integral and its source--sink paths
represent exactly the feasible duties, both relaxations have the same
optimal value~\citep{lubbecke2005selected}. The root bound of the B\&P therefore equals our LP bound. 

\medskip
\paragraph*{Pricing}
For depot $d$, let $\pi_\tau$, $\mu_v$, and $\kappa_a\leq0$ denote the
dual values of the trip constraint of $\tau$, of the vertex constraint
of $v$, and of the capacity constraint of the pull-out or pull-in
arc~$a$. A piece of work $p$ from $u$ to $v$ then has the reduced cost
$h(p)+\mu_u-\mu_v-\sum_{\tau\in\mathcal{T}(p)}\pi_\tau-\sum_{a\in\mathcal{P}(p)}\kappa_a$,
where $h(p)$ is the vehicle and crew cost of its arcs, and
$\mathcal{T}(p)$ and $\mathcal{P}(p)$ are the sets of its trips and of
its pull-out and pull-in arcs. Following \citet{horvath2019computing},
pricing proceeds in the two phases established for integrated vehicle
and crew scheduling
\citep{freling2003models,huisman2005multiple,steinzen2010time}:
generating pieces of work and combining them into duties. First, one pass over the
driver-attended arcs in topological order yields, for each vertex $u$
at which a piece may start, the cheapest piece from $u$ to every vertex
$v$ at which a piece may end and whose length lies between $P_{\min}$
and $P_{\max}$. Since the start time, end time, and length of a piece
depend only on $u$ and $v$, the cheapest piece per pair suffices, as
in \citet{steinzen2010time}.
Second, the pieces are combined into duties. Every piece yields a
Tripper duty. For every first piece and each of the two two-piece
classes, the cheapest compatible second piece is determined from the
second pieces grouped by start time and sorted by duty end. With prefix
minima of their reduced costs, the break and spread bounds reduce to a
range query, and only the working-time bound is checked explicitly.
The pricing thus returns a duty of minimum reduced cost for every
depot, so that every iteration yields a valid Lagrangian bound.
\citet{steinzen2010time} formulate the second phase as a
resource-constrained shortest-path problem with the resources working
time, spread time, and number of pieces and solve it by dynamic
programming with dominance rules, which also covers duties with more
than two pieces. Here, a duty has at most two pieces, and all its
resources depend only on the start and end vertices of its pieces.
The pairing step therefore checks all duty rules directly, without
resource labels, and the pricing problem is solved exactly and in
polynomial time. Up to 300 duties of negative reduced cost are added
per depot and iteration, and the column generation uses the automatic
dual smoothing of \citet{pessoa2018automation}. Gurobi solves the
restricted master problems by the warm-started primal simplex method.

\medskip
\paragraph*{Start solution and primal solutions}
As in \citet{horvath2019computing}, the initial
restricted master problem contains the duties of a sequential
solution. We use the solution of the FVFH (Section~\ref{sec:fvfh}),
which also initializes our approach and receives the same share of the time
budget. Further solutions are obtained by solving the restricted master
problem with the current columns as a MIP
\citep{horvath2019computing}, at the root node and at
every tenth node, each time for at most 5\% of the time budget and at
most 600 seconds. Following their approach, the root node is solved in
two stages. The first stage, which receives at
most 10\% of the time budget, generates only duties whose pieces of
work start and end at the depot, for which the vertex constraints are
easy to satisfy, and ends with this MIP. Its columns and its best
solution start the second stage, which generates all duties.

\medskip
\paragraph*{Branching}
The algorithm branches on the variables of the subproblems,
aggregated over the duties of each depot. It first branches on the
assignment of trips to depots, as in
\citet{horvath2019computing}: one branch requires
that trip $\tau$ is covered by a duty of depot $d$, and the other forbids
it. It then branches on the number of pieces of work that start or end
at a vertex and finally on the flows on depot arcs, each time on the
most fractional variable. All decisions are imposed as constraints of
the master problem, whose dual values enter the reduced costs, so that
the pricing remains unchanged. A solution is accepted only if all duty
variables are integral, and it is checked by the same duty and network checks as the solutions
of our approach and additionally for integrality, flow conservation,
and arc capacities. A node in which
all branching variables are integral but some duty variables are
fractional is not divided further, and its bound remains part of the
global lower bound.

\bibliographystyle{apalike}
\bibliography{references}

\begin{thebibliography}{}

\bibitem[Amberg \& Amberg, 2023]{amberg2023robust}
Amberg, B. \& Amberg, B. (2023).
\newblock Robust and cost-efficient integrated multiple depot vehicle and crew
  scheduling with controlled trip shifting.
\newblock {\em Transportation Science}, 57(1), 82--105.

\bibitem[Angelelli et~al., 2010]{angelelli2010kernel}
Angelelli, E., Mansini, R., \& Speranza, M.~G. (2010).
\newblock Kernel search: A general heuristic for the multi-dimensional knapsack
  problem.
\newblock {\em Computers \& Operations Research}, 37(11), 2017--2026.

\bibitem[Baldacci et~al., 2008]{baldacci2008exact}
Baldacci, R., Christofides, N., \& Mingozzi, A. (2008).
\newblock An exact algorithm for the vehicle routing problem based on the set
  partitioning formulation with additional cuts.
\newblock {\em Mathematical Programming}, 115(2), 351--385.

\bibitem[Bergman et~al., 2016]{bergman2016decision}
Bergman, D., Cire, A.~A., van Hoeve, W.-J., \& Hooker, J.~N. (2016).
\newblock {\em Decision Diagrams for Optimization}.
\newblock Springer.
\newblock \url{https://doi.org/10.1007/978-3-319-42849-9}

\bibitem[Bertossi et~al., 1987]{bertossi1987some}
Bertossi, A.~A., Carraresi, P., \& Gallo, G. (1987).
\newblock On some matching problems arising in vehicle scheduling models.
\newblock {\em Networks}, 17(3), 271--281.

\bibitem[Bodin et~al., 1983]{bodin1983routing}
Bodin, L.~D., Golden, B.~L., Assad, A.~A., \& Ball, M.~O. (1983).
\newblock Routing and scheduling of vehicles and crews: The state of the art.
\newblock {\em Computers \& Operations Research}, 10(2), 63--211.

\bibitem[Bornd{\"o}rfer et~al., 2008]{borndorfer2008bundle}
Bornd{\"o}rfer, R., L{\"o}bel, A., \& Weider, S. (2008).
\newblock A bundle method for integrated multi-depot vehicle and duty
  scheduling in public transit.
\newblock {\em Computer-aided {S}ystems in Public Transport}, 3--24. Springer.

\bibitem[Caprara et~al., 1999]{caprara1999heuristic}
Caprara, A., Fischetti, M., \& Toth, P. (1999).
\newblock A heuristic method for the set covering problem.
\newblock {\em Operations Research}, 47(5), 730--743.

\bibitem[de~Lima et~al., 2022]{delima2022arc}
de~Lima, V.~L., Alves, C., Clautiaux, F., Iori, M., \& Val{\'e}rio~de Carvalho,
  J.~M. (2022).
\newblock Arc flow formulations based on dynamic programming: Theoretical
  foundations and applications.
\newblock {\em European Journal of Operational Research}, 296(1), 3--21.

\bibitem[de~Lima et~al., 2023]{delima2023exact}
de~Lima, V.~L., Iori, M., \& Miyazawa, F.~K. (2023).
\newblock Exact solution of network flow models with strong relaxations.
\newblock {\em Mathematical Programming}, 197(2), 813--846.

\bibitem[Desrochers et~al., 1992]{desrochers1992new}
Desrochers, M., Desrosiers, J., \& Solomon, M. (1992).
\newblock A new optimization algorithm for the vehicle routing problem with
  time windows.
\newblock {\em Operations Research}, 40(2), 342--354.

\bibitem[Fischetti et~al., 1989]{fischetti1989fixed}
Fischetti, M., Martello, S., \& Toth, P. (1989).
\newblock The fixed job schedule problem with working-time constraints.
\newblock {\em Operations Research}, 37(3), 395--403.

\bibitem[Freling et~al., 2003]{freling2003models}
Freling, R., Huisman, D., \& Wagelmans, A.~P. (2003).
\newblock Models and algorithms for integration of vehicle and crew scheduling.
\newblock {\em Journal of Scheduling}, 6(1), 63--85.

\bibitem[Friberg \& Haase, 1999]{friberg1999exact}
Friberg, C. \& Haase, K. (1999).
\newblock An exact branch and cut algorithm for the vehicle and crew scheduling
  problem.
\newblock {\em Computer-Aided Transit Scheduling: Proceedings, Cambridge, MA,
  USA, August 1997}, 63--80. Springer.

\bibitem[Ge et~al., 2024]{ge2024revisiting}
Ge, L., Kliewer, N., Nourmohammadzadeh, A., Vo{\ss}, S., \& Xie, L. (2024).
\newblock Revisiting the richness of integrated vehicle and crew scheduling.
\newblock {\em Public Transport}, 16(3), 775--801.

\bibitem[Gintner et~al., 2006]{gintner2006adaptive}
Gintner, V., Kramkowski, S., Steinzen, I., \& Suhl, L. (2006).
\newblock Adaptive {D}ienst- und {U}mlaufplanung im {{\"O}PNV}.
\newblock {\em Operations Research Proceedings 2005: Selected Papers of the
  Annual International Conference of the German Operations Research Society
  (GOR), Bremen, September 7--9, 2005}, 55--60.

\bibitem[{Gurobi Optimization, LLC}, 2026]{gurobi}
{Gurobi Optimization, LLC} (2026).
\newblock {\em {Gurobi Optimizer Reference Manual}}.

\bibitem[Haase et~al., 2001]{haase2001simultaneous}
Haase, K., Desaulniers, G., \& Desrosiers, J. (2001).
\newblock Simultaneous vehicle and crew scheduling in urban mass transit
  systems.
\newblock {\em Transportation Science}, 35(3), 286--303.

\bibitem[Himmich et~al., 2020]{himmich2020primal}
Himmich, I., El~Hallaoui, I., \& Soumis, F. (2020).
\newblock Primal column generation framework for vehicle and crew scheduling
  problems.
\newblock {\em Networks}, 75(3), 291--309.

\bibitem[Horv{\'a}th \& Kis, 2019]{horvath2019computing}
Horv{\'a}th, M. \& Kis, T. (2019).
\newblock Computing strong lower and upper bounds for the integrated
  multiple-depot vehicle and crew scheduling problem with branch-and-price.
\newblock {\em Central European Journal of Operations Research}, 27(1), 39--67.

\bibitem[Huisman, 2003]{huisman2003instances}
Huisman, D. (2003).
\newblock {\em Random data instances for multiple-depot vehicle and crew
  scheduling}.
\newblock Accessed August 3, 2026,
  \url{https://personal.eur.nl/huisman/instances.htm}.

\bibitem[Huisman, 2007]{huisman2007column}
Huisman, D. (2007).
\newblock A column generation approach for the rail crew re-scheduling problem.
\newblock {\em European Journal of Operational Research}, 180(1), 163--173.

\bibitem[Huisman et~al., 2005]{huisman2005multiple}
Huisman, D., Freling, R., \& Wagelmans, A.~P. (2005).
\newblock Multiple-depot integrated vehicle and crew scheduling.
\newblock {\em Transportation Science}, 39(4), 491--502.

\bibitem[Ibarra-Rojas et~al., 2015]{ibarra2015planning}
Ibarra-Rojas, O.~J., Delgado, F., Giesen, R., \& Mu{\~n}oz, J.~C. (2015).
\newblock Planning, operation, and control of bus transport systems: A
  literature review.
\newblock {\em Transportation Research Part B: Methodological}, 77, 38--75.

\bibitem[Irnich et~al., 2010]{irnich2010path}
Irnich, S., Desaulniers, G., Desrosiers, J., \& Hadjar, A. (2010).
\newblock Path-reduced costs for eliminating arcs in routing and scheduling.
\newblock {\em INFORMS Journal on Computing}, 22(2), 297--313.

\bibitem[Kliewer et~al., 2012]{kliewer2012multiple}
Kliewer, N., Amberg, B., \& Amberg, B. (2012).
\newblock Multiple depot vehicle and crew scheduling with time windows for
  scheduled trips.
\newblock {\em Public Transport}, 3(3), 213--244.

\bibitem[Kliewer et~al., 2006]{kliewer2006time}
Kliewer, N., Mellouli, T., \& Suhl, L. (2006).
\newblock A time--space network based exact optimization model for multi-depot
  bus scheduling.
\newblock {\em European Journal of Operational Research}, 175(3), 1616--1627.

\bibitem[Laurent \& Hao, 2008]{laurent2008simultaneous}
Laurent, B. \& Hao, J.-K. (2008).
\newblock Simultaneous vehicle and crew scheduling for extra urban transports.
\newblock {\em International Conference on Industrial, Engineering and Other
  Applications of Applied Intelligent Systems}, 466--475.

\bibitem[Lin, 2000]{lin2000computational}
Lin, X. (2000).
\newblock On the computational complexity of edge concentration.
\newblock {\em Discrete Applied Mathematics}, 101(1-3), 197--205.

\bibitem[L{\"u}bbecke \& Desrosiers, 2005]{lubbecke2005selected}
L{\"u}bbecke, M.~E. \& Desrosiers, J. (2005).
\newblock Selected topics in column generation.
\newblock {\em Operations Research}, 53(6), 1007--1023.

\bibitem[Mellouli, 2001]{mellouli2001network}
Mellouli, T. (2001).
\newblock A network flow approach to crew scheduling based on an analogy to an
  aircraft/train maintenance routing problem.
\newblock {\em Computer-Aided Scheduling of Public Transport}, volume 505 of
  {\em Lecture Notes in Economics and Mathematical Systems}, 91--120. Springer.
\newblock \url{https://doi.org/10.1007/978-3-642-56423-9_6}

\bibitem[Mesquita et~al., 2013]{mesquita2013decomposition}
Mesquita, M., Moz, M., Paias, A., \& Pato, M. (2013).
\newblock A decomposition approach for the integrated vehicle-crew-roster
  problem with days-off pattern.
\newblock {\em European Journal of Operational Research}, 229(2), 318--331.

\bibitem[Mesquita \& Paias, 2008]{mesquita2008partitioning}
Mesquita, M. \& Paias, A. (2008).
\newblock Set partitioning/covering-based approaches for the integrated vehicle
  and crew scheduling problem.
\newblock {\em Computers \& Operations Research}, 35(5), 1562--1575.

\bibitem[Mesquita et~al., 2009]{mesquita2009branching}
Mesquita, M., Paias, A., \& Resp{\'\i}cio, A. (2009).
\newblock Branching approaches for integrated vehicle and crew scheduling.
\newblock {\em Public Transport}, 1(1), 21--37.

\bibitem[Perumal et~al., 2020]{perumal2020review}
Perumal, S. S.~G., Lusby, R.~M., \& Larsen, J. (2020).
\newblock A review of integrated approaches for optimizing electric vehicle and
  crew schedules.
\newblock Technical report, Technical University of Denmark.

\bibitem[Perumal et~al., 2022]{perumal2022electric}
Perumal, S. S.~G., Lusby, R.~M., \& Larsen, J. (2022).
\newblock Electric bus planning \& scheduling: A review of related problems and
  methodologies.
\newblock {\em European Journal of Operational Research}, 301(2), 395--413.

\bibitem[Pessoa et~al., 2018]{pessoa2018automation}
Pessoa, A., Sadykov, R., Uchoa, E., \& Vanderbeck, F. (2018).
\newblock Automation and combination of linear-programming based stabilization
  techniques in column generation.
\newblock {\em INFORMS Journal on Computing}, 30(2), 339--360.
\newblock \url{https://doi.org/10.1287/ijoc.2017.0784}

\bibitem[Porrmann \& R{\"o}mer, 2021]{porrmann2021learning}
Porrmann, T. \& R{\"o}mer, M. (2021).
\newblock Learning to reduce state-expanded networks for multi-activity shift
  scheduling.
\newblock {\em International Conference on Integration of Constraint
  Programming, Artificial Intelligence, and Operations Research}, 383--391.

\bibitem[Revuz, 1992]{revuz1992minimisation}
Revuz, D. (1992).
\newblock Minimisation of acyclic deterministic automata in linear time.
\newblock {\em Theoretical Computer Science}, 92(1), 181--189.

\bibitem[R{\"o}mer, 2024]{romer2024block}
R{\"o}mer, M. (2024).
\newblock Block-based state-expanded network models for multi-activity shift
  scheduling.
\newblock {\em Journal of Scheduling}, 27(4), 341--361.

\bibitem[Sadykov et~al., 2021]{sadykov2021bucket}
Sadykov, R., Uchoa, E., \& Pessoa, A. (2021).
\newblock A bucket graph--based labeling algorithm with application to vehicle
  routing.
\newblock {\em Transportation Science}, 55(1), 4--28.

\bibitem[Sim{\~o}es, 2021]{simoes2021instances}
Sim{\~o}es, E. M.~L. (2021).
\newblock {\em {MDVCSP} instances}.
\newblock Accessed August 3, 2026,
  \url{https://sites.google.com/view/mdvcsp-instances}.

\bibitem[Sim{\~o}es et~al., 2021]{simoes2021matheuristic}
Sim{\~o}es, E. M.~L., Batista, L. D.~S., \& Souza, M. J.~F. (2021).
\newblock A matheuristic algorithm for the multiple-depot vehicle and crew
  scheduling problem.
\newblock {\em IEEE Access}, 9, 155897--155923.

\bibitem[Steinzen et~al., 2010]{steinzen2010time}
Steinzen, I., Gintner, V., Suhl, L., \& Kliewer, N. (2010).
\newblock A time-space network approach for the integrated vehicle- and
  crew-scheduling problem with multiple depots.
\newblock {\em Transportation Science}, 44(3), 367--382.

\bibitem[ten Bosch et~al., 2026]{tenbosch2026scheduling}
ten Bosch, W., Hoogeveen, H., van Kooten~Niekerk, M., \& de~Bruin, P. (2026).
\newblock Scheduling electric vehicles by simulated annealing with
  recombination through {ILP}.
\newblock {\em Public Transport}, 18(1), 211--228.

\bibitem[Vanderbeck et~al., 2026]{vanderbeck2026coluna}
Vanderbeck, F., Marques, G., Sadykov, R., Nesello, V., Javerzat, N., Pessoa,
  A., Bulh{\~o}es, T., Bentes, C., de~Lima, V.~L., \& Subramanian, A. (2026).
\newblock {Coluna.jl}: A branch-cut-and-price framework in {Julia}.
\newblock {\em INFORMS Journal on Computing}.
\newblock \url{https://doi.org/10.1287/ijoc.2025.1130}

\end{thebibliography}

\clearpage


\section*{Supplementary material}

# An Exact Arc-Flow Approach for Integrated Vehicle and Crew Scheduling – Supplementary Material


Jonas Maximilian Brenker, Guido Schryen, Michael Römer


This supplement contains material that complements the main text. It uses the abbreviations of the main text, namely TSN for time–space network, SEN for state-expanded network, LP for linear programming, MIP for mixed-integer programming, FVFH for the fixed vehicle-flow heuristic of Section 5.5.1 of the main document, and B&P for the branch-and-price algorithm. Section S1 reports the detailed results on the benchmark instances of Huisman et al. (2005) and Steinzen et al. (2010) for our approach, the B&P, and the unrestricted MIP, that is, the complete formulation solved with Gurobi from the FVFH solution without path-reduced cost fixing, the branch on the number of duties, the crew-aware vehicle flow, and the core and exact restrictions. Section S2 describes the construction of the real-world instances from the Netherlands, all modeling assumptions, and the detailed results on these instances. Section S3 reports the effect of the individual graph reductions on the numbers of nodes and on the real-world instances, and Section S4 compares the path bounds with bounds that consider each network separately, for the best-known solution and for the core restrictions of Section 5.5.3 of the main document. Section S5 compares the B&P with the published results of Horváth & Kis (2019). Section, table, and equation numbers without the prefix S refer to the main text.

# S1 Detailed Results on the Benchmark Instances

Table S1: Detailed comparison of our approach and the B&P under extended time limits for instances with 80 to 200 trips. LB and UB denote lower and upper bounds. The gap refers to the best lower bound of all methods. A dash marks an instance in which the B&P does not complete the root node and its intermediate column-generation bound is not reported.

| | **Our approach** | | | | | | **B&P** | | | | | |
|---|---|---|---|---|---|---|---|---|---|---|---|---|
| Instance | Root LB | Best UB | Best LB | Gap (%) | Veh./Drv. | Time (s) | Root LB | Best UB | Best LB | Gap (%) | Veh./Drv. | Time (s) |
| **80 trips** | | | | | | | | | | | | |
| A01 | 31,619.6 | 31,630.8 | 31,628.6 | 0.000 | (9, 16) | 10 | 31,619.6 | 31,630.8 | 31,630.8 | 0.000 | (9, 16) | 594 |
| A02 | 27,497.8 | 27,964.2 | 27,964.2 | 0.000 | (7, 15) | 46 | 27,497.7 | 29,020.3 | 27,497.7 | 3.639 | (8, 15) | 10,801 |
| A03 | 32,750.7 | 32,750.7 | 32,750.7 | 0.000 | (9, 17) | 5 | 32,750.7 | 32,750.7 | 32,750.7 | 0.000 | (9, 17) | 90 |
| A04 | 34,162.4 | 34,662.6 | 34,662.6 | 0.000 | (9, 18) | 89 | 34,162.4 | 34,779.2 | 34,162.4 | 0.335 | (9, 18) | 10,800 |
| A05 | 32,175.4 | 32,187.5 | 32,187.5 | 0.000 | (9, 17) | 6 | 32,175.4 | 32,187.5 | 32,185.7 | 0.000 | (9, 17) | 177 |
| A06 | 31,393.9 | 31,887.1 | 31,886.3 | 0.003 | (8, 17) | 17 | 31,393.9 | 32,089.5 | 31,393.9 | 0.633 | (8, 17) | 10,806 |
| A07 | 36,133.7 | 36,152.2 | 36,148.9 | 0.007 | (10, 19) | 17 | 36,133.7 | 36,152.2 | 36,148.6 | 0.007 | (10, 19) | 3,228 |
| A08 | 43,017.6 | 43,378.6 | 43,375.3 | 0.005 | (11, 23) | 37 | 43,017.6 | 43,496.3 | 43,017.6 | 0.276 | (11, 23) | 10,800 |
| A09 | 34,638.4 | 34,643.9 | 34,643.9 | 0.000 | (9, 18) | 7 | 34,638.4 | 34,643.9 | 34,643.9 | 0.000 | (9, 18) | 1,914 |
| A10 | 42,583.6 | 43,246.6 | 43,243.5 | 0.007 | (11, 23) | 18 | 42,583.6 | 43,469.9 | 42,583.6 | 0.521 | (11, 23) | 10,808 |
| **Avg.** | – | – | – | **0.002** | **(9.2, 18.3)** | **25** | – | – | – | **0.541** | **(9.3, 18.3)** | **6,002** |
| **100 trips** | | | | | | | | | | | | |
| A01 | 49,183.8 | 49,183.8 | 49,183.8 | 0.000 | (13, 26) | 9 | 49,183.8 | 49,183.8 | 49,183.8 | 0.000 | (13, 26) | 148 |
| A02 | 41,311.8 | 41,482.0 | 41,482.0 | 0.000 | (11, 21) | 295 | 41,311.8 | 42,365.4 | 41,311.8 | 2.085 | (11, 22) | 10,820 |
| A03 | 35,896.6 | 36,207.1 | 36,207.1 | 0.000 | (9, 19) | 206 | 35,896.6 | 37,314.9 | 35,896.6 | 2.969 | (9, 20) | 10,800 |
| A04 | 40,217.2 | 40,230.2 | 40,227.1 | 0.008 | (11, 21) | 13 | 40,217.2 | 40,230.2 | 40,226.6 | 0.008 | (11, 21) | 4,035 |
| A05 | 45,424.8 | 45,424.8 | 45,424.6 | 0.000 | (12, 24) | 9 | 45,424.8 | 45,424.8 | 45,424.8 | 0.000 | (12, 24) | 176 |
| A06 | 35,543.3 | 35,543.8 | 35,543.8 | 0.000 | (10, 18) | 8 | 35,543.3 | 35,546.0 | 35,543.3 | 0.006 | (10, 18) | 121 |
| A07 | 36,242.3 | 36,989.3 | 36,989.3 | 0.000 | (10, 19) | 59 | 36,242.3 | 37,060.8 | 36,242.3 | 0.193 | (10, 19) | 10,800 |
| A08 | 45,403.5 | 45,409.4 | 45,407.2 | 0.005 | (12, 24) | 8 | 45,403.5 | 45,409.4 | 45,405.4 | 0.005 | (12, 24) | 510 |
| A09 | 50,566.0 | 51,035.2 | 51,035.2 | 0.000 | (13, 27) | 225 | 50,566.0 | 51,201.3 | 50,566.0 | 0.324 | (13, 27) | 10,800 |
| A10 | 33,912.2 | 33,913.5 | 33,912.2 | 0.003 | (9, 18) | 9 | 33,912.2 | 33,928.9 | 33,912.2 | 0.049 | (9, 18) | 10,804 |
| **Avg.** | – | – | – | **0.002** | **(11.0, 21.7)** | **84** | – | – | – | **0.564** | **(11.0, 21.9)** | **5,902** |
| **160 trips** | | | | | | | | | | | | |
| A01 | 53,935.2 | 53,939.4 | 53,935.2 | 0.008 | (15, 27) | 51 | 53,935.2 | 54,025.2 | 53,935.2 | 0.167 | (15, 27) | 10,807 |
| A02 | 47,559.0 | 47,722.8 | 47,722.8 | 0.000 | (12, 25) | 186 | 47,559.0 | 50,997.8 | 47,559.0 | 6.422 | (14, 26) | 10,892 |
| A03 | 50,630.3 | 50,678.7 | 50,674.1 | 0.009 | (13, 26) | 250 | 50,630.3 | 52,816.2 | 50,630.3 | 4.056 | (14, 27) | 10,816 |
| A04 | 61,759.9 | 62,463.9 | 62,461.1 | 0.005 | (16, 32) | 251 | 61,759.9 | 65,052.4 | 61,759.9 | 3.983 | (17, 33) | 10,800 |
| A05 | 42,941.9 | 43,559.0 | 43,555.7 | 0.008 | (11, 23) | 198 | 42,941.9 | 43,640.4 | 42,941.9 | 0.194 | (11, 23) | 10,847 |
| A06 | 58,674.5 | 59,356.2 | 59,352.5 | 0.006 | (15, 31) | 514 | 58,674.5 | 59,597.1 | 58,674.5 | 0.410 | (15, 31) | 10,907 |
| A07 | 55,202.9 | 55,681.9 | 55,681.9 | 0.000 | (14, 29) | 546 | 55,202.9 | 58,310.0 | 55,202.9 | 4.507 | (15, 30) | 10,804 |
| A08 | 73,588.8 | 73,611.1 | 73,604.0 | 0.009 | (20, 37) | 315 | 73,588.8 | 78,092.8 | 73,588.8 | 5.748 | (21, 39) | 10,800 |
| A09 | 55,168.0 | 55,837.0 | 55,835.9 | 0.002 | (14, 29) | 5,634 | 55,168.0 | 56,820.5 | 55,168.0 | 1.733 | (14, 30) | 10,808 |
| A10 | 71,177.0 | 71,482.4 | 71,476.1 | 0.009 | (18, 37) | 7,262 | 71,177.0 | 74,336.1 | 71,177.0 | 3.847 | (18, 40) | 10,800 |
| **Avg.** | – | – | – | **0.006** | **(14.8, 29.6)** | **1,521** | – | – | – | **3.107** | **(15.4, 30.6)** | **10,828** |
| **200 trips** | | | | | | | | | | | | |
| A01 | 75,120.4 | 75,557.1 | 75,551.2 | 0.008 | (19, 39) | 5,348 | 75,120.4 | 80,516.4 | 75,120.4 | 6.167 | (19, 44) | 10,806 |
| A02 | 78,964.8 | 78,991.7 | 78,991.7 | 0.000 | (21, 41) | 1,072 | 78,964.8 | 79,045.6 | 78,964.8 | 0.068 | (21, 41) | 10,842 |
| A03 | 68,319.2 | 68,342.8 | 68,336.3 | 0.010 | (18, 35) | 758 | 68,319.2 | 71,024.8 | 68,319.2 | 3.785 | (19, 36) | 10,931 |
| A04 | 62,916.7 | 62,927.1 | 62,921.0 | 0.010 | (17, 32) | 353 | 62,916.7 | 62,973.3 | 62,916.7 | 0.083 | (17, 32) | 10,806 |
| A05 | 76,316.2 | 76,316.2 | 76,316.2 | 0.000 | (20, 39) | 127 | 76,316.2 | 79,295.3 | 76,316.2 | 3.757 | (20, 42) | 10,824 |
| A06 | 62,273.4 | 62,285.7 | 62,281.0 | 0.008 | (16, 32) | 295 | 62,273.4 | 70,142.7 | 62,273.4 | 11.208 | (16, 40) | 10,806 |
| A07 | 68,286.3 | 68,299.9 | 68,293.3 | 0.010 | (18, 35) | 157 | 68,286.3 | 68,302.1 | 68,286.3 | 0.013 | (18, 35) | 10,808 |
| A08 | 75,608.1 | 75,630.9 | 75,626.8 | 0.005 | (20, 39) | 293 | 75,608.1 | 75,632.0 | 75,610.2 | 0.0069 | (20, 39) | 10,805 |
| A09 | 87,883.7 | 88,329.1 | 88,329.1 | 0.000 | (23, 45) | 1,934 | 87,883.7 | 94,564.4 | 87,883.7 | 6.594 | (26, 47) | 10,800 |
| A10 | 46,510.5 | 46,510.5 | 46,510.5 | 0.000 | (12, 24) | 106 | 46,510.5 | 48,476.4 | 46,510.5 | 4.055 | (12, 26) | 10,905 |
| **Avg.** | – | – | – | **0.005** | **(18.4, 36.1)** | **1,044** | – | – | – | **3.574** | **(18.8, 38.2)** | **10,833** |

Table S2: Detailed comparison of our approach and the B&P under extended time limits for instances with 320 to 800 trips. LB and UB denote lower and upper bounds. The gap refers to the best lower bound of all methods. A dash marks an instance in which the B&P does not complete the root node and its intermediate column-generation bound is not reported.

| | **Our approach** | | | | | | **B&P** | | | | | |
|---|---|---|---|---|---|---|---|---|---|---|---|---|
| Instance | Root LB | Best UB | Best LB | Gap (%) | Veh./Drv. | Time (s) | Root LB | Best UB | Best LB | Gap (%) | Veh./Drv. | Time (s) |
| **320 trips** | | | | | | | | | | | | |
| A01 | 93,085.4 | 93,087.0 | 93,087.0 | 0.000 | (25, 47) | 378 | – | 95,065.0 | – | 2.081 | (25, 49) | 21,642 |
| A02 | 79,614.3 | 79,893.6 | 79,817.8 | 0.095 | (20, 41) | 21,601 | – | 92,311.7 | – | 13.534 | (20, 54) | 21,627 |
| A03 | 93,082.0 | 93,091.4 | 93,082.8 | 0.009 | (24, 48) | 1,853 | – | 106,904.4 | – | 12.929 | (24, 62) | 21,710 |
| A04 | 105,587.0 | 107,257.1 | 106,268.1 | 0.922 | (27, 55) | 21,602 | – | 110,251.6 | – | 3.613 | (27, 58) | 21,623 |
| A05 | 73,782.0 | 73,784.9 | 73,782.0 | 0.004 | (20, 37) | 528 | – | 79,710.1 | – | 7.437 | (20, 43) | 21,698 |
| A06 | 101,529.2 | 101,535.6 | 101,529.2 | 0.006 | (27, 51) | 825 | – | 105,395.9 | – | 3.669 | (27, 55) | 21,752 |
| A07 | 101,441.1 | 101,441.1 | 101,441.1 | 0.000 | (27, 52) | 419 | – | 105,418.0 | – | 3.773 | (27, 56) | 21,780 |
| A08 | 137,147.4 | 137,163.0 | 137,149.5 | 0.010 | (37, 69) | 1,494 | – | 141,117.9 | – | 2.812 | (37, 73) | 21,670 |
| A09 | 95,201.6 | 95,216.7 | 95,210.2 | 0.007 | (25, 48) | 2,949 | – | 97,183.7 | – | 2.031 | (25, 50) | 21,633 |
| A10 | 134,787.2 | 135,582.1 | 135,466.8 | 0.085 | (35, 69) | 21,601 | – | 144,293.9 | – | 6.117 | (35, 78) | 21,618 |
| **Avg.** | – | – | – | **0.114** | **(26.7, 51.7)** | **7,325** | – | – | – | **5.800** | **(26.7, 57.8)** | **21,675** |
| **400 trips** | | | | | | | | | | | | |
| A01 | 133,678.5 | 134,154.2 | 134,141.5 | 0.009 | (34, 69) | 12,081 | – | 137,114.6 | – | 2.168 | (34, 72) | 21,639 |
| A02 | 134,386.0 | 134,388.6 | 134,386.0 | 0.002 | (35, 69) | 1,171 | – | 137,361.1 | – | 2.166 | (35, 72) | 21,634 |
| A03 | 125,883.7 | 125,897.1 | 125,885.3 | 0.009 | (34, 64) | 2,856 | – | 135,713.4 | – | 7.242 | (34, 74) | 21,654 |
| A04 | 110,085.5 | 110,085.5 | 110,085.5 | 0.000 | (29, 56) | 1,359 | – | 114,066.8 | – | 3.490 | (29, 60) | 21,689 |
| A05 | 135,219.9 | 135,226.8 | 135,219.9 | 0.005 | (35, 69) | 3,183 | – | 137,215.8 | – | 1.455 | (35, 71) | 21,729 |
| A06 | 111,256.3 | 111,258.2 | 111,258.2 | 0.000 | (29, 57) | 1,827 | – | 117,237.3 | – | 5.100 | (29, 63) | 21,660 |
| A07 | 120,640.3 | 120,641.9 | 120,640.3 | 0.001 | (32, 61) | 1,577 | – | 121,636.4 | – | 0.819 | (32, 62) | 21,897 |
| A08 | 134,962.9 | 134,964.0 | 134,962.9 | 0.001 | (36, 69) | 1,568 | – | 140,925.5 | – | 4.231 | (36, 75) | 21,782 |
| A09 | 163,925.7 | 163,944.5 | 163,927.9 | 0.0101 | (43, 83) | 21,601 | – | 166,881.8 | – | 1.770 | (43, 86) | 21,709 |
| A10 | 84,474.4 | 84,474.4 | 84,474.4 | 0.000 | (22, 43) | 3,196 | – | 84,789.0 | – | 0.371 | (22, 43) | 21,843 |
| **Avg.** | – | – | – | **0.004** | **(32.9, 64.0)** | **5,042** | – | – | – | **2.881** | **(32.9, 67.8)** | **21,724** |
| **640 trips** | | | | | | | | | | | | |
| A01 | 197,768.8 | 197,768.8 | 197,768.8 | 0.000 | (52, 100) | 6,365 | – | 200,756.7 | – | 1.488 | (52, 103) | 21,808 |
| A02 | 269,665.7 | 269,667.0 | 269,665.7 | 0.000 | (70, 137) | 4,485 | – | 271,656.0 | – | 0.733 | (70, 139) | 21,688 |
| A03 | 249,569.6 | 249,569.6 | 249,569.6 | 0.000 | (66, 126) | 9,919 | – | 253,557.5 | – | 1.573 | (66, 130) | 21,714 |
| A04 | 172,636.2 | 172,636.2 | 172,636.2 | 0.000 | (45, 87) | 10,220 | – | 176,636.2 | – | 2.265 | (45, 91) | 21,906 |
| A05 | 225,169.7 | 225,169.7 | 225,169.7 | 0.000 | (59, 114) | 8,812 | – | 228,141.1 | – | 1.302 | (59, 117) | 21,685 |
| A06 | 202,621.2 | 202,621.2 | 202,621.2 | 0.000 | (53, 102) | 8,162 | – | 205,614.6 | – | 1.456 | (53, 105) | 21,757 |
| A07 | 224,330.4 | 224,330.4 | 224,330.4 | 0.000 | (59, 114) | 8,167 | – | 227,329.3 | – | 1.319 | (59, 117) | 21,729 |
| A08 | 222,402.7 | 222,403.1 | 222,402.7 | 0.000 | (59, 113) | 6,864 | – | 226,400.9 | – | 1.766 | (59, 117) | 21,777 |
| A09 | 205,755.4 | 205,755.4 | 205,755.4 | 0.000 | (54, 104) | 6,952 | – | 211,743.3 | – | 2.828 | (54, 110) | 22,094 |
| A10 | 196,894.7 | 196,895.3 | 196,894.8 | 0.000 | (52, 99) | 7,885 | – | 198,889.8 | – | 1.003 | (52, 101) | 21,741 |
| **Avg.** | – | – | – | **0.000** | **(56.9, 109.6)** | **7,783** | – | – | – | **1.573** | **(56.9, 113.0)** | **21,790** |
| **800 trips** | | | | | | | | | | | | |
| A01 | 240,463.1 | 242,460.9 | 240,463.1 | 0.824 | (63, 124) | 21,608 | – | 241,596.2 | – | 0.469 | (63, 123) | 21,881 |
| A02 | 236,590.6 | 238,590.6 | 236,590.6 | 0.838 | (61, 121) | 21,610 | – | 238,590.6 | – | 0.838 | (61, 121) | 21,863 |
| A03 | 266,038.9 | 268,038.9 | 266,038.9 | 0.746 | (70, 136) | 21,609 | – | 269,038.9 | – | 1.115 | (70, 137) | 22,077 |
| A04 | 224,639.4 | 225,639.4 | 224,639.4 | 0.443 | (58, 115) | 21,607 | – | 225,639.4 | – | 0.443 | (58, 115) | 21,744 |
| A05 | 263,480.2 | 264,480.2 | 263,480.2 | 0.378 | (69, 135) | 21,607 | – | 266,480.2 | – | 1.126 | (69, 137) | 21,794 |
| A06 | 227,388.6 | 230,369.9 | 227,388.6 | 1.294 | (60, 118) | 21,607 | – | 231,369.9 | – | 1.720 | (60, 119) | 21,791 |
| A07 | 298,185.0 | 300,175.7 | 298,185.0 | 0.663 | (77, 154) | 21,607 | – | 300,175.7 | – | 0.663 | (77, 154) | 21,862 |
| A08 | 285,942.7 | 288,996.6 | 285,942.7 | 1.057 | (74, 148) | 21,608 | – | 289,941.6 | – | 1.379 | (74, 149) | 21,788 |
| A09 | 275,950.8 | 275,950.8 | 275,950.8 | 0.000 | (73, 140) | 11,726 | – | 277,950.8 | – | 0.720 | (73, 142) | 21,854 |
| A10 | 243,755.7 | 246,749.1 | 243,755.7 | 1.213 | (64, 127) | 21,610 | – | 246,749.1 | – | 1.213 | (64, 127) | 21,891 |
| **Avg.** | – | – | – | **0.746** | **(66.9, 131.8)** | **20,620** | – | – | – | **0.969** | **(66.9, 132.4)** | **21,855** |

Table S3: Detailed results of the unrestricted MIP, which solves the complete formulation with Gurobi from the FVFH solution without path-reduced cost fixing, the branch on the number of duties, the crew-aware vehicle flow, and the core and exact restrictions, under extended time limits for instances with 80 to 200 trips, compared with our approach. Start UB is the cost of the FVFH solution. The gap refers to the best lower bound of all methods. A dash marks an instance in which Gurobi does not solve the root relaxation within the time limit and reports only a large negative bound, which is omitted.

| | **Unrestricted MIP** | | | | | | **Our approach** | | |
|---|---|---|---|---|---|---|---|---|---|
| Instance | Start UB | Best UB | Best LB | Gap (%) | Veh./Drv. | Time (s) | Best UB | Gap (%) | Time (s) |
| **80 trips** | | | | | | | | | |
| A01 | 36,525.2 | 31,630.8 | 31,629.0 | 0.000 | (9, 16) | 26 | 31,630.8 | 0.000 | 10 |
| A02 | 31,747.5 | 27,964.2 | 27,546.8 | 0.0000 | (7, 15) | 10,800 | 27,964.2 | 0.000 | 46 |
| A03 | 43,155.6 | 32,750.7 | 32,750.7 | 0.000 | (9, 17) | 9 | 32,750.7 | 0.000 | 5 |
| A04 | 38,551.5 | 34,662.6 | 34,216.2 | 0.0000 | (9, 18) | 10,800 | 34,662.6 | 0.000 | 89 |
| A05 | 43,364.7 | 32,187.5 | 32,187.5 | 0.000 | (9, 17) | 24 | 32,187.5 | 0.000 | 6 |
| A06 | 34,747.4 | 31,887.1 | 31,559.7 | 0.0025 | (8, 17) | 10,800 | 31,887.1 | 0.003 | 17 |
| A07 | 41,946.5 | 36,152.2 | 36,149.8 | 0.007 | (10, 19) | 46 | 36,152.2 | 0.007 | 17 |
| A08 | 47,293.9 | 43,376.4 | 43,376.4 | 0.000 | (11, 23) | 4,447 | 43,378.6 | 0.005 | 37 |
| A09 | 38,355.7 | 34,643.9 | 34,641.8 | 0.000 | (9, 18) | 43 | 34,643.9 | 0.000 | 7 |
| A10 | 47,191.6 | 43,246.6 | 42,916.4 | 0.0072 | (11, 23) | 10,800 | 43,246.6 | 0.007 | 18 |
| **Avg.** | – | – | – | **0.002** | **(9.2, 18.3)** | **4,780** | – | **0.002** | **25** |
| **100 trips** | | | | | | | | | |
| A01 | 53,098.0 | 49,183.8 | 49,183.8 | 0.000 | (13, 26) | 27 | 49,183.8 | 0.000 | 9 |
| A02 | 47,977.1 | 41,482.0 | 41,482.0 | 0.000 | (11, 21) | 1,419 | 41,482.0 | 0.000 | 295 |
| A03 | 41,973.9 | 36,207.1 | 36,002.1 | 0.0000 | (9, 19) | 10,800 | 36,207.1 | 0.000 | 206 |
| A04 | 46,043.2 | 40,230.2 | 40,226.2 | 0.008 | (11, 21) | 143 | 40,230.2 | 0.008 | 13 |
| A05 | 50,366.5 | 45,424.8 | 45,424.8 | 0.000 | (12, 24) | 31 | 45,424.8 | 0.000 | 9 |
| A06 | 40,405.2 | 35,546.0 | 35,543.3 | 0.006 | (10, 18) | 24 | 35,543.8 | 0.000 | 8 |
| A07 | 39,954.1 | 37,010.2 | 36,263.0 | 0.056 | (10, 19) | 10,800 | 36,989.3 | 0.000 | 59 |
| A08 | 49,224.6 | 45,411.6 | 45,407.2 | 0.010 | (12, 24) | 42 | 45,409.4 | 0.005 | 8 |
| A09 | 57,771.2 | 51,035.2 | 50,730.0 | 0.0000 | (13, 27) | 10,800 | 51,035.2 | 0.000 | 225 |
| A10 | 46,113.8 | 33,915.7 | 33,912.4 | 0.010 | (9, 18) | 62 | 33,913.5 | 0.003 | 9 |
| **Avg.** | – | – | – | **0.009** | **(11.0, 21.7)** | **3,415** | – | **0.002** | **84** |
| **160 trips** | | | | | | | | | |
| A01 | 59,826.1 | 53,939.4 | 53,935.2 | 0.008 | (15, 27) | 449 | 53,939.4 | 0.008 | 51 |
| A02 | 53,404.9 | 47,765.7 | 47,559.0 | 0.090 | (12, 25) | 10,800 | 47,722.8 | 0.000 | 186 |
| A03 | 63,260.7 | 55,601.7 | 50,630.3 | 8.862 | (13, 31) | 10,800 | 50,678.7 | 0.009 | 250 |
| A04 | 67,455.1 | 67,455.1 | 61,759.9 | 7.404 | (16, 37) | 10,800 | 62,463.9 | 0.005 | 251 |
| A05 | 51,410.5 | 48,583.2 | 42,941.9 | 10.348 | (11, 28) | 10,800 | 43,559.0 | 0.008 | 198 |
| A06 | 64,137.3 | 63,453.0 | 58,674.5 | 6.462 | (15, 35) | 10,800 | 59,356.2 | 0.006 | 514 |
| A07 | 62,535.6 | 57,876.6 | 55,202.9 | 3.792 | (14, 31) | 10,800 | 55,681.9 | 0.000 | 546 |
| A08 | 79,490.1 | 73,606.7 | 73,604.2 | 0.003 | (20, 37) | 1,099 | 73,611.1 | 0.009 | 315 |
| A09 | 56,820.5 | 55,877.7 | 55,168.0 | 0.075 | (14, 29) | 10,800 | 55,837.0 | 0.002 | 5,634 |
| A10 | 74,336.1 | 71,579.2 | 71,185.5 | 0.144 | (18, 37) | 10,800 | 71,482.4 | 0.009 | 7,262 |
| **Avg.** | – | – | – | **3.719** | **(14.8, 31.7)** | **8,795** | – | **0.006** | **1,521** |
| **200 trips** | | | | | | | | | |
| A01 | 80,516.4 | 75,600.0 | 75,120.4 | 0.064 | (19, 39) | 10,800 | 75,557.1 | 0.008 | 5,348 |
| A02 | 86,800.3 | 81,998.3 | 78,964.8 | 3.667 | (21, 44) | 10,800 | 78,991.7 | 0.000 | 1,072 |
| A03 | 78,067.8 | 68,342.8 | 68,336.0 | 0.010 | (18, 35) | 2,593 | 68,342.8 | 0.010 | 758 |
| A04 | 70,715.9 | 64,962.3 | 62,916.8 | 3.142 | (17, 34) | 10,801 | 62,927.1 | 0.010 | 353 |
| A05 | 79,295.3 | 77,312.9 | 76,316.2 | 1.289 | (20, 40) | 10,801 | 76,316.2 | 0.000 | 127 |
| A06 | 70,142.7 | 69,153.7 | 62,273.4 | 9.938 | (16, 39) | 10,800 | 62,285.7 | 0.008 | 295 |
| A07 | 73,110.7 | 68,347.2 | 68,286.3 | 0.079 | (18, 35) | 10,800 | 68,299.9 | 0.010 | 157 |
| A08 | 79,463.7 | 76,646.3 | 75,608.1 | 1.330 | (20, 40) | 10,800 | 75,630.9 | 0.005 | 293 |
| A09 | 98,131.1 | 91,505.1 | 87,883.7 | 3.471 | (23, 48) | 10,800 | 88,329.1 | 0.000 | 1,934 |
| A10 | 48,476.4 | 46,510.5 | 46,510.5 | 0.000 | (12, 24) | 329 | 46,510.5 | 0.000 | 106 |
| **Avg.** | – | – | – | **2.299** | **(18.4, 37.8)** | **8,933** | – | **0.005** | **1,044** |

Table S4: Detailed results of the unrestricted MIP, which solves the complete formulation with Gurobi from the FVFH solution without path-reduced cost fixing, the branch on the number of duties, the crew-aware vehicle flow, and the core and exact restrictions, under extended time limits for instances with 320 to 800 trips, compared with our approach. Start UB is the cost of the FVFH solution. The gap refers to the best lower bound of all methods. A dash marks an instance in which Gurobi does not solve the root relaxation within the time limit and reports only a large negative bound, which is omitted.

| | **Unrestricted MIP** | | | | | | **Our approach** | | |
|---|---|---|---|---|---|---|---|---|---|
| Instance | Start UB | Best UB | Best LB | Gap (%) | Veh./Drv. | Time (s) | Best UB | Gap (%) | Time (s) |
| **320 trips** | | | | | | | | | |
| A01 | 95,065.0 | 94,067.2 | 93,085.4 | 1.042 | (25, 48) | 21,601 | 93,087.0 | 0.000 | 378 |
| A02 | 92,311.7 | 92,311.7 | 79,614.3 | 13.534 | (20, 54) | 21,601 | 79,893.6 | 0.095 | 21,601 |
| A03 | 106,904.4 | 97,243.2 | 93,082.0 | 4.278 | (24, 52) | 21,601 | 93,091.4 | 0.009 | 1,853 |
| A04 | 110,251.6 | 110,251.6 | 105,587.0 | 3.613 | (27, 58) | 21,601 | 107,257.1 | 0.922 | 21,602 |
| A05 | 79,710.1 | 73,819.0 | 73,782.0 | 0.050 | (20, 37) | 21,602 | 73,784.9 | 0.004 | 528 |
| A06 | 105,395.9 | 102,491.6 | 101,529.2 | 0.939 | (27, 52) | 21,601 | 101,535.6 | 0.006 | 825 |
| A07 | 105,418.0 | 101,441.1 | 101,441.1 | 0.000 | (27, 52) | 1,568 | 101,441.1 | 0.000 | 419 |
| A08 | 141,117.9 | 139,169.6 | 137,147.4 | 1.452 | (37, 71) | 21,601 | 137,163.0 | 0.010 | 1,494 |
| A09 | 97,183.7 | 96,191.4 | 95,201.6 | 1.020 | (25, 49) | 21,601 | 95,216.7 | 0.007 | 2,949 |
| A10 | 144,293.9 | 137,742.7 | 134,787.2 | 1.652 | (35, 71) | 21,601 | 135,582.1 | 0.085 | 21,601 |
| **Avg.** | – | – | – | **2.758** | **(26.7, 54.4)** | **19,598** | – | **0.114** | **7,325** |
| **400 trips** | | | | | | | | | |
| A01 | 137,114.6 | 137,114.6 | 133,678.5 | 2.168 | (34, 72) | 21,601 | 134,154.2 | 0.009 | 12,081 |
| A02 | 137,361.1 | 137,361.1 | 134,386.0 | 2.166 | (35, 72) | 21,602 | 134,388.6 | 0.002 | 1,171 |
| A03 | 135,713.4 | 135,713.4 | 125,883.7 | 7.242 | (34, 74) | 21,602 | 125,897.1 | 0.009 | 2,856 |
| A04 | 114,066.8 | 110,085.5 | 110,085.5 | 0.000 | (29, 56) | 3,762 | 110,085.5 | 0.000 | 1,359 |
| A05 | 137,215.8 | 137,215.8 | 135,219.9 | 1.455 | (35, 71) | 21,601 | 135,226.8 | 0.005 | 3,183 |
| A06 | 117,237.3 | 117,237.3 | 111,256.3 | 5.100 | (29, 63) | 21,602 | 111,258.2 | 0.000 | 1,827 |
| A07 | 121,636.4 | 120,641.9 | 120,640.2 | 0.001 | (32, 61) | 6,059 | 120,641.9 | 0.001 | 1,577 |
| A08 | 140,925.5 | 134,964.0 | 134,962.9 | 0.001 | (36, 69) | 3,516 | 134,964.0 | 0.001 | 1,568 |
| A09 | 166,881.8 | 166,881.8 | 163,925.7 | 1.770 | (43, 86) | 21,602 | 163,944.5 | 0.0101 | 21,601 |
| A10 | 89,409.5 | 89,409.5 | – | 5.520 | (22, 48) | 21,602 | 84,474.4 | 0.000 | 3,196 |
| **Avg.** | – | – | – | **2.542** | **(32.9, 67.2)** | **16,455** | – | **0.004** | **5,042** |
| **640 trips** | | | | | | | | | |
| A01 | 200,756.7 | 197,768.8 | 197,768.8 | 0.000 | (52, 100) | 16,484 | 197,768.8 | 0.000 | 6,365 |
| A02 | 271,656.0 | 269,667.0 | 269,665.7 | 0.000 | (70, 137) | 16,477 | 269,667.0 | 0.000 | 4,485 |
| A03 | 253,557.5 | 249,569.6 | 249,569.6 | 0.000 | (66, 126) | 13,703 | 249,569.6 | 0.000 | 9,919 |
| A04 | 176,636.2 | 176,636.2 | 172,636.2 | 2.265 | (45, 91) | 21,603 | 172,636.2 | 0.000 | 10,220 |
| A05 | 228,141.1 | 225,169.7 | 225,169.7 | 0.000 | (59, 114) | 17,853 | 225,169.7 | 0.000 | 8,812 |
| A06 | 205,614.6 | 204,621.2 | 202,621.2 | 0.977 | (53, 104) | 21,603 | 202,621.2 | 0.000 | 8,162 |
| A07 | 227,329.3 | 224,330.4 | 224,330.4 | 0.000 | (59, 114) | 20,032 | 224,330.4 | 0.000 | 8,167 |
| A08 | 226,400.9 | 223,403.1 | 222,402.7 | 0.448 | (59, 114) | 21,607 | 222,403.1 | 0.000 | 6,864 |
| A09 | 211,743.3 | 205,755.4 | 205,755.4 | 0.000 | (54, 104) | 15,783 | 205,755.4 | 0.000 | 6,952 |
| A10 | 198,889.8 | 196,895.3 | 196,894.8 | 0.000 | (52, 99) | 20,723 | 196,895.3 | 0.000 | 7,885 |
| **Avg.** | – | – | – | **0.369** | **(56.9, 110.3)** | **18,587** | – | **0.000** | **7,783** |
| **800 trips** | | | | | | | | | |
| A01 | 242,460.9 | 242,460.9 | – | 0.824 | (63, 124) | 21,615 | 242,460.9 | 0.824 | 21,608 |
| A02 | 238,590.6 | 238,590.6 | 236,590.6 | 0.838 | (61, 121) | 21,606 | 238,590.6 | 0.838 | 21,610 |
| A03 | 269,038.9 | 269,038.9 | 266,038.9 | 1.115 | (70, 137) | 21,606 | 268,038.9 | 0.746 | 21,609 |
| A04 | 225,639.4 | 225,639.4 | – | 0.443 | (58, 115) | 21,622 | 225,639.4 | 0.443 | 21,607 |
| A05 | 266,480.2 | 266,480.2 | – | 1.126 | (69, 137) | 21,615 | 264,480.2 | 0.378 | 21,607 |
| A06 | 231,369.9 | 231,369.9 | 227,389.5 | 1.720 | (60, 119) | 21,610 | 230,369.9 | 1.294 | 21,607 |
| A07 | 300,175.7 | 300,175.7 | 298,185.1 | 0.663 | (77, 154) | 21,627 | 300,175.7 | 0.663 | 21,607 |
| A08 | 289,941.6 | 289,941.6 | – | 1.379 | (74, 149) | 21,608 | 288,996.6 | 1.057 | 21,608 |
| A09 | 277,950.8 | 277,950.8 | 275,950.8 | 0.720 | (73, 142) | 21,605 | 275,950.8 | 0.000 | 11,726 |
| A10 | 246,749.1 | 246,749.1 | 243,755.7 | 1.213 | (64, 127) | 21,608 | 246,749.1 | 1.213 | 21,610 |
| **Avg.** | – | – | – | **1.004** | **(66.9, 132.5)** | **21,612** | – | **0.746** | **20,620** |

# S2 Real-World Instances from the Netherlands

## S2.1 Source Data

The instances are based on real-world timetables of the Dutch bus operator Qbuzz in the regions of Groningen and Utrecht, published by ten Bosch et al. (2026) for the single-depot electric vehicle scheduling problem without crew scheduling. Each source instance consists of the timetabled trips, a regional deadhead table with travel times between the stops and depots of the region in four time blocks, and a parameter file that declares the depots of the instance. We convert the source data into the format of the benchmark instances. The travel time between two locations is the maximum over the four time blocks, so that every schedule is feasible at all times of day. Deadheads between stops are only allowed where the table lists them. A missing travel time between a depot and a stop is computed as the shortest path over the listed deadheads. The electric-vehicle data of the source are not used.

## S2.2 Instances

Table S5 lists the 15 instances. The source instances are the instances of ten Bosch et al. (2026) with the depots declared in their parameter files. The merged instance `QB_gn12-345` combines the timetables `gn12` and `gn345`, which lie in the same city, use the same vehicle type, and stem from planning files of 2020. Both timetables use the depot `gngstr`, and `gn345` also uses the depot `gngdrb`. That both timetables describe the same service day is an assumption. Their deadhead tables agree on 7,717 of 7,766 common entries, and the merged instance uses the larger travel time where they differ. The scenario instances, marked by the suffix `_md`, add the neighboring depots of the operator’s deadhead table. A neighboring depot is a location whose code ends in `gar`, the abbreviation the operator uses for its depots, and whose travel times to and from at least 75% of the stops of the instance are listed. The scenario instances describe the planning freedom that an operator gains if the depots of a region are planned jointly. They do not represent the operator’s current setting. As in the benchmark instances, every trip may be operated from every depot of an instance.

Table S5: Real-world instances. Kind distinguishes the source instances, the merged instance, and the scenario instances with neighboring depots.

| Instance | Kind | Trips | Stops | Depots |
| --- | --- | ---: | ---: | --- |
| `QB_gn12` | source | 183 | 5 | 1 (`gngstr`) |
| `QB_gn345` | source | 463 | 10 | 2 (`gngstr`, `gngdrb`) |
| `QB_qlink_3` | source | 201 | 2 | 1 (`nwggar`) |
| `QB_qlink_7` | source | 196 | 2 | 1 (`nwggar`) |
| `QB_qlink_8` | source | 193 | 2 | 1 (`nwggar`) |
| `QB_qlink_7-8` | source | 389 | 4 | 1 (`nwggar`) |
| `QB_qlink_3-7-8` | source | 590 | 6 | 1 (`nwggar`) |
| `QB_utr` | source | 193 | 2 | 1 (`utrgar`) |
| `QB_gn12-345` | merged | 646 | 15 | 2 (`gngstr`, `gngdrb`) |
| `QB_gn12_md` | scenario | 183 | 5 | 2 (+ `lekgar`) |
| `QB_qlink_3_md` | scenario | 201 | 2 | 3 (+ `lgwgar`, `utrgar`) |
| `QB_qlink_3-7-8_md` | scenario | 590 | 6 | 3 (+ `lgwgar`, `utrgar`) |
| `QB_qlink_7-8_md` | scenario | 389 | 4 | 4 (+ `lgwgar`, `utrgar`, `zstgar`) |
| `QB_qlink_8_md` | scenario | 193 | 2 | 5 (+ `lgwgar`, `utrgar`, `wbdgar`, `zstgar`) |
| `QB_utr_md` | scenario | 193 | 2 | 4 (+ `nwggar`, `wbdgar`, `zstgar`) |

### S2.3 Modeling Assumptions

Table S6 summarizes the assumptions under which the real-world instances are solved and their basis in the literature.

Table S6: Modeling assumptions for the real-world instances.

| Assumption | Basis |
| --- | --- |
| Instances are subsets and combinations of real data | Huisman et al. (2005) use subsets of a Connexxion data set with 1,104 trips and four depots. Simões et al. (2021) combine single-depot company instances into instances with two and three depots. The source itself combines lines. |
| `QB_gn12-345`: both timetables describe the same service day | Both stem from planning files of 2020. The source does not confirm that they describe the same service day. |
| Duty rules, relief points, sign-on and sign-off as for the benchmark instances | The rules that Huisman et al. (2005) use for real Connexxion data and for the benchmark instances. Simões et al. (2021) apply the same duty types to real timetables. |
| Costs: 1,000 per vehicle and per duty, 1 per vehicle minute outside the depot, 0.1 per minute of working time | Huisman et al. (2005), Steinzen et al. (2010), and Simões et al. (2021). The electric-vehicle costs of the source are not used. |
| Depots are the operator's actual depots with its travel times | Taken from the source, without estimated locations. |
| Every trip can be operated from every depot, and depots are uncapacitated | The convention of the benchmark instances (Huisman et al., 2005; Steinzen et al., 2010). |
| Travel times are the maximum over the four time blocks | Every schedule is feasible at all times of day. |
| Deadheads between stops only where the table lists them | The operator's set of allowed deadheads. Vehicles can always change lines via a depot. |
| Breaks may change location without transfer time | As for the benchmark instances, following Horváth & Kis (2019). |

### S2.4 Detailed Results

Table S7 reports the results of our approach and of the B&P for all instances. Our approach proves optimality for 8 of the 15 instances and the B&P for 2. The B&P finds no better solution than our approach for any instance. For `QB_qlink_3`, both methods end with the same solution and a gap of 2.4%.

Table S7: Detailed results on the real-world instances: best solution (UB), relative gap, vehicles and drivers, and total time in seconds.

| | **Our approach** | | | | **B&P** | | | |
|---|---|---|---|---|---|---|---|---|
| Instance | UB | Gap (%) | Veh./Drv. | Time (s) | UB | Gap (%) | Veh./Drv. | Time (s) |
| `QB_gn12` | 36,680.2 | 0.000 | (10, 19) | 29 | 36,680.2 | 0.000 | (10, 19) | 676 |
| `QB_gn345` | 147,560.7 | 0.316 | (43, 68) | 21,601 | 152,328.6 | 3.436 | (43, 73) | 21,621 |
| `QB_qlink_3` | 41,859.2 | 2.379 | (10, 21) | 21,600 | 41,859.2 | 2.379 | (10, 21) | 21,601 |
| `QB_qlink_7` | 62,632.6 | 0.000 | (11, 41) | 25 | 62,632.6 | 0.000 | (11, 41) | 306 |
| `QB_qlink_8` | 37,648.1 | 0.000 | (9, 19) | 32 | 37,648.1 | 0.0000 | (9, 19) | 10,812 |
| `QB_qlink_7-8` | 93,714.1 | 0.280 | (20, 53) | 21,601 | 93,764.7 | 0.334 | (21, 52) | 21,603 |
| `QB_qlink_3-7-8` | 131,113.4 | 0.004 | (31, 68) | 13,475 | 138,252.1 | 5.167 | (30, 77) | 21,629 |
| `QB_utr` | 40,545.7 | 0.000 | (10, 20) | 53 | 40,567.7 | 0.054 | (10, 20) | 10,804 |
| `QB_gn12-345` | 179,270.6 | 0.826 | (52, 83) | 21,602 | 186,996.7 | 4.923 | (52, 91) | 21,669 |
| `QB_gn12_md` | 33,966.2 | 0.177 | (10, 16) | 10,800 | 38,645.0 | 12.263 | (10, 21) | 10,800 |
| `QB_qlink_3_md` | 40,736.0 | 0.010 | (10, 20) | 4,970 | 43,727.2 | 6.850 | (10, 23) | 21,600 |
| `QB_qlink_3-7-8_md` | 120,509.5 | 0.811 | (30, 59) | 21,602 | 142,933.1 | 16.372 | (30, 82) | 21,724 |
| `QB_qlink_7-8_md` | 79,806.5 | 0.052 | (20, 39) | 21,602 | 100,205.9 | 20.399 | (20, 60) | 21,636 |
| `QB_qlink_8_md` | 37,573.3 | 0.000 | (9, 19) | 260 | 37,573.3 | 0.0000 | (9, 19) | 10,821 |
| `QB_utr_md` | 40,545.7 | 0.000 | (10, 20) | 233 | 40,545.7 | 0.0000 | (10, 20) | 10,804 |

# S3 Effect of the Individual Graph Reductions

Table S8 complements Table A.5 of the main document with the node counts. Biclique compression replaces edges by auxiliary edges and removes no nodes. Table S9 reports the network sizes and the effect of the reductions on the edges for the real-world instances of Section S2. Across these instances, the reductions remove between 53% and 61% of the edges, and the shares of the individual steps are similar to those on the benchmark instances.

Table S8: Effect of the individual graph reductions on the number of SEN nodes, averaged per instance group. Contr. and Alone are the nodes removed in % of the constructed SEN, W/o is the increase in % of the reduced SEN.

| | **Pruning** | **Edge contraction** | | | **Node merging** | | | **Biclique compression** | | |
|---|---|---|---|---|---|---|---|---|---|---|
| Trips | Contr. | Contr. | Alone | W/o | Contr. | Alone | W/o | Contr. | Alone | W/o |
| 80 | 20.0 | 36.8 | 56.7 | 119.8 | 19.6 | 48.2 | 83.8 | 0.0 | 20.0 | 0.0 |
| 100 | 18.9 | 36.4 | 55.2 | 119.1 | 20.4 | 46.9 | 84.7 | 0.0 | 18.9 | 0.0 |
| 160 | 16.9 | 36.2 | 53.1 | 105.8 | 18.8 | 42.3 | 67.4 | 0.0 | 16.9 | 0.0 |
| 200 | 16.0 | 35.4 | 51.3 | 104.7 | 20.0 | 41.4 | 70.1 | 0.0 | 16.0 | 0.0 |
| 320 | 14.7 | 33.2 | 47.8 | 89.5 | 19.4 | 38.0 | 59.3 | 0.0 | 14.7 | 0.0 |
| 400 | 13.6 | 31.7 | 45.2 | 84.8 | 20.6 | 37.0 | 60.5 | 0.0 | 13.6 | 0.0 |
| 640 | 12.1 | 27.5 | 39.6 | 72.4 | 22.9 | 35.2 | 60.9 | 0.0 | 12.1 | 0.0 |
| 800 | 11.4 | 24.6 | 35.9 | 64.5 | 24.3 | 34.6 | 61.1 | 0.0 | 11.4 | 0.0 |

Table S9: Network sizes and effect of the individual graph reductions on the number of SEN edges for the real-world instances, summed over all depots. Constr. and Reduced give the SEN edges before and after the reductions, and Prun. denotes pruning. Contr. is the share of edges removed in % of the constructed SEN, W/o is the increase in % of the reduced SEN if the step is omitted.

| | **SEN edges** | | **Factor** | | **Prun.** | **Contraction** | | **Merging** | | **Biclique** | |
|---|---|---|---|---|---|---|---|---|---|---|---|
| Instance | Constr. | Reduced | Nodes | Edges | Contr. | Contr. | W/o | Contr. | W/o | Contr. | W/o |
| QB_gn12 | 683,022 | 266,980 | 3.7 | 2.6 | 10.2 | 15.6 | 46.5 | 30.3 | 70.3 | 4.8 | 12.4 |
| QB_gn345 | 6,871,199 | 3,175,001 | 2.9 | 2.2 | 10.7 | 12.3 | 30.4 | 25.3 | 47.7 | 5.5 | 11.9 |
| QB_qlink_3 | 823,805 | 357,527 | 3.2 | 2.3 | 12.3 | 15.5 | 36.4 | 22.8 | 49.3 | 6.0 | 13.8 |
| QB_qlink_7 | 581,885 | 236,164 | 3.3 | 2.5 | 14.6 | 13.6 | 37.9 | 27.1 | 61.6 | 4.2 | 10.2 |
| QB_qlink_8 | 708,877 | 286,053 | 3.1 | 2.5 | 13.9 | 11.7 | 35.0 | 28.4 | 64.6 | 5.7 | 14.2 |
| QB_qlink_7-8 | 1,723,738 | 723,317 | 3.0 | 2.4 | 14.6 | 12.1 | 34.1 | 25.4 | 52.3 | 5.9 | 14.1 |
| QB_qlink_3-7-8 | 4,230,667 | 1,865,952 | 2.8 | 2.3 | 12.6 | 11.0 | 31.9 | 27.5 | 55.3 | 4.8 | 10.8 |
| QB_utr | 754,794 | 322,578 | 3.1 | 2.3 | 14.7 | 12.4 | 31.3 | 25.3 | 54.2 | 4.9 | 11.4 |
| QB_gn12-345 | 13,451,523 | 6,285,018 | 2.7 | 2.1 | 10.1 | 9.3 | 25.9 | 28.2 | 51.9 | 5.6 | 12.0 |
| QB_gn12_md | 1,536,530 | 632,967 | 3.5 | 2.4 | 10.5 | 13.6 | 40.6 | 30.0 | 66.5 | 4.7 | 11.4 |
| QB_qlink_3_md | 2,416,844 | 1,067,318 | 3.1 | 2.3 | 12.8 | 14.0 | 31.9 | 23.9 | 49.6 | 5.1 | 11.6 |
| QB_qlink_3-7-8_md | 13,266,519 | 5,808,071 | 2.8 | 2.3 | 12.7 | 9.9 | 29.9 | 28.6 | 56.9 | 5.1 | 11.6 |
| QB_qlink_7-8_md | 8,391,982 | 3,587,025 | 2.9 | 2.3 | 13.3 | 11.0 | 32.4 | 27.6 | 56.4 | 5.3 | 12.5 |
| QB_qlink_8_md | 3,818,688 | 1,666,317 | 3.0 | 2.3 | 13.6 | 11.9 | 30.6 | 25.7 | 53.9 | 5.1 | 11.7 |
| QB_utr_md | 3,047,127 | 1,304,816 | 3.1 | 2.3 | 13.3 | 13.0 | 32.4 | 26.5 | 56.6 | 4.4 | 10.2 |

# S4 Ablation of the Path Bounds

Table S10 compares the restricted formulation of Section 5.3 of the main document with eliminations based on bounds that consider each network separately. For every instance with up to 400 trips, the LP relaxation is solved once without the branch on the number of duties, and its dual values yield both kinds of bounds. The upper part of the table uses the cost of the best solution of our approach under the extended time limits as the threshold, and the lower part the threshold $\underline{z}(\pi) + 10$ of the core with $\gamma = 10$ (Section 5.5.3 of the main document), where $\underline{z}(\pi)$ is the bound of Proposition 1 for these dual values. *Combined* uses the bounds of Proposition 2 and Rules (i) to (iv). *Propagated* bounds every edge by its cheapest duty and every arc by its cheapest circulation, and then applies Rules (i) to (iv). *Separate* applies the same bounds and reduces each network on its own to its source–sink paths and circulations. Unlike the restricted formulations of the solution approach, these restrictions do not retain the edges and arcs of a known solution. With the cost of the FVFH solution as the threshold, which Table S10 does not show, all variants keep between 88.8% and 99.8% of the SEN edges.

At the thresholds of the cores, the differences between the variants are larger. Over the instances whose core threshold lies below the best-known cost, *Combined* keeps between 54% and 68% fewer driver-attended arcs than *Separate* for $\gamma$ from 1 to 20, and almost all of this difference already occurs with *Propagated*. The cross-network terms of Proposition 2, that is, the difference between *Combined* and *Propagated*, remove on average at most 1.8% of the SEN edges and 3.1% of the driver-attended arcs for any threshold. The lower part of Table S10 averages over all instances of a group.

Table S10: Ablation of the path bounds: SEN edges and driver-attended TSN arcs of the restricted formulation for the best-known solution and of the core with $\gamma = 10$, in % of the reduced networks, averaged per instance group.

| | **SEN edges** | | | **Driver-attended arcs** | | |
|---|---|---|---|---|---|---|
| Trips | Combined | Propagated | Separate | Combined | Propagated | Separate |
| *Best-known solution* | | | | | | |
| 80 | 33.9 | 34.1 | 34.1 | 64.5 | 65.5 | 86.6 |
| 100 | 22.1 | 22.2 | 22.2 | 49.2 | 49.7 | 69.2 |
| 160 | 48.1 | 48.2 | 48.2 | 79.2 | 79.5 | 98.4 |
| 200 | 17.9 | 18.0 | 18.0 | 48.6 | 49.1 | 81.0 |
| 320 | 25.0 | 25.1 | 25.1 | 46.4 | 46.6 | 85.8 |
| 400 | 10.8 | 10.8 | 10.9 | 31.0 | 31.2 | 74.8 |
| *Core with* $\gamma = 10$ | | | | | | |
| 80 | 2.9 | 3.0 | 3.1 | 37.2 | 39.6 | 87.5 |
| 100 | 2.8 | 2.9 | 3.0 | 34.8 | 36.0 | 90.7 |
| 160 | 3.1 | 3.1 | 3.2 | 34.2 | 35.2 | 94.0 |
| 200 | 3.9 | 3.9 | 4.1 | 33.0 | 33.7 | 93.8 |
| 320 | 4.3 | 4.4 | 4.4 | 31.7 | 32.0 | 95.3 |
| 400 | 6.7 | 6.7 | 6.8 | 31.9 | 32.3 | 96.6 |

# S5 Comparison of the Branch-and-Price Benchmark with Published Results

Our B&P (Appendix D of the main document) is implemented following Horváth & Kis (2019), who report detailed results for the type A instances with 80 and 100 trips. They solve every instance on a single thread of an Intel Xeon X5650 processor with SCIP 3.1.1, with a time limit of 20 seconds per trip, that is, 1,600 and 2,000 seconds, and stop as soon as the relative gap reaches 0.5%. Table S11 compares their results with those of our B&P after the same time, read from the solver logs, and after the extended time limit of 10,800 seconds. Our runs use 16 cores of an AMD EPYC 9655 processor and Gurobi 14.0, so that the comparison reflects both the implementations and the hardware.

Both implementations obtain the same root bounds. Within the time limits of Horváth & Kis (2019), our B&P closes the gap for 7 instances, whereas Horváth & Kis (2019) report 4 instances as optimal. It finds better solutions for 15 of the 20 instances, equal solutions for 3, and worse solutions for 2. On the nine instances on which their algorithm reaches the time limit, it finds a better solution in every case and reduces the average gap from 4.70% to 2.45%. Its first stage, which ends after at most 44 seconds, already finds the same solution as their complete run for 6 instances and a better one for 6 further instances.

Table S11: Comparison of our B&P with the published results of Horváth & Kis (2019) on the type A instances with 80 and 100 trips: root bound (Root), status, lower bound (LB), best solution (UB), relative gap, and time in seconds.

| | | **Horváth & Kis (2019)** | | | | | **Our B&P, same time** | | | **Our B&P, 10,800 s** | | |
|---|---|---|---|---|---|---|---|---|---|---|---|---|
| Instance | Root | Status | LB | UB | Gap (%) | Time | LB | UB | Gap (%) | UB | Gap (%) | Time |
| 080A01 | 31,619.6 | G | 31,619.6 | 31,702.3 | 0.26 | 89 | 31,630.8 | 31,630.8 | 0.00 | 31,630.8 | 0.00 | 594 |
| 080A02 | 27,497.8 | T | 27,498.3 | 29,079.7 | 5.44 | 1,602 | 27,497.8 | 29,020.3 | 5.25 | 29,020.3 | 5.25 | 10,801 |
| 080A03 | 32,750.7 | O | 32,750.7 | 32,750.7 | 0.00 | 87 | 32,750.7 | 32,750.7 | 0.00 | 32,750.7 | 0.00 | 90 |
| 080A04 | 34,162.4 | T | 34,169.8 | 34,922.2 | 2.15 | 1,601 | 34,162.4 | 34,779.2 | 1.77 | 34,779.2 | 1.77 | 10,800 |
| 080A05 | 32,175.4 | G | 32,175.4 | 32,188.6 | 0.04 | 112 | 32,185.7 | 32,187.5 | 0.01 | 32,187.5 | 0.01 | 177 |
| 080A06 | 31,393.9 | T | 31,407.5 | 32,879.4 | 4.48 | 1,603 | 31,393.9 | 32,089.5 | 2.17 | 32,089.5 | 2.17 | 10,806 |
| 080A07 | 36,133.7 | G | 36,133.7 | 36,266.6 | 0.37 | 116 | 36,133.7 | 36,156.6 | 0.06 | 36,152.2 | 0.01 | 3,228 |
| 080A08 | 43,017.6 | T | 43,040.9 | 44,419.3 | 3.10 | 1,601 | 43,017.6 | 43,496.3 | 1.10 | 43,496.3 | 1.10 | 10,800 |
| 080A09 | 34,638.4 | O | 34,638.4 | 34,643.9 | 0.02 | 734 | 34,638.4 | 34,696.7 | 0.17 | 34,643.9 | 0.00 | 1,914 |
| 080A10 | 42,583.6 | T | 42,619.4 | 45,716.3 | 6.77 | 1,601 | 42,583.6 | 43,469.9 | 2.04 | 43,469.9 | 2.04 | 10,808 |
| Average | 34,597.3 | 2 O | 34,605.4 | 35,456.9 | 2.26 | 915 | 34,599.5 | 35,027.8 | 1.26 | 35,022.0 | 1.23 | 6,002 |
| 100A01 | 49,183.8 | O | 49,183.8 | 49,183.8 | 0.00 | 391 | 49,183.8 | 49,183.8 | 0.00 | 49,183.8 | 0.00 | 148 |
| 100A02 | 41,311.8 | T | 41,326.8 | 43,552.4 | 5.11 | 2,002 | 41,311.8 | 42,365.4 | 2.49 | 42,365.4 | 2.49 | 10,820 |
| 100A03 | 35,896.6 | T | 35,910.3 | 38,519.5 | 6.77 | 2,001 | 35,896.6 | 37,314.9 | 3.80 | 37,314.9 | 3.80 | 10,800 |
| 100A04 | 40,217.2 | G | 40,217.2 | 40,255.5 | 0.10 | 175 | 40,220.0 | 40,234.6 | 0.04 | 40,230.2 | 0.01 | 4,035 |
| 100A05 | 45,424.8 | O | 45,424.8 | 45,424.8 | 0.00 | 344 | 45,424.8 | 45,424.8 | 0.00 | 45,424.8 | 0.00 | 176 |
| 100A06 | 35,543.3 | G | 35,543.3 | 35,543.8 | 0.00 | 230 | 35,543.3 | 35,546.0 | 0.01 | 35,546.0 | 0.01 | 121 |
| 100A07 | 36,242.3 | T | 36,257.3 | 37,231.3 | 2.62 | 2,003 | 36,242.3 | 37,060.8 | 2.21 | 37,060.8 | 2.21 | 10,800 |
| 100A08 | 45,403.5 | G | 45,403.5 | 45,453.4 | 0.11 | 237 | 45,405.4 | 45,409.4 | 0.01 | 45,409.4 | 0.01 | 510 |
| 100A09 | 50,566.0 | T | 50,572.6 | 53,708.4 | 5.84 | 2,003 | 50,566.0 | 51,201.3 | 1.24 | 51,201.3 | 1.24 | 10,800 |
| 100A10 | 33,912.2 | G | 33,912.2 | 34,001.5 | 0.26 | 684 | 33,912.2 | 33,928.9 | 0.05 | 33,928.9 | 0.05 | 10,804 |
| Average | 41,370.2 | 2 O | 41,375.2 | 42,287.4 | 2.08 | 1,007 | 41,370.6 | 41,767.0 | 0.98 | 41,766.6 | 0.98 | 5,902 |

*Note.* Values of Horváth & Kis (2019) are obtained from Tables 4 and 5 of their article. Status: O optimal, G gap limit of 0.5% reached, T time limit reached. Root is their root bound, which our B&P attains on every instance up to rounding. All gaps are computed as in the main document, that is, relative to the best solution, also for the published values. Same time denotes the state of our B&P after 1,600 seconds for 80 trips and 2,000 seconds for 100 trips.



\end{document}